\documentclass[a4paper, 11pt]{amsart}
\usepackage[margin=2.5cm]{geometry}
\usepackage{enumerate}
\usepackage{graphicx}
\usepackage[dvipsnames]{xcolor}
\usepackage{soul}
\usepackage{hyperref}
\usepackage{array}
\usepackage{adjustbox}
\usepackage{tikz-cd}
\renewcommand{\baselinestretch}{1.5}
\usepackage{amsmath}
\usepackage{amsmath}
\usepackage{amssymb, mathrsfs}
\usepackage{lscape}

\newcommand{\qq}{\mathbb{Q}}
\newcommand{\oo}{\mathcal{O}}

\newcommand{\X}{\mathcal{X}}
\newcommand{\Ar}{$Ar$}

\newcommand{\fp}{\mathfrak{p}}

\begin{document}

\title{Semistable models of $X_0(p^r)$ over number fields}
\author{Debargha Banerjee}
\address{Department of Mathematics, IISER Pune, Pashan, Pune, Maharastra-411008}
\email{debargha@iiserpune.ac.in}

\author{Chitrabhanu Chaudhuri}
\address{ National Institute of Science Education and Research, Bhubaneswar,
P.O. Jatni, Khurda 752050, Odisha, India}
\email{chitrabhanu@niser.ac.in}

\author{Dhrubajyoti Das}
\address{Department of Mathematics, IISER Pune, Pashan, Pune, Maharastra-411008}
\email{mathju9474@gmail.com}
\thanks{\emph{keywords}:Modular curve, semistable model, self intersection}
\begin{abstract}
 Banerjee and Chaudhuri \cite{BC} computed a semistable model of $X_0(p^2)$ and, with the help of Arakelov theory, obtained some arithmetic applications.
In this paper, we obtain a semistable model of $X_0(p^r)$ over number fields for any $r$.
The main obstruction to generalizing their result to arbitrary $r$ is the presence of wild ramification; consequently, the Riemann–Hurwitz formula cannot be applied straightforwardly.
We get around this by splitting the corresponding function field extension on the special fiber into its separable and purely inseparable parts.
As an application of our computations, we obtain an asymptotic formula for stable Faltings heights and an effective version of the Bogomolov conjecture for $X_0(p^r)$.
\end{abstract}
\maketitle

\makeatletter

\g@addto@macro\@floatboxreset{\def\baselinestretch{1}\normalsize}
\makeatother
\numberwithin{equation}{section}
\setlength{\emergencystretch}{1.5em}
\renewcommand{\arraystretch}{1.25}

\newtheoremstyle{plainsc}{8pt plus 2pt}{8pt plus 2pt}{\itshape}{}{\scshape}{.}{0.5em}
  {\thmname{#1}\thmnumber{ #2}\thmnote{ \normalfont(#3)}}
\newtheoremstyle{defsc}{8pt plus 2pt}{8pt plus 2pt}{\normalfont}{}{\scshape}{.}{0.5em}
  {\thmname{#1}\thmnumber{ #2}\thmnote{ \normalfont(#3)}}
\theoremstyle{plainsc}
\newtheorem{theorem}{Theorem}[section]
\newtheorem{proposition}[theorem]{Proposition}
\newtheorem{lemma}[theorem]{Lemma}
\newtheorem{corollary}[theorem]{Corollary}
\theoremstyle{defsc}
\newtheorem{definition}[theorem]{Definition}
\theoremstyle{plain}
\newcommand{\parhead}[1]{\par\addvspace{8pt plus 2pt}\noindent\textsc{#1.}\hspace{0.9em}\ignorespaces}

\newcommand{\toprule}{\noalign{\hrule height 0.8pt}}
\newcommand{\midrule}{\noalign{\hrule height 0.5pt}}
\newcommand{\bottomrule}{\noalign{\hrule height 0.8pt}}

\renewcommand{\Ar}{\mathrm{Ar}}
\newcommand{\Q}{\mathbb{Q}}
\newcommand{\Z}{\mathbb{Z}}
\newcommand{\C}{\mathbb{C}}
\newcommand{\F}{\mathbb{F}}
\newcommand{\PP}{\mathbb{P}}
\newcommand{\Fpb}{\overline{\mathbb{F}}_p}
\newcommand{\Qb}{\overline{\mathbb{Q}}}
\newcommand{\OO}{\mathcal{O}}
\newcommand{\fq}{\mathfrak{q}}
\newcommand{\Y}{\mathcal{Y}}
\newcommand{\Zc}{\mathcal{Z}}
\newcommand{\Zt}{\widetilde{\mathcal{Z}}}
\newcommand{\W}{\mathcal{W}}
\newcommand{\Dc}{\mathcal{D}}
\newcommand{\Hc}{\mathcal{H}}
\newcommand{\Kc}{\mathcal{K}}
\newcommand{\Ic}{\mathcal{I}}
\newcommand{\Rc}{\mathcal{R}}
\newcommand{\Ec}{\mathcal{E}}
\newcommand{\Cc}{\mathcal{C}}
\newcommand{\Fc}{\mathcal{F}}
\newcommand{\Bc}{\mathcal{B}}
\newcommand{\Gc}{\mathcal{G}}
\newcommand{\bk}{\mathbf{k}}
\newcommand{\bb}{\mathbf{b}}
\newcommand{\bxi}{\boldsymbol{\xi}}
\newcommand{\wst}{\overline{\omega}{}^{\,2}_{\mathrm{st}}}
\newcommand{\wa}{\overline{\omega}{}^{\,2}_{a}}
\newcommand{\hh}{\widehat{h}}
\newcommand{\gcan}{g_{\mathrm{can}}}
\newcommand{\Gcan}{\mathcal{G}_{\mathrm{can}}}
\newcommand{\Lrow}{L_{\mathrm{row}}}
\newcommand{\Jcore}{J_{\mathrm{core}}}
\newcommand{\hZ}{h_{\mathrm{Z}}}
\newcommand{\hTh}{\widehat{h}_{\Theta}}
\newcommand{\Gss}{G_{\mathrm{ss}}}
\newcommand{\mult}{\operatorname{mult}}
\newcommand{\Spec}{\operatorname{Spec}}
\newcommand{\Gal}{\operatorname{Gal}}
\newcommand{\Aut}{\operatorname{Aut}}
\newcommand{\Ig}{\operatorname{Ig}}
\newcommand{\lcm}{\operatorname{lcm}}
\newcommand{\diam}{\operatorname{diam}}
\newcommand{\val}{\operatorname{val}}
\renewcommand{\div}{\operatorname{div}}
\newcommand{\length}{\operatorname{length}}
\newcommand{\tsp}{\mathsf{t}}
\newcommand{\thinsep}{\,}
\newcommand{\ord}{\operatorname{ord}}

\usetikzlibrary{arrows.meta,decorations.pathmorphing,decorations.pathreplacing,calc,positioning}
\tikzset{
  every picture/.style={line cap=round},
  cv/.style={line width=0.5pt},
  dotch/.style={densely dotted, line width=0.6pt},
  ov/.style={circle, draw, fill=white, inner sep=0pt, minimum size=4pt},
  fv/.style={circle, fill, inner sep=0pt, minimum size=3.4pt},
  lab/.style={font=\footnotesize},
  tlab/.style={font=\footnotesize},
}

\section{Introduction}
Let $K$ be a {\it number field} and $X$ a smooth projective curve over $K$ of genus $g\ge1$. Let $\X$ be the
minimal regular model of $X$ over the ring of integers $\oo_K$, an arithmetic surface in the sense of Liu \cite[Def.~8.3.14]{Liu},
and $\omega$ the relative dualizing sheaf of $\X/\oo_K$ with its Arakelov metric \cite{Ara,Fal}. If $\X$ is
semistable, the stable arithmetic self-intersection
\begin{equation}
\wst(X)=\frac{\langle\omega,\omega\rangle_{\Ar}}{[K:\qq]}
\end{equation}
does not change if $K$ is replaced by a finite extension and $\X$ by the minimal regular model over it.

The main objective of this paper is to calculate $\wst(X_0(p^r))$ for primes $p\ge5$ and $r\ge3$, and to
apply it to the Faltings height of $J_0(p^r)$ and points of small height on $X_0(p^r)$. For $r=2$, this
was done by Banerjee and Chaudhuri \cite{BC}, and we follow their method. Throughout, $N=p^r$, $g=g_r$
is the genus of $X_0(N)$, $h$ is the number of supersingular $j$-invariants in characteristic $p$, and
asymptotic statements are for fixed $r$ and $p\to\infty$. We work over the field
$K=\qq(\alpha_1,\dots,\alpha_{r-1},\zeta_{p+1})$ of Section~\ref{sec:ss}, where $\alpha_1^{p^2-1}=p$ and the $\alpha_i$ satisfy
\eqref{eq:alpha}. Its ramification index at $p$ is $e=(p^2-1)p^{2r-4}$.

In Section~\ref{sec:ss} we show that the minimal regular model of $X_0(p^r)$ over $\oo_K$ is semistable
(Theorem~\ref{thm:ss}), using Lubin--Tate theory, the results of Krir \cite{Kr} and the criterion of Deligne
and Mumford \cite{DM}. Stable models of $X_0(p^r)$ were computed for $r=3,4$ in \cite{Ed,MC,Ts} over $\C_p$, and
Helminck \cite{Hel} determined the pruned dual graph for every $r$. We blow up the regular model of
Edixhoven \cite{Ed} to normal crossings, perform a base change to $\oo_K$, and normalize, using tame local equations
(Lemma~\ref{lem:tame}). Unlike the level $N=p^2$ \cite[\S2]{BC}, for $p\ge13$ the normalization has a
non-reduced special fiber (Proposition~\ref{prop:nonred}), so we combine it with the stable reduction. From
Helminck's graph (Theorem~\ref{thm:hel}), we obtain, for every $r$ and $p\ge13$, the first Betti number
$(2r-1)(h-1)$ of the dual graph, the total genus of its supersingular part, and a lower bound for the
number of nodes (Corollaries~\ref{cor:Gss} and~\ref{cor:Jr}). For $r=3,4$, we take the stable fibers and the
widths of their nodes from \cite{MC} and \cite[\S5.4]{Ts}.

In Section~\ref{sec:arakelov} we follow \cite[\S3]{BC}. By the theorems of Faltings–Hriljac \cite{Fal} and
Manin–Drinfeld \cite{Man,Dri}, $\wst(X_0(p^r))$ is determined by the canonical Green function at the two
cusps, a N\'eron–Tate height, the effective resistance, and an energy of the metrized dual graph of
the special fiber (Theorem~\ref{thm:selfint}). With the estimate of Majumder and von Pippich \cite{MvP} for
the Green function, we obtain (Theorem~\ref{thm:asym})
\begin{equation}\label{eq:introasym}
\wst(X_0(p^r))=2g_r\log(p^r)+o(g_r\log(p^r))\qquad(r=3,4).
\end{equation}
For every fixed $r\ge3$ we show $\wst(X_0(p^r))/(g_r\log(p^r))=3-2/r-\Fc_r/(reg_r)+o(1)$ with an energy term
$\Fc_r\ge0$ (Proposition~\ref{prop:Fr}). Thus, \eqref{eq:introasym} holds for a given $r$ if and only if
$\Fc_r/(eg_r)\to r-2$. For $X_0(p^2)$ the leading term is also $2g\log N$ \cite[Th.~3.5]{BC}. For the minimal
regular model of $X_0(N)$ over $\Z$, with $N$ prime to $6$, one has $\langle\omega,\omega\rangle_{\Ar}\sim3g\log N$
\cite{AU,MU,BBC,BMC,DoM}; for $X_1(N)$, $X(N)$, and Fermat curves, see \cite{May,GF,Cur}. The arithmetic
Noether formula \cite{MB}, the bound of Jorgenson and Kramer \cite[Th.~5.6]{JK} for the delta invariant
, and \eqref{eq:introasym} give the stable Faltings height (Corollary~\ref{cor:faltings})
\begin{equation}\label{eq:introfal}
h_{\mathrm{Fal}}(J_0(p^r))=\frac16\,g_r\log(p^r)+o(g_r\log(p^r))\qquad(r=3,4).
\end{equation}

In Section~\ref{sec:bog} we prove an effective Bogomolov conjecture, following \cite[\S4]{BC}. Zhang's
theorem \cite[Th.~5.6]{Zha} bounds the essential minimum of the N\'eron--Tate height on the curve in
terms of the admissible self-intersection $\wa=\wst-(\varepsilon(\Gamma_r)/e)\log p$, where $\varepsilon(\Gamma_r)$ is Zhang's
invariant of the metrized dual graph (Lemma~\ref{lem:adm}). We evaluate $\varepsilon(\Gamma_r)$ for $r=3,4$. For every
fixed $r$ we show $\wst-\wa=o(g\log N)$ (Proposition~\ref{prop:higher}), using that for $p\ge23$ every vertex of
valence one in the stable graph has genus at least $(p-1)/2$ (Lemma~\ref{lem:leaf}).

Let $D=(\infty)$, let $\phi_D:X_0(N)\to J_0(N)$ be the map $x\mapsto[x-D]$, and put $\hZ=2\hTh$, where $\hTh$
is the N\'eron--Tate height on $J_0(N)$ attached to the theta divisor. The following is
Theorem~\ref{thm:bog34}, the analog of \cite[Th.~1.1]{BC}.

\begin{theorem}\label{thm:introbog}
Let $r\in\{3,4\}$, $N=p^r$ and $\eta>0$. For every sufficiently large prime $p$, the set
\[
\big\{x\in X_0(N)(\Qb):\ \hZ(\phi_D(x))<(\tfrac12-\eta)\log N\big\}
\]
is finite, but the set
\[
\big\{x\in X_0(N)(\Qb):\ \hZ(\phi_D(x))\le(1+\eta)\log N\big\}
\]
is infinite.
\end{theorem}

For $r\ge5$ the second set is infinite if $1+\eta$ is replaced by $3/2-1/r+\eta$, and both assertions hold
if $\Fc_r/(eg_r)\to r-2$ (Corollary~\ref{cor:higher}). Without this hypothesis,
Theorem~\ref{thm:explicit} gives for all $p\ge5$ and $r\ge3$ an explicit $\Bc_{p,r}>0$ such that
only finitely many $x$ satisfy $\hTh(\phi_D(x))\le\Bc_{p,r}/(8(g-1))$; here $\Bc_{p,r}/(8(g-1))\to1/16$. It uses
the lower bounds of Wilms \cite{W1,W2} and Cinkir \cite{Cin}. The Bogomolov conjecture itself was proved
by Ullmo \cite{Ull} and Zhang \cite{Zha2}, but not effectively. For $r\ge5$ the evaluation of $\Fc_r$ requires
the trees removed by pruning, which are not determined by the pruned graph \cite[\S1.1]{Hel}.

\subsection{Acknowledgements.} D. B. is supported by ANRF grant ANRF/ARGM/2025/000421/MTR. D. D. is supported by the DST-INSPIRE(IF210621) Fellowship by the Government of India.
\subsection{AI Disclosure.} We computed a semistable model of $X_0(p^r)$ for small $r$, bypassing wild ramification, but for $X_0(p^r)$ with large $r$ it became computationally difficult. We used  ChatGPT 6.3 Astra to  handle complexity. We  also discussed with Claude the discussion of many concepts. We are uploading this version to arXiv as an initial draft and will revise it further. The authors take full responsibility for the contents of this paper.
\section{Semistable models}\label{sec:ss}

Let $p\ge5$ be a prime and let $r\ge3$. We write $X=X_0(p^r)$ and $\kappa=\Fpb$. We first choose
a number field $K$ over which the minimal regular model of $X$ is semistable. We then
determine the effect of the base change on the outer components of the special fiber
and on the components meeting them. Throughout, the components and intersections
of a special fiber are taken over $\kappa$.

Put $q=p^2$ and $m=(q-1)/2$. Choose $\alpha_1$ with $\alpha_1^{q-1}=p$, put $\Pi=-\alpha_1^{m}$, and
choose successively $\alpha_2,\dots,\alpha_{r-1}$ satisfying
\begin{equation}\label{eq:alpha}
\alpha_{i+1}(\alpha_{i+1}^{m}+\Pi)^2=\alpha_i\qquad(1\le i\le r-2).
\end{equation}
Let $\zeta_{p+1}$ be a primitive $(p+1)$st root of unity. We take
\[
K'=\Q(\alpha_1,\dots,\alpha_{r-1}),\qquad K=K'(\zeta_{p+1}).
\]
Write $e=(p^2-1)p^{2r-4}$ and $s=\varphi(p+1)/2$. There is a unique prime $\fp$ of $K'$ above $p$.
In $\OO_K$ we have
\begin{equation}\label{eq:split}
\fp\OO_K=\fp_1\cdots\fp_s,\qquad p\OO_K=(\fp_1\cdots\fp_s)^e,\qquad \OO_K/\fp_i\simeq\F_{p^2}.
\end{equation}

Indeed, $T^{q-1}-p$ is Eisenstein at $p$. If $\alpha_i$ is a uniformizer at the prime of the field
$\Q(\alpha_1,\dots,\alpha_i)$ above $p$, then
\[
T^{q}+2\Pi T^{m+1}+\Pi^2T-\alpha_i
\]
is Eisenstein at that prime. Induction gives $[K':\Q]=e$ and total ramification at $p$.
Every subfield of $K'$ is totally ramified there, whereas $\Q(\zeta_{p+1})$ is unramified there.
Their intersection is $\Q$. Since $p$ has order two modulo $p+1$, the residue degree is two
and \eqref{eq:split} follows. In particular, the primes $\fp_i$ are conjugate under $\Gal(K/K')$.

\begin{theorem}\label{thm:ss}
The minimal regular model $\X=\X_0(p^r)$ over $\OO_K$ is semistable. Its
fibers away from $p$ are smooth. The geometric fibres over the $\fp_i$ are isomorphic to one
another.
\end{theorem}

Here, semistability means that every geometric fiber is reduced and has at worst
ordinary double points. We do not require all branches of a node to be defined over
the residue field. We make no minimality assertion for the field $K$. At the end of the
section we distinguish the explicit fibres at $r=3,4$ from the information on the dual
graph available for arbitrary $r$.

\begin{proof}[Proof of Theorem~\ref{thm:ss}]
Fix $\fp_i$ and write $F=K_{\fp_i}$. Let $U/\Q_p$ be the unramified
quadratic extension, so that $U=\Q_p(\zeta_{p+1})$, and put $L=U(\Pi)$; recall that $\Pi^2=p$. Thus $L$ is
the compositum of the three quadratic extensions of $\Q_p$. Its uniformizer is $\Pi$ and its
residue field has order $q$.

Consider the Lubin--Tate polynomial $P(T)=\Pi T+T^{q}$ over $\OO_L$. Take $\theta$ with
$\theta^2=\alpha_{r-1}$. The identity $P(T)^2=T^2\big(\Pi+(T^2)^m\big)^2$ gives
\[
\big(P^{\circ j}(\theta)\big)^2=\alpha_{r-1-j}\quad(0\le j\le r-2),\qquad P^{\circ(r-1)}(\theta)=0.
\]
The last equality follows from $\Pi+\alpha_1^{m}=0$. Thus $\theta$ is a primitive $\Pi^{r-1}$-division point.
The backward recursion recovers all the $\alpha_i$ from $\theta^2$ and $\Pi$, so $F=L(\theta^2)$.

By Lubin--Tate theory \cite[Ch.~I, \S3]{Mil},
\[
\Gal(L(\theta)/L)\simeq\OO_L^\times/(1+\Pi^{r-1}\OO_L).
\]
Since $P$ is odd, the endomorphism $[-1]$ is $T\mapsto-T$. Its fixed field is $F$. Consequently
the subgroup of units corresponding to $F$ under local reciprocity is
\begin{equation}\label{eq:Hr}
H_r=\{\pm1\}(1+\Pi^{r-1}\OO_L)=\{u\in\OO_L^\times:\ u^2\in1+\Pi^{r-1}\OO_L\}.
\end{equation}
The last equality uses $p\ne2$. Adjoining the maximal unramified extension to $F$
therefore gives the class field over $L$ attached to $H_r$ viewed as a subgroup of $L^\times$.

Krir's theorems \cite[\S3, Ths.~1--2]{Kr} give semistable reduction of $J_0(p^r)$ over this class
field. Its residue field is algebraically closed. The criterion of Deligne and Mumford \cite[Th.~2.4]{DM}
gives semistable reduction of $X$ there. By \cite[Cor.~10.3.36(c)]{Liu} it descends
first to $F$ and then to $\OO_{K,\fp_i}$. The curve has good reduction away from $p$ \cite{KM,Ed}. The
assertion about the minimal regular model follows from \cite[Th.~10.3.34]{Liu}. Conjugacy
and uniqueness of this model give the last assertion.
\end{proof}

\parhead{Comparison with the square level}For $r=2$, Banerjee and Chaudhuri \cite[(1.1), \S2]{BC}
use $\Q(\zeta_{p+1},\alpha_1^2)$, of ramification index $m$. For $r=3$ one adjoins $\alpha_1$ and one
root of $T(T^m-\alpha_1^m)^2=\alpha_1$. Every further step has degree $p^2$. At the cubic level \eqref{eq:Hr}
recovers the unit condition of \cite[Th.~5.2]{CM}.

\parhead{The special fibre before base change}Let $\X^{\mathrm{Ed}}$ be the regular model obtained
by resolving the coarse modular model as in \cite[\S\S1.1, 1.3--1.4]{Ed}. There are $r+1$ principal
components $C_{a,b}$ with $a+b=r$. Each reduced component is a projective line. Put
\[
\mu_i=\varphi(p^i),\qquad \mu_0=1,\qquad \mult(C_{a,b})=\mu_{\min(a,b)}.
\]
Write $S$ for the set of supersingular $j$-invariants, $h=\#S$, $k=\lfloor p/12\rfloor$, and $w_j=
\#\Aut(E_j)/2$ for $j\in S$. There are $k$ values different from $0,1728$. Write $\epsilon_2$ and $\epsilon_3$
for the indicators that $1728$ and $0$, respectively, are ordinary. Thus $\epsilon_2=1$ if and only if
$p\equiv1\pmod4$, and $\epsilon_3=1$ if and only if $p\equiv1\pmod 3$.

\begin{table}[ht]
\caption{The four cases for the geometric special fibre. Entries count points.}\label{tab:cases}
\small
\begin{tabular*}{\textwidth}{@{\extracolsep{\fill}}cccccc@{}}
\toprule
$p$ & $w_j=1$ & $w_j=2$ & $w_j=3$ & $h$ & $(\epsilon_2,\epsilon_3)$\\
\midrule
$12k+1$ & $k$ & $0$ & $0$ & $k$ & $(1,1)$\\
$12k+5$ & $k$ & $0$ & $1$ & $k+1$ & $(1,0)$\\
$12k+7$ & $k$ & $1$ & $0$ & $k+1$ & $(0,1)$\\
$12k+11$ & $k$ & $1$ & $1$ & $k+2$ & $(0,0)$\\
\bottomrule
\end{tabular*}
\end{table}

If $ab>0$ and $\epsilon_2=1$, the component $C_{a,b}$ meets an exceptional line $E_{a,b}$ of
multiplicity $\mu_{\min(a,b)}/2$ and self-intersection $-2$. For $\epsilon_3=1$ it likewise meets a line
$F_{a,b}$ of multiplicity $\mu_{\min(a,b)}/3$ and square $-3$. Each of these lines belongs to just one
principal component.

\newcommand{\incpanel}[3]{
\begin{tikzpicture}[x=0.74cm,y=0.85cm,cv]
  \foreach \xx in {0,1,2,3} \draw (\xx,0.2) -- (\xx,3.3);
  \draw (-0.45,2.9) -- (3.4,2.9);  \node[lab,left] at (-0.45,2.9) {$L_1$};
  \draw (-0.45,2.15) -- (3.4,2.15); \node[lab,left] at (-0.45,2.15) {$L_k$};
  \node[lab] at (1.5,2.55) {$\vdots$};
  \ifnum#2=1 \draw (-0.45,1.25) -- (3.4,1.25); \node[lab,left] at (-0.45,1.25) {$E$};
  \else \foreach \xx in {1,2} \draw (\xx-0.3,1.25) -- (\xx+0.3,1.25); \node[lab,left] at (0.6,1.25) {$E$};\fi
  \ifnum#3=1 \draw (-0.45,0.6) -- (3.4,0.6); \node[lab,left] at (-0.45,0.6) {$F$};
  \else \foreach \xx in {1,2} \draw (\xx-0.3,0.6) -- (\xx+0.3,0.6); \node[lab,left] at (0.6,0.6) {$F$};\fi
  \node[lab] at (1.5,-0.35) {$p=12k+#1$};
\end{tikzpicture}}

\begin{figure}[ht]
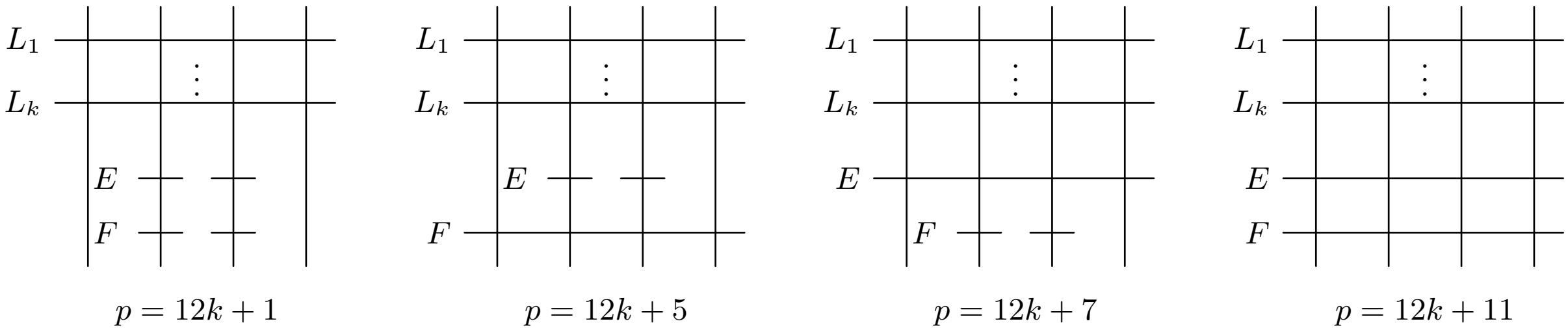

\centering
\incpanel{1}{0}{0}\hfill\incpanel{5}{0}{1}\hfill\incpanel{7}{1}{0}\hfill\incpanel{11}{1}{1}
\caption{At level $p^3$, with each supersingular configuration to a single
row. The four columns are $C_{3,0},C_{2,1},C_{1,2},C_{0,3}$. Short line are separate ordinary exceptional
lines. A long $E$ or $F$ denotes the region over $1728$ or $0$. There are exactly $k$ rows $L_i$,
and none when $k=0$.}\label{fig:incidence}
\end{figure}

For general $r$ there are $r+1$ columns. The following calculation expands each long
row of Figure~\ref{fig:incidence} into the curves that it represents.

\parhead{Blowing up the supersingular points}Set $b=\lfloor(r-1)/2\rfloor$, $d_i=p^{r-2i}$
for $0\le i\le b$, and write $C_i^+=C_{r-i,i}$, $C_i^-=C_{i,r-i}$. For even $r$ there is also the middle
component $C_*=C_{r/2,r/2}$. At a point $j\in S$ of weight one, Edixhoven's local equation
\cite[\S1.1.5]{Ed} over $W=W(\kappa)$ is $W[[x,y]]/(f_0+pf_1)$, with $f_1$ a unit. Modulo $p$, up to a
unit, we have
\begin{equation}\label{eq:f0}
\bar f_0=D\prod_{i=0}^{b}(y-x^{d_i})^{\mu_i}(x-y^{d_i})^{\mu_i},\qquad
D=\begin{cases}1& r\text{ odd},\\[2pt](x-y)^{\mu_{r/2}}& r\text{ even}.\end{cases}
\end{equation}
For $i<l$ the intersection number of $C_i^+$ and $C_l^+$ is $d_l$, since $\kappa[[x]]/(x^{d_i}-x^{d_l})$ has
length $d_l$. The same holds on the other side. Two branches in different directions meet
with intersection number one.

The first blow-up introduces a line of multiplicity
\[
M=2\sum_{i=0}^{b}\mu_i+\mathbf 1_{2\mid r}\,\varphi\big(p^{\lfloor r/2\rfloor}\big)=
\begin{cases}2p^{(r-1)/2}& r\text{ odd},\\[2pt](p+1)p^{r/2-1}& r\text{ even}.\end{cases}
\]
In the chart $y=xv$ the positive branches are $v=x^{d_i-1}$. The other chart gives the
negative branches. The diagonal, when present, meets the new line at $v=1$.

\begin{table}[ht]
\caption{The centre and the exponents at either end, before the side blow-ups.}\label{tab:centre}
\small
\begin{tabular*}{\textwidth}{@{\extracolsep{\fill}}lccc@{}}
\toprule
$j\in S$ & Central lines & Multiplicity $D_0$ of each & $c_i$\\
\midrule
$j\ne0,1728$ & one & $M$ & $d_i-1$\\
$1728$ & one & $M/2$ & $(d_i-1)/2$\\
$0$, $r$ even & one & $M/3$ & $(d_i-1)/3$\\
$0$, $r$ odd & two & $p^b$ & $(d_i-2)/3$\\
\bottomrule
\end{tabular*}
\end{table}

For the last three rows the centre is already present in the resolution of the quotient
\cite[Figs.~1.3.2.3, 1.3.4.1, 1.3.5.3]{Ed}. For the scalar action of order $w$ the coordinates are
$z=x^w$, $v=y/x$. In the last row they are $z=x^3$, $v=y/x^2$ at the positive end. The
two central lines in that row meet once. In all rows the equations at a side are $z=0$
for the central line and $v=z^{c_i}$ for $C_i^\pm$.

\parhead{The exceptional chains}Fix a side and put $D_0$ equal to the multiplicity in Table~\ref{tab:centre}.
Blow up the common point on this side $c_1$ times, always following $C_0^\pm$. Denote the
successive lines by $L_1^\pm,\dots,L_{c_1}^\pm$, suppressing $j$. At the $a$th step the chart is $v=z^av_a$.
A branch still passing through the centre has strict transform $v_a=z^{c_i-a}$. Thus $C_i^\pm$
for $i\ge1$ leaves the chain at $a=c_i$, where $v_a=1$. At the last step $C_0^\pm$ meets $L_{c_1}^\pm$ at
$v_{c_1}=0$. The preceding line meets it at infinity. The support now has strict normal
crossings. Let $\Y$ be the resulting regular model.

\begin{proposition}\label{prop:mult}
The multiplicity of $L_a^\pm$ in $\Y_p$ is
\begin{equation}\label{eq:Da}
D_a=D_0+\sum_{i=0}^{b}\mu_i\min(a,c_i).
\end{equation}
In particular, the line adjacent to $C_i^\pm$ for $1\le i\le b$ has multiplicity $(p+1)p^{r-i-1}/w_j$.
The last line $B_j^\pm=L_{c_1}^\pm$ meets both $C_0^\pm$ and $C_1^\pm$ and has multiplicity $d=(p+1)p^{r-2}/w_j$.
\end{proposition}

\begin{proof}
Each blow-up adds $\sum_{c_i\ge a}\mu_i$ to the previous multiplicity. Summing gives
\eqref{eq:Da}. To evaluate it at $a=c_i$ use $\sum_{l=0}^{i}\mu_l=p^i$ and $\sum_{l=i+1}^{b}\mu_ld_l=p^{r-i-1}-p^{\lfloor r/2\rfloor}$.
Substitution in each row of Table~\ref{tab:centre} gives the result.
\end{proof}

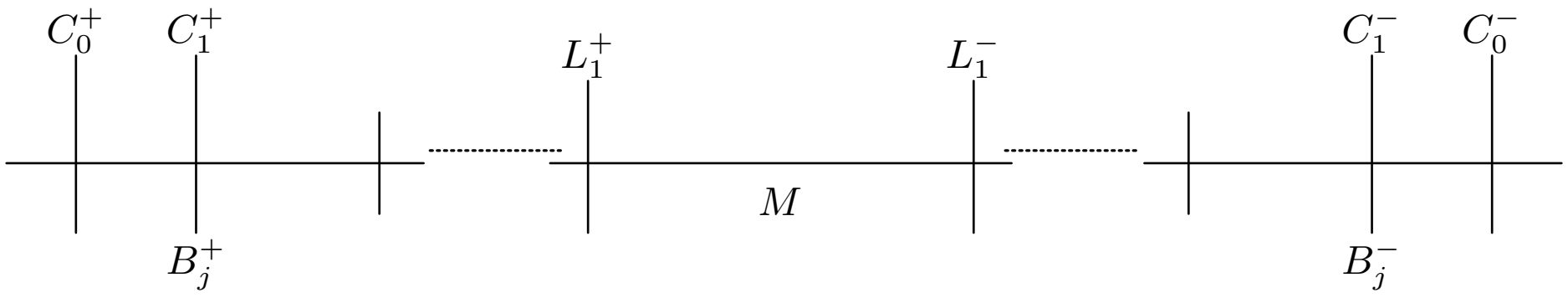
\begin{figure}[ht]
\centering
\begin{tikzpicture}[x=1cm,y=1cm,cv]
  \draw (0,0) -- (3.3,0);
  \draw (0.55,-0.55) -- (0.55,0.85); \node[tlab] at (0.55,1.05) {$C_0^+$};
  \draw (1.5,-0.55) -- (1.5,0.85);  \node[tlab] at (1.5,1.05) {$C_1^+$};
  \draw (2.95,-0.4) -- (2.95,0.4);
  \draw[dotch] (3.35,0.1) -- (4.4,0.1);
  \draw (4.3,0) -- (7.95,0);
  \draw (4.6,-0.55) -- (4.6,0.65); \node[tlab] at (4.6,0.85) {$L_1^+$};
  \draw (7.65,-0.55) -- (7.65,0.65); \node[tlab] at (7.65,0.85) {$L_1^-$};
  \node[tlab] at (6.12,-0.3) {$M$};
  \draw[dotch] (7.9,0.1) -- (8.95,0.1);
  \draw (9.0,0) -- (12.3,0);
  \draw (9.35,-0.4) -- (9.35,0.4);
  \draw (10.8,-0.55) -- (10.8,0.85); \node[tlab] at (10.8,1.05) {$C_1^-$};
  \draw (11.75,-0.55) -- (11.75,0.85); \node[tlab] at (11.75,1.05) {$C_0^-$};
  \node[tlab] at (1.5,-0.8) {$B_j^+$};
  \node[tlab] at (10.8,-0.8) {$B_j^-$};
\end{tikzpicture}
\caption{One supersingular row of $\Y_p$ for $r=3$ and $w_j=1$. Solid lines are curves,
crossings are intersections and dotted portions stand for the intermediate chains. The middle
line has multiplicity $2p$.}\label{fig:Yrow}
\end{figure}

For instance, when $r=3$ and $w_j=1$, we have $c_1=p-1$, $D_a=(a+2)p$. If the central line is
called $L_{j,1}$ and $L_a^\pm$ is renamed $L^\pm_{j,a+1}$, the two last lines are $L^\pm_{j,p}$. Each has square $-1$ on
$\Y$.

\parhead{Base change and normalization}Put
\[
\Zc=\Y\times_{\Spec\Z}\Spec\OO_K,\qquad \nu:\Zt\longrightarrow\Zc
\]
for the base change and its normalization. Work at one $\fp_i$ and let $R$ be the completion
of the strict henselization of $\OO_{K,\fp_i}$. Write $\pi=\alpha_{r-1}$, so $p=c\pi^e$ for $c\in R^\times$. Excellence
permits the normalization to be computed after completion \cite[IV$_2$, \S7.8]{EGA}. At a
geometric point where two components of multiplicities $a,b$ meet, the completed ring
has the form
\[
A=R[[x,y]]/(x^ay^b-\eta\pi^e),\qquad \eta\in R[[x,y]]^\times.
\]
At a smooth point of the support set $b=0$. If $p\nmid a$, the change of parameter $x\mapsto x\eta^{-1/a}$
removes the unit, by Hensel's lemma. When both multiplicities are divisible by $p$ the
unit must be retained unless a separate argument supplies a root.

\begin{lemma}\label{lem:tame}
Suppose $p\nmid a$ and $a\mid e$. If $b=0$ the normalization consists of $a$ smooth
branches. If $b>0$ and $b\mid e$, put $\delta=\gcd(a,b)$, $A_0=a/\delta$, $B_0=b/\delta$ and $n=e/\lcm(a,b)$.
The normalization consists of $\delta$ branches, each with completed local ring
\begin{equation}\label{eq:node}
R[[u,v]]/(uv-\pi^n).
\end{equation}
Up to roots of unity the map is $x=u^{B_0}$, $y=v^{A_0}$.
\end{lemma}

\begin{proof}
For $b=0$, factor $x^a-\pi^e$ into the factors $x-\zeta\pi^{e/a}$ for $\zeta\in\mu_a(R)$. For $b>0$
the factors are $x^{A_0}y^{B_0}-\zeta\pi^{e/\delta}$ with $\zeta^\delta=1$. An $A_0$th root of $\zeta$ may be absorbed in
$x$. The proposed map for each factor is finite since $u,v$ are integral and the series
can be grouped by the powers of $u,v$ modulo $B_0,A_0$. To see injectivity, reduce source
monomials $x^iy^j$ until $i<A_0$ or $j<B_0$. The integers $B_0i-A_0j$ for these pairs are
distinct. After using $uv=\pi^n$, the images therefore have distinct signed exponents.
Uniqueness of the expansion in $1,u^i,v^j$ for $i,j>0$ follows by reduction modulo $\pi$ and
induction. In the fraction field
\[
u^{B_0}=x,\qquad u^{A_0}=\pi^{nA_0}/y.
\]
Since $\gcd(A_0,B_0)=1$, these equations recover $u$, and then $v$. The target is a normal
domain by Serre's criterion, being a hypersurface regular off its closed point. These
finite birational maps give the normalization.
\end{proof}

The integer $n$ is the thickness of the node. The special fibre of \eqref{eq:node} is reduced for
every $n$. The total space is regular at this point precisely when $n=1$.

\parhead{The two outer pairs of principal components}Fix $j\in S$, put $w=w_j$, and let
\[
l=p-1,\qquad d=\frac{(p+1)p^{r-2}}{w},\qquad B=B_j^+\text{ or }B_j^-.
\]
The sign on the adjacent principal curves is understood. We have $\gcd(l,d)=2$. Indeed
the prime-to-$p$ part of $d$ is an even divisor of $p+1$ in each of the three cases. Both $l$
and $d$ divide $e$.

\begin{table}[ht]
\caption{Local rings on $\Zt$ above the indicated intersections on $\Y$. Each of the points counted
has equation $uv=\pi^n$.}\label{tab:outer}
\small
\begin{tabular*}{\textwidth}{@{\extracolsep{\fill}}lccr@{}}
\toprule
Intersection & $(a,b)$ & Points & Thickness $n$\\
\midrule
$C_0^\pm,B_j^\pm$ & $(1,d)$ & $1$ & $w(p-1)p^{r-2}$\\
$C_1^\pm,B_j^\pm$ & $(l,d)$ & $2$ & $2wp^{r-2}$\\
$C_1^\pm,E$ if $\epsilon_2=1$ & $(l,l/2)$ & $l/2$ & $e/l$\\
$C_1^\pm,F$ if $\epsilon_3=1$ & $(l,l/3)$ & $l/3$ & $e/l$\\
\bottomrule
\end{tabular*}
\end{table}

For example at $C_0^\pm\cap B$ the equation is $xy^d=\pi^e$. Adjoining $u=\pi^{e/d}/y$ gives
$x=u^d$ and $uy=\pi^{e/d}$. At $C_1^\pm\cap B$ the two factors have equations $x^{l/2}y^{d/2}=\pm\pi^{e/2}$.
Lemma~\ref{lem:tame} applies to both. These calculations use a root of a unit of order prime to $p$,
even though $p$ divides $d$.

\parhead{Degrees at a generic point}Let $\Gamma$ be a component of $\Y_p$ of multiplicity $D$. For
each $\Delta$ over it let $m_\Delta$ be its multiplicity on $\Zt$ and set $f_\Delta=[\kappa(\Delta):\kappa(\Gamma)]$. We shall
use
\begin{equation}\label{eq:degree}
\sum_{\Delta\mapsto\Gamma}m_\Delta f_\Delta=D.
\end{equation}
Indeed, over the completed unramified base the finite map has generic degree $e$. If $e_\Delta$
denotes the ramification index of the generic discrete valuation rings, orders of $p$ give
$De_\Delta=em_\Delta$. Now use $\sum e_\Delta f_\Delta=e$. In particular each of $C_0^\pm$ has just one component
above it, mapping isomorphically onto the original line.

\parhead{The first inner components}Write $C=C_1^+$ or $C_1^-$, and choose a parameter $z$
at the generic point of $C$. Write $p=z^lu$ with $u$ a unit. Since $p=c\pi^e$, the residue of
$\pi^{e/l}/z$ satisfies
\begin{equation}\label{eq:residue}
T^l=\bar u/\bar c\quad\text{over }\kappa(C).
\end{equation}
Changing $z$ changes the right hand side by an $l$th power. At any point of $C$ its order
modulo $l$ is the multiplicity of the other component through the point, or zero if there
is none. This follows by choosing a local equation for $C$ at the point.

\begin{proposition}\label{prop:inner}
Over $C$ there are two components, each of multiplicity one and
degree $l/2$ over $C$. Their smooth projective normalizations have the same genus $\gamma_1$,
given by
\begin{equation}\label{eq:gamma1}
2\gamma_1-2=-2N+h(N-1)+\epsilon_2\,\frac N2+\epsilon_3\,\frac{2N}{3},\qquad N=\frac{p-1}{2}.
\end{equation}
\end{proposition}

\begin{proof}
The right hand side of \eqref{eq:residue} has even divisor. Indeed the supersingular orders
have greatest common divisor two with $l$, and the ordinary exceptional orders, when
present, are $l/2$ or $l/3$, both even in the cases in which they occur. Since $C\simeq\PP^1_\kappa$, the
function is a square. At each supersingular point the order of its square root is prime
to $N$. The two degree-$N$ factors are consequently irreducible. They are separable, and
lifting at the generic point gives the two branches. Equivalently the two points in the
second row of Table~\ref{tab:outer} are totally ramified with index $N$ over $C$. Formula \eqref{eq:degree} leaves
no further component.

On either cover there is total ramification over $S$. The indices over ordinary $1728$ and
$0$ are respectively $2$ and $3$ when these points are present. The tame Riemann--Hurwitz
formula gives \eqref{eq:gamma1}.
\end{proof}

Above a line $E$ adjacent to $C$, the residue equation has exponent $l/2$ and its only
neighbouring multiplicity is $l$. It therefore splits completely. There are $l/2$ rational
lines of degree one above $E$, and similarly $l/3$ above $F$. After resolution, each such
line has a single neighbour of multiplicity one and hence square $-1$. Contracting it
and then its chain removes this ordinary exceptional configuration.

\parhead{The last exceptional line on either side}The following calculation exhibits
both parts of the function field extension. Write $n_j=(p+1)/w_j$, so that $d=n_jp^{r-2}$.

\begin{proposition}\label{prop:last}
There is a unique component $\widetilde B$ above $B=B_j^\pm$. It has multiplicity
one. The map of the smooth projective normalization of $\widetilde B$ to $B$ has separable degree
$n_j$, inseparable degree $p^{r-2}$ and source genus
\begin{equation}\label{eq:gj}
g_j=\frac{n_j-2}{2}.
\end{equation}
\end{proposition}

\begin{proof}
The last line has square $-1$ on $\Y$. Its three neighbours have multiplicities
$1,p-1,d-p$, by intersecting $B$ with the whole fibre. Choose a coordinate $X$ on $B$
putting their intersections at $0,1,\infty$ in that order. As in \eqref{eq:residue}, write $p=z^du$ at the
generic point. The residue $Y$ of $\pi^{e/d}/z$ satisfies $Y^d=\bar u/\bar c$. The orders of the right
hand side modulo $d$ are $1,p-1,-p$. As $B$ is a projective line, rescaling $Y$ by a rational
function gives
\begin{equation}\label{eq:YdX}
Y^d=X(X-1)^{p-1}.
\end{equation}
This polynomial is Eisenstein at $X=0$. Thus every residue extension contains a
field of degree $d$. By \eqref{eq:degree} there is exactly one component and \eqref{eq:YdX} gives its entire
function field.

Put $V=Y^{p^{r-2}}$. The field $\kappa(X,V)$ is the tame subextension of degree $n_j$. The cover
is ramified only above $0,1,\infty$, with respectively $1,2,1$ points there, since $\gcd(n_j,p-1)=
2$ and $\gcd(n_j,p)=1$. Riemann--Hurwitz gives
\[
2g-2=-2n_j+(n_j-1)+(n_j-2)+(n_j-1)=n_j-4.
\]
The remaining extension is purely inseparable. For a one-variable function field $F$ over
the perfect field $\kappa$ one has $[F:F^{p^a}]=p^a$. Consequently $\kappa(X,V)=\kappa(X,Y)^{p^{r-2}}$. The
smooth curves differ by a Frobenius twist and have the same genus.
\end{proof}

For $w_j=1$ the tame equation is especially simple. Put $V'=V/(X-1)$ and
$R_0=(X+1)/(X-1)$. Then $4(V')^{p+1}=R_0^2-1$. The genus in \eqref{eq:gj} is geometric.
Singularities of an intermediate special fibre can change its arithmetic genus.

\parhead{Components farther along the chain}There is a related calculation for every
$2\le i\le\lfloor r/2\rfloor$. Let $B_i$ be the exceptional curve meeting $C_i^+$, or the central curve
meeting $C_*$ if $2i=r$. Fix $j$ and put
\[
d_i'=n_jp^{r-i-1},\qquad a=p^{i-1}.
\]
Here $d_i'$ is the multiplicity of $B_i$, including the central case by Table~\ref{tab:centre}. When $2i<r$,
the two adjacent lines in the chain have multiplicities $d_i'-p^i$ and $d_i'+p^{i-1}$. Indeed the
sum of the multiplicities of the branches still following the centre is $p^i$ just before separation
and $p^{i-1}$ immediately afterwards. For $2i=r$ both neighbours have multiplicity $d_i'+p^{i-1}$,
congruent to $d_i'-p^i$ modulo $d_i'$.

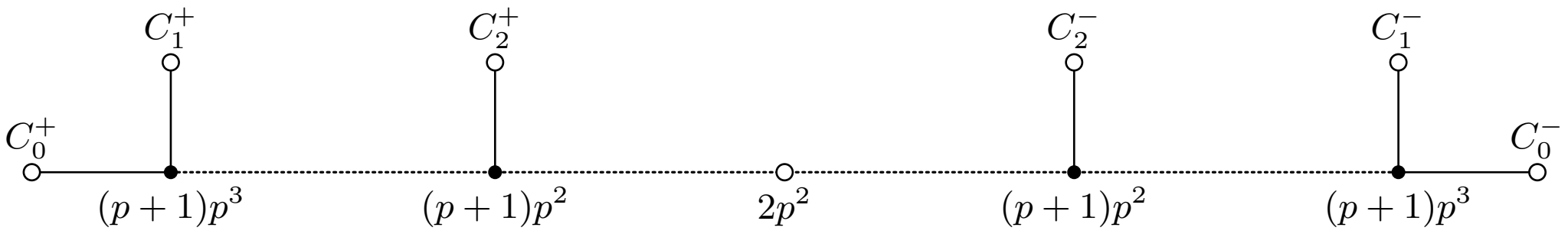
\begin{figure}[ht]
\centering
\begin{tikzpicture}[x=1cm,y=1cm,cv]
  \draw (0,0) -- (1.2,0);
  \draw[dotch] (1.2,0) -- (11.8,0);
  \draw (11.8,0) -- (13,0);
  \foreach \xx/\lb/\nm in {1.2/{(p+1)p^3}/{C_1^+},4.0/{(p+1)p^2}/{C_2^+},9.0/{(p+1)p^2}/{C_2^-},11.8/{(p+1)p^3}/{C_1^-}}{
    \draw (\xx,0) -- (\xx,0.9);
    \node[ov] at (\xx,0.95) {};
    \node[tlab] at (\xx,1.25) {$\nm$};
    \node[fv] at (\xx,0) {};
    \node[tlab] at (\xx,-0.3) {$\lb$};}
  \node[ov] at (0,0) {};    \node[tlab] at (0,0.3) {$C_0^+$};
  \node[ov] at (13,0) {};   \node[tlab] at (13,0.3) {$C_0^-$};
  \node[ov] at (6.5,0) {};  \node[tlab] at (6.5,-0.3) {$2p^2$};
\end{tikzpicture}
\caption{The two attachment depths on $\Y_p$ for $r=5$, $w_j=1$. The dotted intervals
indicates chains. The displayed numbers are multiplicities before base change.}\label{fig:depths}
\end{figure}

On $B_i$ place the three attachments at $0,1,\infty$ in the order of their multiplicities
$d_i'+a$, $(p-1)a$, $d_i'-pa$ modulo $d_i'$. As in the proof of Proposition~\ref{prop:last}, each component
$\Delta$ over $B_i$ has in its function field a solution of
\[
Y^{d_i'}=\big(X(X-1)^{p-1}\big)^{a}.
\]
Taking the unique $a$th root in characteristic $p$ gives $Y^{n_jp^{r-2i}}=X(X-1)^{p-1}$. This
defines a subfield $M_\Delta$ of degree $d_i'/a$ over $\kappa(B_i)$ by the valuation at zero. Its smooth
projective curve has genus $g_j$, by the same Frobenius calculation as above. Equation
\eqref{eq:degree} gives the exact residual degree constraint
\begin{equation}\label{eq:resdeg}
\sum_{\Delta\mapsto B_i}m_\Delta[\kappa(\Delta):M_\Delta]=p^{i-1}.
\end{equation}
Thus the residue equation determines the full extension for $i=1$. Already for $i=2$, that is,
for the central curve when $r=4$ and for $B_2$ when $r=5$ (Figure~\ref{fig:depths}), it leaves a factor $p$
to account for. This is where the local unit and higher terms of the equation enter.

\parhead{Passage to the minimal regular model}There is a distinction at this point
between $p^2$ and higher powers. For the square level the normalized charts used in \cite[\S2]{BC}
already have reduced fibres. The following computation explains why we cannot
make that inference from Table~\ref{tab:outer} here.

\begin{proposition}\label{prop:nonred}
Suppose $p\ge13$ and $r\ge3$. The special fibre of $\Zt$ over $\fp_i$ has a
component of multiplicity greater than one.
\end{proposition}

\begin{proof}
There is a $j\in S$ of weight one. If $r=2b+1$, take the line $L^+_{p-4}$ in \eqref{eq:Da}. Since
$c_b=p-1$, its multiplicity is $D=(p-2)p^b$. If $r=2b+2$, take $L_1^+$. Its multiplicity is
$D=(p+2)p^b$. In either case $D\nmid e$, since $p^2-1$ is congruent to $3$ modulo $p-2$ and
modulo $p+2$. At every component above this line, $De_\Delta=em_\Delta$ implies
\[
D/\gcd(D,e)\mid m_\Delta.\qedhere
\]
\end{proof}

For $p=13$, $r=3$ we find $D=143$, $e=28\thinsep392$. Every component over this line
has multiplicity divisible by $11$. The strict transform retains this multiplicity under
resolution.

Resolve the singularities of $\Zt$ to get a proper regular model $\W$. Such a resolution
exists for this excellent arithmetic surface \cite[Ch.~8, \S3]{Liu}. Contract vertical exceptional
curves of the first kind until the model is relatively minimal. Each contraction reduces
the number of components, and uniqueness identifies the result with $\X$. Theorem~\ref{thm:ss}
now gives semistability. In this argument there is no requirement that $\W$ itself be
semistable.

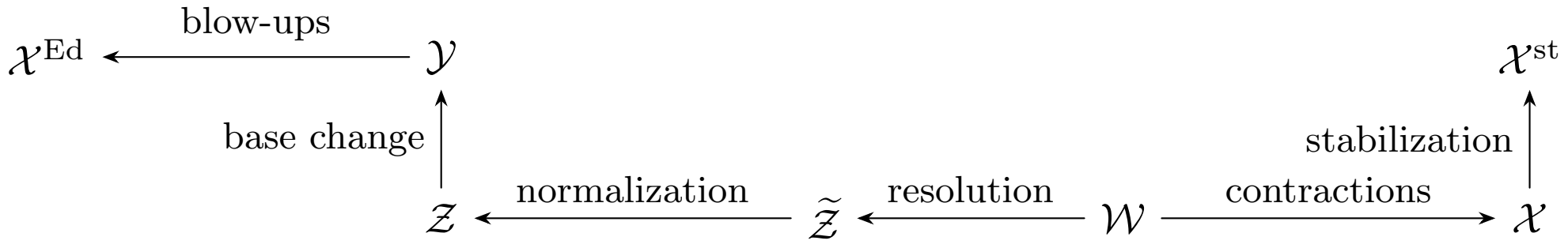
\begin{figure}[ht]
\centering
\begin{tikzpicture}[x=1cm,y=1cm,font=\small]
  \node (XEd) at (0,0) {$\X^{\mathrm{Ed}}$};
  \node (Y) at (3.3,0) {$\Y$};
  \node (Xst) at (12.4,0) {$\X^{\mathrm{st}}$};
  \node (Z) at (3.3,-1.35) {$\Zc$};
  \node (Zt) at (6.5,-1.35) {$\Zt$};
  \node (W) at (9.0,-1.35) {$\W$};
  \node (X) at (12.4,-1.35) {$\X$};
  \draw[-{Stealth[length=4pt]}] (Y) -- node[above,tlab]{blow-ups} (XEd);
  \draw[-{Stealth[length=4pt]}] (Z) -- node[left,tlab]{base change} (Y);
  \draw[-{Stealth[length=4pt]}] (Zt) -- node[above,tlab]{normalization} (Z);
  \draw[-{Stealth[length=4pt]}] (W) -- node[above,tlab]{resolution} (Zt);
  \draw[-{Stealth[length=4pt]}] (W) -- node[above,tlab]{contractions} (X);
  \draw[-{Stealth[length=4pt]}] (X) -- node[left,tlab]{stabilization} (Xst);
\end{tikzpicture}
\caption{Morphisms of models. The vertical arrow on the right contracts the rational chains
of the semistable minimal regular model.}\label{fig:models}
\end{figure}

Alternatively, start with the stable model $\X^{\mathrm{st}}$. Resolving its nodes produces $\X$
directly. We use this description to count the rational curves in the special fibre.

\parhead{The double points of the stable model}Write $\Dc=\X^{\mathrm{st}}_\kappa$ for the geometric
stable fibre at $\fp_i$. If $P$ is a double point of $\Dc$, then, over $R$, its completed equation has
the form
\[
uv=a_P,\qquad a_P\in\mathfrak m_R\setminus\{0\}.
\]
Normalize $v_p$ by $v_p(p)=1$. Write $\lambda_P=v_p(a_P)$ for the width of the corresponding
annulus and $n_P=e\lambda_P$ for the thickness. Multiplying $v$ by a unit gives $uv=\pi^{n_P}$.
The pre-image of $P$ under the minimal resolution consists of $n_P-1$ projective lines
of multiplicity one and square $-2$ \cite[Cor.~10.3.25]{Liu}. For $n_P=1$ there is nothing to
resolve.

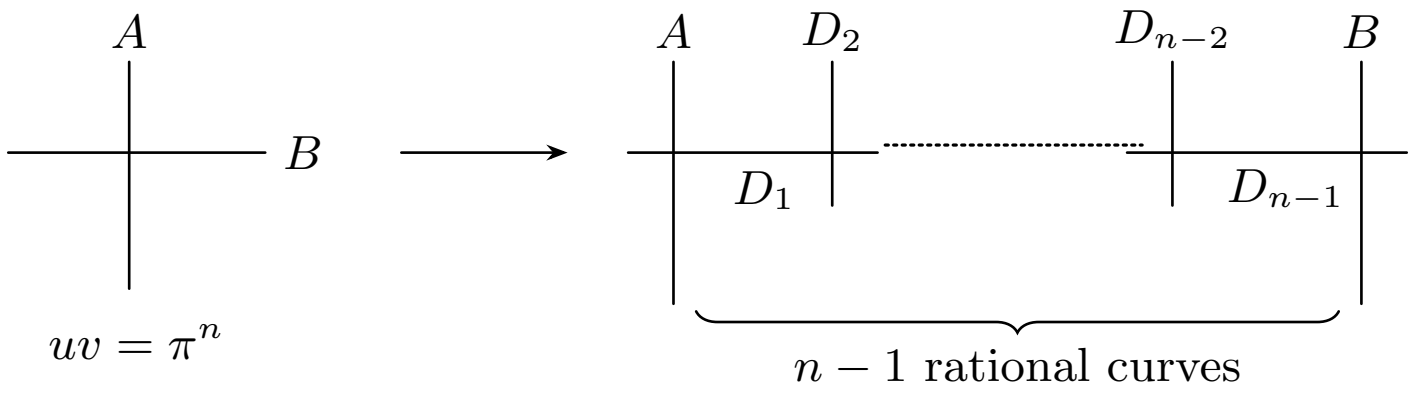
\begin{figure}[ht]
\centering
\begin{tikzpicture}[x=1cm,y=1cm,cv]
  \draw (0.8,-0.5) -- (0.8,1.0); \node[tlab] at (0.8,1.2) {$A$};
  \draw (0,0.4) -- (1.7,0.4);   \node[tlab] at (1.95,0.4) {$B$};
  \node[tlab] at (0.85,-0.85) {$uv=\pi^n$};
  \draw[-{Stealth[length=4pt]}] (2.6,0.4) -- (3.7,0.4);
  \draw (4.4,-0.6) -- (4.4,1.0); \node[tlab] at (4.4,1.2) {$A$};
  \draw (4.1,0.4) -- (5.75,0.4); \node[tlab] at (5.0,0.15) {$D_1$};
  \draw (5.45,0.05) -- (5.45,1.0); \node[tlab] at (5.45,1.2) {$D_2$};
  \draw[dotch] (5.8,0.45) -- (7.5,0.45);
  \draw (7.7,0.05) -- (7.7,1.0); \node[tlab] at (7.7,1.2) {$D_{n-2}$};
  \draw (7.4,0.4) -- (9.25,0.4); \node[tlab] at (8.45,0.15) {$D_{n-1}$};
  \draw (8.95,-0.6) -- (8.95,1.0); \node[tlab] at (8.95,1.2) {$B$};
  \draw[decorate,decoration={brace,amplitude=4pt,mirror}] (4.55,-0.65) -- (8.8,-0.65)
     node[midway,below=3pt,tlab]{$n-1$ rational curves};
\end{tikzpicture}
\caption{Resolution of a double point, drawn for a long chain. Each successive pair of curves
has intersection number one.}\label{fig:resolution}
\end{figure}

Indeed blowing up $(u,\pi)$ produces one regular chart and a chart $(u/\pi)v=\pi^{n_P-1}$.
Iterating gives the chain in Figure~\ref{fig:resolution}. All remaining rational components of the stable
fibre have at least three points above the nodes on their normalizations. Thus the
resulting regular model contains no exceptional curve of the first kind.

\parhead{Intersection numbers}If $\Gamma$ is a component of a regular model with fibre $\sum_\Lambda m_\Lambda\Lambda$,
the identity $\Gamma\cdot\div(\pi)=0$ gives
\begin{equation}\label{eq:selfint}
\Gamma^2=-\frac{1}{m_\Gamma}\sum_{\Lambda\ne\Gamma}m_\Lambda(\Gamma\cdot\Lambda).
\end{equation}
In particular for a smooth component of a reduced nodal fibre its square is minus the
number of intersections with other components, counted with multiplicity. If $\Dc$ has $V$
components and $E_0$ nodes, the numbers for the minimal regular fibre are
\[
V_{\mathrm{reg}}=V+\sum_P(n_P-1),\qquad E_{\mathrm{reg}}=E_0+\sum_P(n_P-1)=\sum_Pn_P.
\]
A path of consecutive nodes therefore has total length the sum of their thicknesses. A
path length alone does not specify the intermediate curves.

\parhead{The part of the dual graph common to all exponents}We use a vertex for
each irreducible component of $\Dc$ and one edge for each node. Lengths are measured
in units of $v_p(\pi)$. Delete trees meeting the rest of the graph in only one point and
suppress vertices of valence two, adding lengths along the resulting paths. This is the
pruned skeleton in \cite[\S2.1]{Hel}. Its first Betti number equals that of the full graph. In
this operation a vertex of positive genus may disappear.

\begin{theorem}[Helminck]\label{thm:hel}
For $p\ge13$, use the $2r$ labels $P_0,P_r,P_i^+,P_i^-$ $(1\le i<r)$.
For each $j\in S$ form the path
\[
P_0,\ V_{j,1},\ V_{j,2},\dots,\ V_{j,r-1},\ P_r
\]
and join $P_i^+$ and $P_i^-$ to $V_{j,i}$. Identify equally labelled $P$'s for the different $j$. After
pruning, this is the metric graph of \cite[Th.~4.9, Rem.~4.13, Lem.~4.16]{Hel}. The lengths
in the tree over $j$ are given by Table~\ref{tab:lengths}.
\end{theorem}

\begin{figure}[ht]
\centering
\begin{tikzpicture}[x=1.12cm,y=1cm,cv]
  \draw (0,0) -- (3.2,0); \draw[dotch] (3.2,0) -- (6.6,0); \draw (6.6,0) -- (10.2,0);
  \foreach \xx/\i in {1.6/1,3.1/2,7.0/{r-2},8.5/{r-1}}{
    \draw (\xx,-1.05) -- (\xx,1.05);
    \node[ov] at (\xx,1.1) {}; \node[tlab] at (\xx,1.42) {$P_{\i}^+$};
    \node[ov] at (\xx,-1.1) {}; \node[tlab] at (\xx,-1.42) {$P_{\i}^-$};
    \node[fv] at (\xx,0) {};}
  \node[ov] at (0,0) {};   \node[tlab] at (0,-0.3) {$P_0$};
  \node[ov] at (10.2,0) {}; \node[tlab] at (10.2,-0.3) {$P_r$};
  \node[tlab] at (0.8,0.25) {$w_jB_r$};
  \node[tlab] at (2.35,0.25) {$w_jA_r$};
  \node[tlab] at (3.55,0.62) {$w_jO_r$};
  \node[tlab] at (9.35,0.25) {$w_jB_r$};
  \node[tlab] at (2.0,-0.28) {$V_{j,1}$};
  \node[tlab] at (8.0,-0.28) {$V_{j,r-1}$};
\end{tikzpicture}
\caption{One local tree. The open circles alone are identified across different supersingular
values. The dots between the middle vertices indicate repetitions of the same construction.}\label{fig:localtree}
\end{figure}
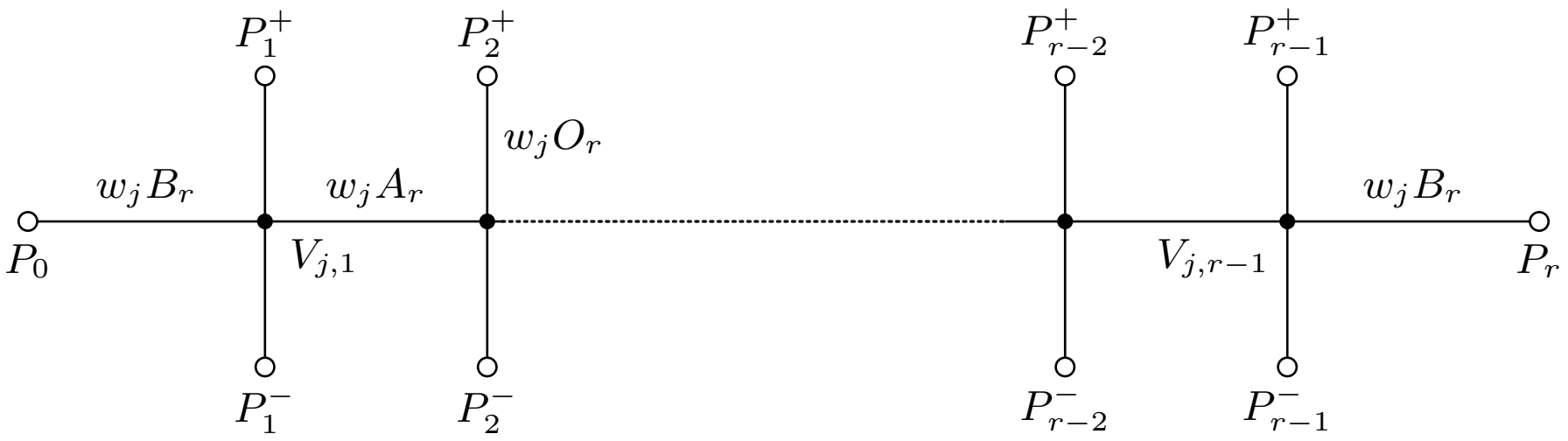

\begin{table}[ht]
\caption{Lengths before identifying the endpoints and suppressing vertices.}\label{tab:lengths}
\small
\begin{tabular*}{\textwidth}{@{\extracolsep{\fill}}lll@{}}
\toprule
Path & Number over $j$ & Length\\
\midrule
Outer paths & $2$ & $w_jB_r=w_j(p-1)p^{r-2}$\\
Paths to $P_i^\pm$ & $2(r-1)$ & $w_jO_r=2w_jp^{r-2}$\\
$V_{j,i}$ to $V_{j,i+1}$ & $r-2$ & $w_jA_r=w_j(p-1)^2p^{r-3}$\\
\bottomrule
\end{tabular*}
\end{table}

There are $2r+h(r-1)$ vertices before pruning and $h(3r-2)$ edges. The graph is
connected. Hence
\begin{equation}\label{eq:b1}
b_1=(2r-1)(h-1).
\end{equation}
For $h=1$ this graph contracts to a point, although the stable fibre can have many
components. For $h=2$ each common endpoint has valence two. The formula for $b_1$
also follows from \cite[Th.~9.4]{MC}.

\parhead{The genera}Write $g_r=g(X_0(p^r))$ and $m_i=\min(i,r-i)$ for $0\le i\le r$. The
modular genus formula \cite[Th.~3.1.1]{DS} gives
\begin{equation}\label{eq:genus}
\begin{aligned}
c_r&=\sum_{i=0}^{r}\varphi(p^{m_i})=\begin{cases}p^{a-1}(p+1)& r=2a,\\[2pt] 2p^a& r=2a+1,\end{cases}\\
g_r&=1+\frac{p^{r-1}(p+1)}{12}-\frac{\epsilon_2}{2}-\frac{2\epsilon_3}{3}-\frac{c_r}{2}.
\end{aligned}
\end{equation}
Indeed the index of $\Gamma_0(p^r)$ is $p^{r-1}(p+1)$, there are $c_r$ cusps and the numbers of elliptic
points of orders two and three are $2\epsilon_2$ and $2\epsilon_3$.

For every $0<i<r$ the two ordinary affinoids indexed by $(r-i,i)$ have good
reduction after a finite extension. Their smooth completions have the genus $\gamma_{m_i}$ of the
Igusa curve $\Ig(p^{m_i})$ \cite[Prop.~3.6, Cor.~3.7]{MC}. These affinoids can be included in a
semistable refinement. More precisely, their points of good reduction give vertices with
these residue curves. Distinct affinoids give distinct vertices. The two outer ordinary
curves are rational. We use Igusa's genus formula in the form of \cite[\S5.3]{Ts}
\begin{equation}\label{eq:igusa}
2\gamma_a-2=\frac{(p-1)(p^{2a-1}-12p^{a-1}+1)}{24}-h\qquad(a\ge1).
\end{equation}
For $a=1$ this agrees with the direct calculation \eqref{eq:gamma1}.

\begin{corollary}\label{cor:Gss}
The sum of the geometric genera remaining after the ordinary
contribution has been removed is
\begin{equation}\label{eq:Gss}
\Gss=g_r-(2r-1)(h-1)-2\sum_{i=1}^{r-1}\gamma_{m_i}.
\end{equation}
\end{corollary}

\begin{proof}
Let $D$ be a connected geometric semistable fibre and let $\rho:\coprod\overline D_v\to D$ be its
normalization. In the exact sequence
\[
0\longrightarrow\OO_D\longrightarrow\rho_*\OO_{\coprod\overline D_v}\longrightarrow\bigoplus_{P\text{ node}}\kappa_P\longrightarrow0
\]
the last map takes the difference of the values on the two branches. Euler characteristics
give $p_a(D)=\sum_vg(\overline D_v)+b_1$. Flatness gives $p_a(D)=g_r$. Subtract the ordinary genera
and use \eqref{eq:b1}. This holds for every $p$: by \cite[Rem.~10.3.19]{Liu} the number $b_1$ is the toric
rank of the reduction of $J_0(p^r)$, which is $(2r-1)(h-1)$ by \cite[Th.~9.4]{MC}. Rational
subdivisions do not change either sum.
\end{proof}

\parhead{Reading the special fibres at levels three and four}We now assume $p\ge13$.
To display the curves that are lost by pruning we use \cite[Th.~9.2, \S9A]{MC} and \cite[Th.~5.13, Tables 1--2]{Ts}.
The following conventions apply in all four congruence classes.
For each $j\in S$ put $n_j=(p+1)/w_j$. The symbols $H_i$ denote curves of genus $n_j/2-1$,
the $Z_i$ are rational, and the $I_i^\pm$ are the ordinary curves of genus $\gamma_{m_i}$. The two outer
columns are denoted by $U_0,U_r$.

\begin{figure}[ht]
\centering
\begin{tikzpicture}[x=1cm,y=1cm,cv]
  \draw (0,0) -- (4.55,0); \node[tlab] at (3.75,-0.25) {$H_1$};
  \foreach \xx/\nm in {0.3/U_0,1.5/I_1^+,2.7/I_1^-}{\draw (\xx,-0.35) -- (\xx,0.75); \node[tlab] at (\xx,0.95) {$\nm$};}
  \draw (4.3,-0.3) -- (4.3,0.9) -- (8.33,0.9) -- (8.33,-0.3);
  \node[tlab] at (4.3,1.15) {$Z_1$};
  \foreach \xx in {5.1,5.5,7.0,7.4} \draw (\xx,0.7) -- (\xx,1.15);
  \node[tlab] at (6.25,1.1) {$\cdots$};
  \node[tlab] at (6.25,1.5) {$2n_j$ curves $T$};
  \draw (8.05,0) -- (12.6,0); \node[tlab] at (8.85,-0.25) {$H_2$};
  \foreach \xx/\nm in {9.9/I_2^+,11.1/I_2^-,12.3/U_3}{\draw (\xx,-0.35) -- (\xx,0.75); \node[tlab] at (\xx,0.95) {$\nm$};}
  \node[tlab] at (6.3,-0.45) {$r=3$};
\end{tikzpicture}
\caption{One row at level $p^3$. The bent lines $Z_1$ is a single rational curve meeting $H_1,H_2$
and the $2n_j$ tails separately.}\label{fig:row3}
\end{figure}
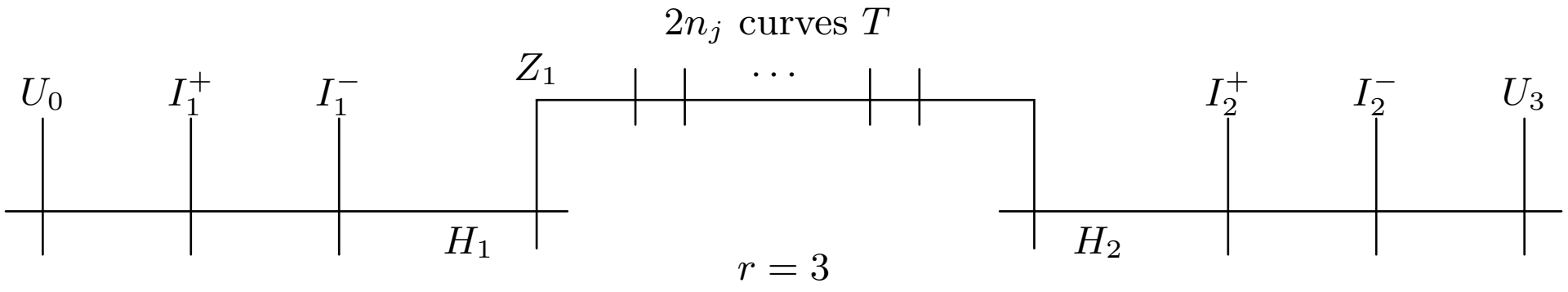

\begin{figure}[ht]
\centering
\begin{tikzpicture}[x=1cm,y=1cm,cv]
  \draw (0,0) -- (3.79,0); \node[tlab] at (2.85,-0.25) {$H_1$};
  \foreach \xx/\nm in {0.35/U_0,1.31/I_1^+,2.27/I_1^-}{\draw (\xx,-0.75) -- (\xx,0.75); \node[tlab] at (\xx,0.95) {$\nm$};}
  \draw (3.54,-0.5) -- (3.54,1.36); \node[tlab] at (3.54,1.58) {$Z_1$};
  \foreach \yy in {1.16,0.86,0.56} \draw (3.24,\yy) -- (3.84,\yy);
  \node[tlab] at (2.65,1.3) {$2n_jT$};
  \draw (3.23,-0.4) -- (9.5,-0.4); \node[tlab] at (7.55,-0.65) {$H_2$};
  \foreach \xx/\nm in {5.6/I_2^+,7.02/I_2^-}{\draw (\xx,-0.9) -- (\xx,0.75); \node[tlab] at (\xx,0.95) {$\nm$};}
  \foreach \xx in {4.44,4.75,7.88,8.18} \draw (\xx,-0.62) -- (\xx,-0.18);
  \node[tlab] at (6.3,-1.1) {$n_j$ curves $D$};
  \draw (9.04,-0.5) -- (9.04,1.36); \node[tlab] at (9.04,1.58) {$Z_2$};
  \foreach \yy in {1.16,0.86,0.56} \draw (8.74,\yy) -- (9.34,\yy);
  \node[tlab] at (9.95,1.3) {$2n_jT$};
  \draw (8.84,0) -- (12.63,0); \node[tlab] at (9.75,-0.25) {$H_3$};
  \foreach \xx/\nm in {10.4/I_3^+,11.36/I_3^-,12.3/U_4}{\draw (\xx,-0.75) -- (\xx,0.75); \node[tlab] at (\xx,0.95) {$\nm$};}
  \node[tlab] at (6.3,1.45) {$r=4$};
\end{tikzpicture}
\caption{One row at level $p^4$. Here $H_2$ meets $Z_1,Z_2$, both $I_2^\pm$ and $n_j$ further tails. Short
repeated lines denote families of disjoint curves.}\label{fig:row4}
\end{figure}
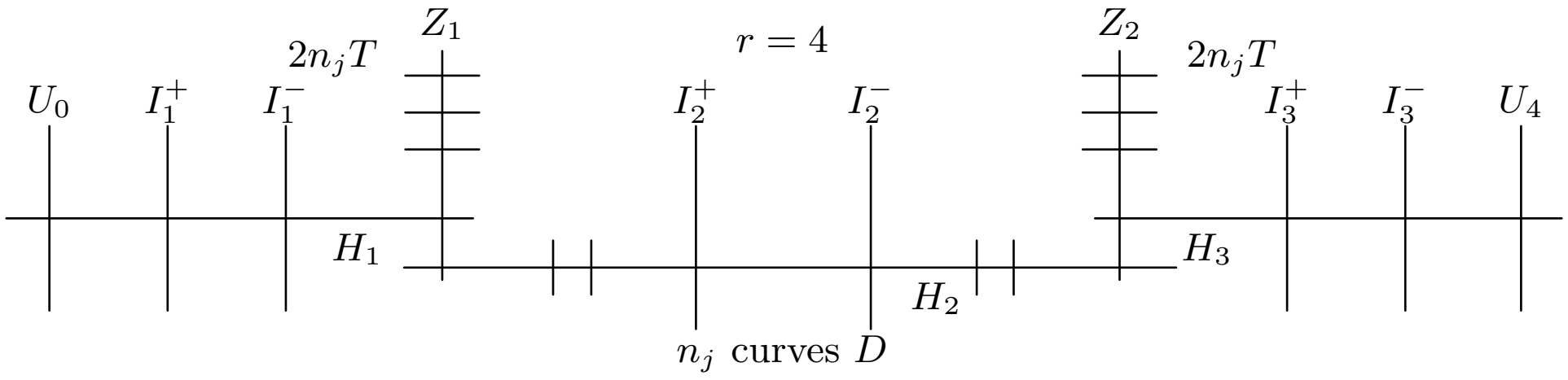

In Figure~\ref{fig:row3} a bend indicates continuation of a single component. In Figure~\ref{fig:row4} each
of $Z_1,Z_2$ meets two consecutive $H$'s. In both figures all crossings of distinct strokes
are transverse. Take one row for every $j$, sharing the ordinary columns. At this stage
we keep the two outer columns even when they are unstable.

The tails $T,D$ are the smooth projective curves given on affine opens by
\[
T:\ y^2=x^p-x,\quad g(T)=\frac{p-1}{2},\qquad D:\ y^p-y=x^{p+1},\quad g(D)=\frac{p(p-1)}{2}.
\]
The first double cover has $p+1$ branch points. The second equation homogenizes to a
smooth plane curve of degree $p+1$. These descriptions give the stated genera.

\parhead{From the pictures to the regular fibre}If $h=1$, delete both rational
outer columns and their incident edges. If $h=2$, each outer column joins two rows.
Suppress this column on the stable model and add the two thicknesses along its path.
It reappears upon resolving this longer node. For $h\ge3$ keep both columns. These
rules concern the unmarked curve. In the range $p\ge13$ the inner ordinary curves have
positive genus.

\begin{table}[ht]
\caption{A single supersingular row. The last two columns count the tails on each indicated
component.}\label{tab:row}
\small
\begin{tabular*}{\textwidth}{@{\extracolsep{\fill}}lccc@{}}
\toprule
$j$ & $g(H_i)$ & $T$ on each $Z_i$ & $D$ on $H_2$ for $r=4$\\
\midrule
$j\ne0,1728$ & $(p-1)/2$ & $2(p+1)$ & $p+1$\\
$1728$ & $(p-3)/4$ & $p+1$ & $(p+1)/2$\\
$0$ & $(p-5)/6$ & $2(p+1)/3$ & $(p+1)/3$\\
\bottomrule
\end{tabular*}
\end{table}

\begin{table}[ht]
\caption{Node thicknesses for $w_j=1$ over $K$. The counts are per row before
stabilization of the outer columns.}\label{tab:thick}
\small
\begin{tabular*}{\textwidth}{@{\extracolsep{\fill}}lcccc@{}}
\toprule
 & \multicolumn{2}{c}{$r=3$} & \multicolumn{2}{c}{$r=4$}\\
\cline{2-3}\cline{4-5}
Pair & Count & $n_P$ & Count & $n_P$\\
\midrule
Outer column, $H$ & $2$ & $p(p-1)$ & $2$ & $p^2(p-1)$\\
$I_i^\pm,H_i$ & $4$ & $2p$ & $6$ & $2p^2$\\
$H,Z$ & $2$ & $(p-1)^2/2$ & $4$ & $p(p-1)^2/2$\\
$Z,T$ & $2(p+1)$ & $(p^2-1)/4$ & $4(p+1)$ & $p(p^2-1)/4$\\
$H_2,D$ & $0$ & --- & $p+1$ & $p^2(p-1)$\\
\bottomrule
\end{tabular*}
\end{table}

Table~\ref{tab:thick} uses the widths of \cite[\S5.4, Tables 4--5]{Ts}. At level $p^4$ the ramification index
used there is $p^3(p^2-1)$. Our field has index $p^4(p^2-1)$, so the thicknesses at this level
must be multiplied by $p$. For example the width $1/(4p^3)$ gives $n_P=p(p^2-1)/4$. For
$w_j>1$, the first three thicknesses are multiplied by $w_j$. In particular two consecutive
$H,Z$ edges contribute $w_jA_r$. The last two rows involve the attached tails. For these
we use only the weight-one values in our numerical computations.

The sum of the genera in a single supersingular row of weight $w$ is
\begin{equation}\label{eq:rowgenus}
G^{(3)}_w=p\,\frac{p+1}{w}-2,\qquad G^{(4)}_w=\frac{(p^2+3p-1)(p+1)}{2w}-3.
\end{equation}
These follow by adding the genera in Table~\ref{tab:row} and those of its tails. The following four
cases give the gluing of the rows.

\newcommand{\cubrow}[3]{%
  \draw (-0.3,#1) -- (2.93,#1);
  \draw (2.78,#1-0.3) -- (2.78,#1+0.48) -- (5.76,#1+0.48) -- (5.76,#1-0.3);
  \foreach \xx in {3.31,3.61,5.13,5.43} \draw (\xx,#1+0.28) -- (\xx,#1+0.7);
  \node[tlab] at (4.37,#1+0.62) {$\cdots$};
  \draw (5.55,#1) -- (9.04,#1);
  \node[lab,left] at (-0.35,#1) {$#2$};
  \node[tlab,right] at (9.15,#1) {$#3$};}
\newcommand{\cubcols}[2]{%
  \foreach \xx/\nm in {0/U_0,0.86/I_1^+,1.92/I_1^-,6.77/I_2^+,7.73/I_2^-,8.69/U_3}{%
    \draw (\xx,#2) -- (\xx,#1); \node[tlab] at (\xx,#1+0.22) {$\nm$};}
  \node[tlab,right] at (9.35,#1+0.22) {$(g(H),\#T)$};}

\subsection{Case 1. \texorpdfstring{\boldmath$p=12k+1$}{p=12k+1}}\label{ss:case1}
There are $k$ supersingular values, all of weight one. In
particular there are two ordinary exceptional lines on each inner principal component
of $\Y_p$. On either first inner component the two degree-$6k$ covers have ramification
indices $6k,2,3$ at the supersingular points, $1728$ and $0$, respectively. Thus
\[
2\gamma_1-2=-12k+k(6k-1)+3k+4k,\qquad\gamma_1=3k^2-3k+1.
\]
The curves in Proposition~\ref{prop:last} have genus $6k$. At level $p^3$ the $k$ rows and their ordinary
columns are as follows.

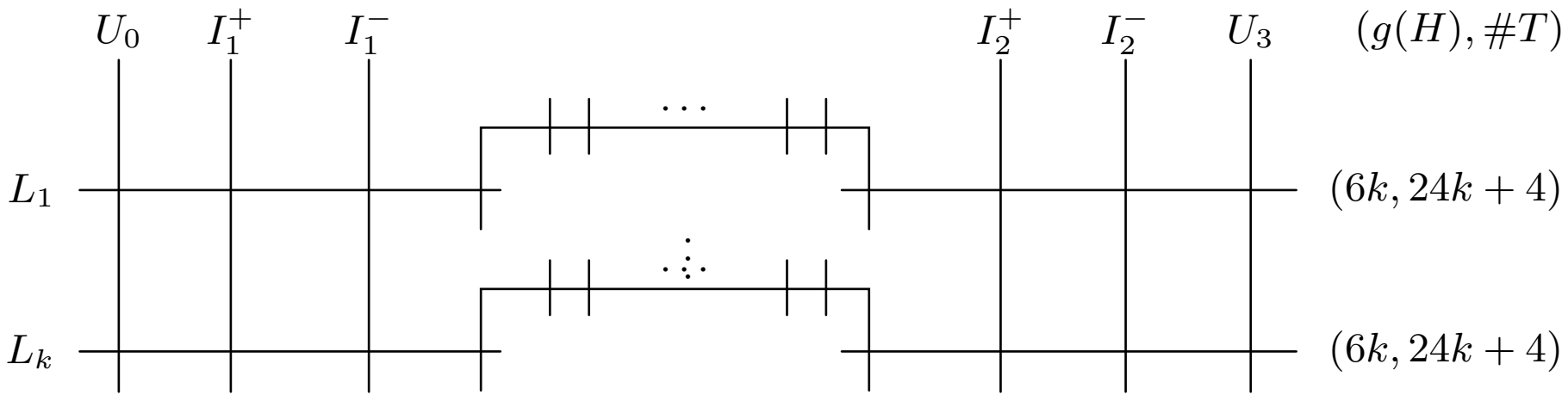
\begin{figure}[ht]
\centering
\begin{tikzpicture}[x=1cm,y=1cm,cv]
  \cubcols{1.0}{-1.55}
  \cubrow{0}{L_1}{(6k,24k+4)}
  \cubrow{-1.24}{L_k}{(6k,24k+4)}
  \node[tlab] at (4.37,-0.42) {$\vdots$};
\end{tikzpicture}
\caption{The cubic level for $p=12k+1$. The first and last of the $k$ rows are shown. For
$k=1$ there is one row, and $U_0,U_3$ do not occur on the stable fibre.}\label{fig:c1}
\end{figure}

For $r=4$ there are two intervening rational curves per row, each meeting $24k+4$
curves of genus $6k$. There are also $12k+2$ curves of genus $6kp$ attached to $H_2$.

\begin{figure}[ht]
\centering
\begin{tikzpicture}[x=1cm,y=0.63cm,cv]
  \foreach \xx/\nm in {0/U_0,0.99/I_1^+,2.0/I_1^-,5.31/I_2^+,6.48/I_2^-,9.82/I_3^+,10.8/I_3^-,11.79/U_4}{%
    \draw (\xx,-5.55) -- (\xx,0.9); \node[tlab] at (\xx,1.25) {$\nm$};}
  \foreach \yy in {0,-2.41}{%
    \draw (-0.3,\yy) -- (3.49,\yy);
    \draw (3.18,\yy+1.08) -- (3.18,\yy-0.55);
    \foreach \t in {0.95,0.66,0.38} \draw (2.9,\yy+\t) -- (3.47,\yy+\t);
    \draw (2.94,\yy-0.42) -- (8.87,\yy-0.42);
    \foreach \xx in {3.98,4.36,7.43,7.81} \draw (\xx,\yy-0.2) -- (\xx,\yy-0.65);
    \draw (8.61,\yy+1.08) -- (8.61,\yy-0.55);
    \foreach \t in {0.95,0.66,0.38} \draw (8.32,\yy+\t) -- (8.89,\yy+\t);
    \draw (8.32,\yy) -- (12.11,\yy);
    \node[tlab] at (5.9,\yy+0.3) {$p+1$};}
  \node[tlab] at (3.18,-1.0) {$2(p+1)$};
  \node[tlab] at (8.61,-1.0) {$2(p+1)$};
  \node[tlab] at (5.9,-1.14) {$\vdots$};
\end{tikzpicture}
\caption{The quartic level for $p=12k+1$, $k>1$. The numbers beside the short lines
count tails per family. The row occurs $k$ times, and its nodes are subdivided as in Table~\ref{tab:thick}.}\label{fig:c1q}
\end{figure}
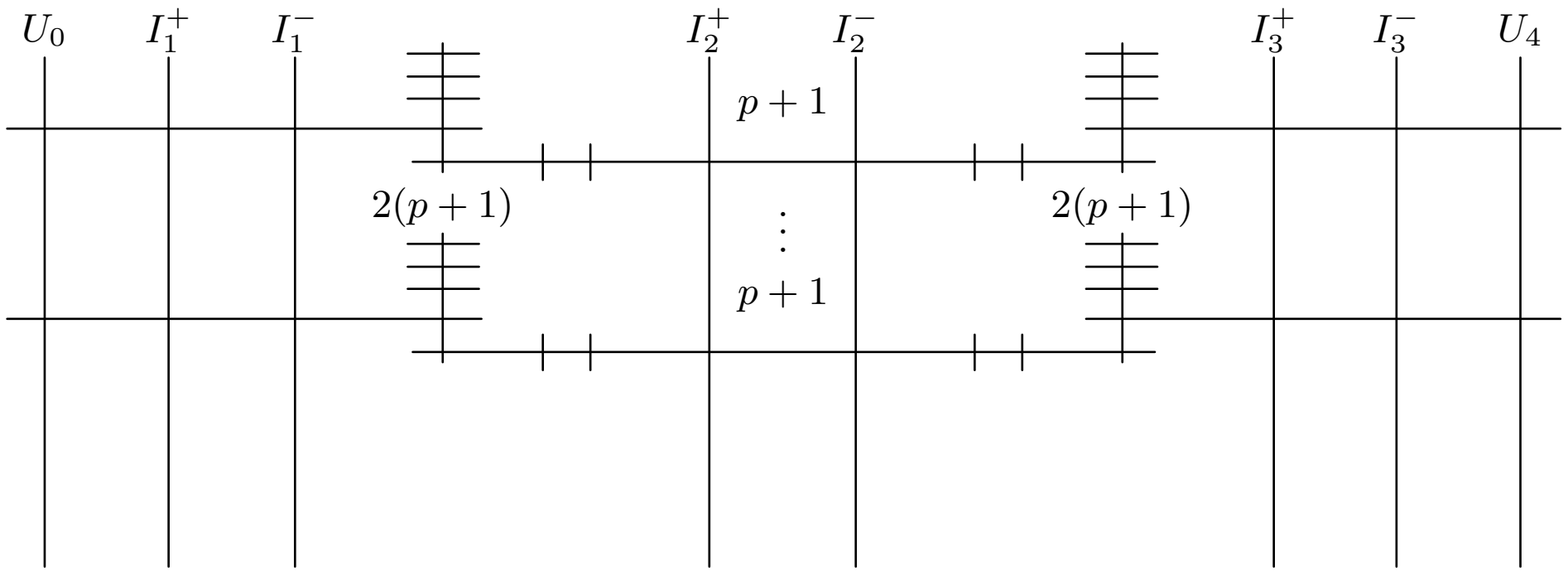

For arbitrary $r$ the number of independent cycles is $(2r-1)(k-1)$. At $p=13$
the pruned skeleton is a point. For instance at $r=3$ the four genus-one ordinary
components, two genus-six curves $H_i$ and $28$ genus-six tails give $4+2\cdot6+28\cdot6=184$.

\parhead{The minimal regular fibre of \texorpdfstring{$X_0(13^3)$}{X0(13\^{}3)}}Here $e=28\thinsep392$, $s=3$ and the residue
field at each of the three primes is $\F_{169}$. The single supersingular row has weight one.
Removing the two outer rational curves leaves two curves $H_i$ of genus six and one
rational curve $Z_1$ between them. In the stable model the four ordinary elliptic curves
meet the $H_i$ in pairs.

Write $A^\pm_{i,a}$ for the lines between $I_i^\pm$ and $H_i$, $B_{i,a}$ for those between $H_i$ and $Z_1$, and
$S_{\ell,a}$ for those between $Z_1$ and the tail $T_\ell$. In each chain the index $a$ starts at the first
component named. Table~\ref{tab:thick} gives
\[
\renewcommand{\arraystretch}{1.3}
\begin{array}{c|ccc}
 & A^\pm_{i,a} & B_{i,a} & S_{\ell,a}\\ \hline
n_P & 26 & 72 & 42\\
\text{range of }a & 1,\dots,25 & 1,\dots,71 & 1,\dots,41.
\end{array}
\]

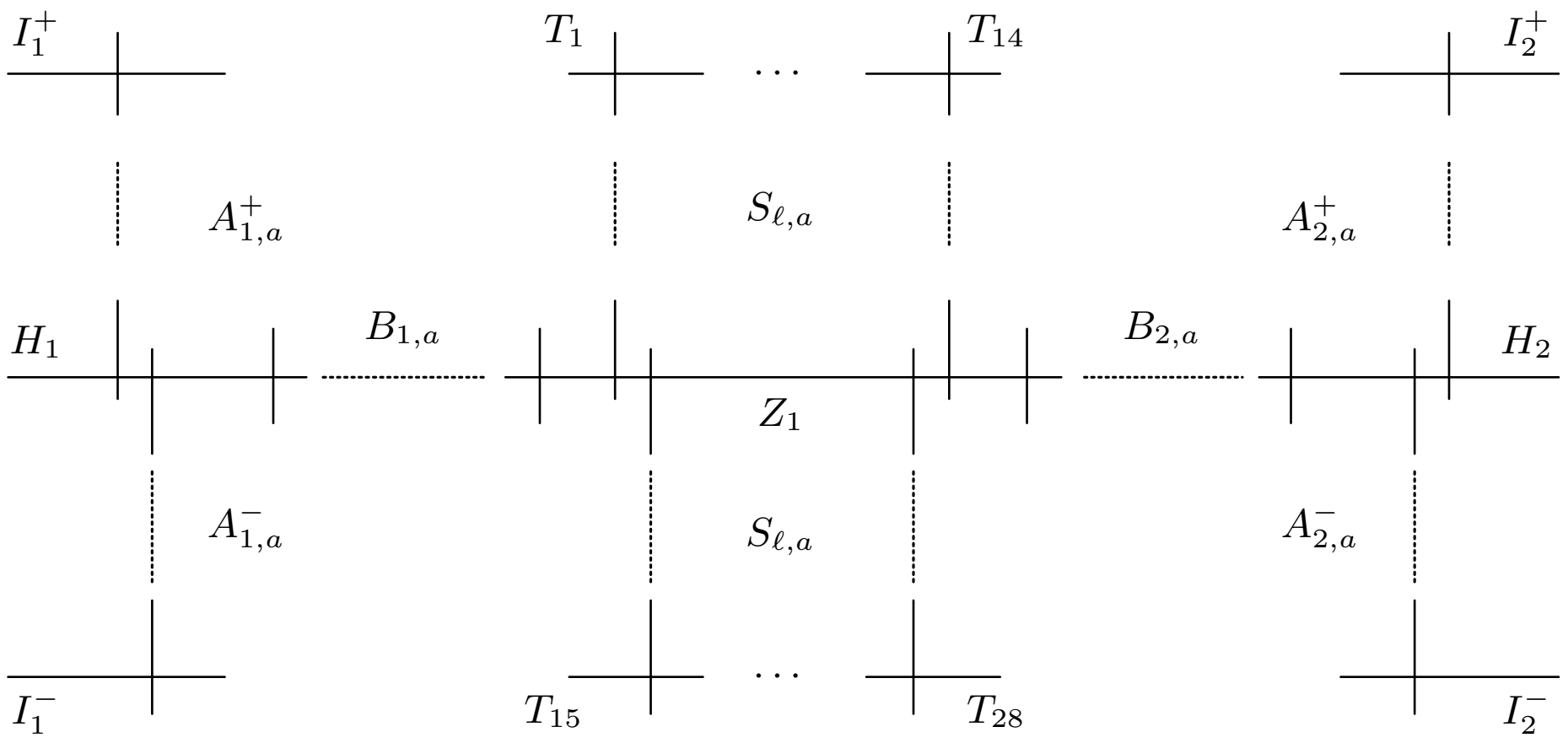
\begin{figure}[ht]
\centering
\begin{tikzpicture}[x=1cm,y=1cm,cv]
  \draw (0,0) -- (2.34,0); \node[tlab] at (0.22,0.28) {$H_1$};
  \draw (0,2.38) -- (1.7,2.38); \node[tlab] at (0.22,2.7) {$I_1^+$};
  \draw (0.86,2.7) -- (0.86,2.06); \draw[dotch] (0.86,1.68) -- (0.86,1.04); \draw (0.86,0.6) -- (0.86,-0.17);
  \node[tlab] at (1.87,1.23) {$A^+_{1,a}$};
  \draw (0,-2.35) -- (1.7,-2.35); \node[tlab] at (0.22,-2.62) {$I_1^-$};
  \draw (1.13,-1.75) -- (1.13,-2.64); \draw[dotch] (1.13,-0.74) -- (1.13,-1.63); \draw (1.13,0.22) -- (1.13,-0.6);
  \node[tlab] at (1.87,-1.18) {$A^-_{1,a}$};
  \draw (2.08,0.38) -- (2.08,-0.36); \draw[dotch] (2.47,0) -- (3.73,0);
  \node[tlab] at (3.1,0.37) {$B_{1,a}$}; \draw (4.17,0.38) -- (4.17,-0.36);
  \draw (3.9,0) -- (8.26,0); \node[tlab] at (6.06,-0.29) {$Z_1$};
  \foreach \xx/\x in {4.4/4.76,6.73/7.38}{\draw (\xx,2.38) -- (\xx+1.05,2.38);
     \draw (\x,2.7) -- (\x,2.06); \draw[dotch] (\x,1.68) -- (\x,1.04); \draw (\x,0.6) -- (\x,-0.17);}
  \foreach \xx/\x in {4.4/5.04,6.73/7.1}{\draw (\xx,-2.35) -- (\xx+1.05,-2.35);
     \draw (\x,-1.75) -- (\x,-2.64); \draw[dotch] (\x,-0.74) -- (\x,-1.63); \draw (\x,0.22) -- (\x,-0.6);}
  \node[tlab] at (6.06,2.38) {$\cdots$}; \node[tlab] at (6.06,-2.35) {$\cdots$};
  \node[tlab] at (4.37,2.72) {$T_1$}; \node[tlab] at (7.75,2.72) {$T_{14}$};
  \node[tlab] at (4.28,-2.62) {$T_{15}$}; \node[tlab] at (7.75,-2.62) {$T_{28}$};
  \node[tlab] at (6.06,1.3) {$S_{\ell,a}$}; \node[tlab] at (6.06,-1.25) {$S_{\ell,a}$};
  \draw (7.99,0.38) -- (7.99,-0.36); \draw[dotch] (8.44,0) -- (9.68,0);
  \node[tlab] at (9.05,0.37) {$B_{2,a}$}; \draw (10.06,0.38) -- (10.06,-0.36);
  \draw (9.81,0) -- (12.16,0); \node[tlab] at (11.91,0.28) {$H_2$};
  \draw (10.45,2.38) -- (12.16,2.38); \node[tlab] at (11.91,2.7) {$I_2^+$};
  \draw (11.3,2.7) -- (11.3,2.06); \draw[dotch] (11.3,1.68) -- (11.3,1.04); \draw (11.3,0.6) -- (11.3,-0.17);
  \node[tlab] at (10.29,1.23) {$A^+_{2,a}$};
  \draw (10.45,-2.35) -- (12.16,-2.35); \node[tlab] at (11.91,-2.62) {$I_2^-$};
  \draw (11.03,-1.75) -- (11.03,-2.64); \draw[dotch] (11.03,-0.74) -- (11.03,-1.63); \draw (11.03,0.22) -- (11.03,-0.6);
  \node[tlab] at (10.29,-1.18) {$A^-_{2,a}$};
\end{tikzpicture}
\caption{Geometric special fibre of the minimal regular model at $p=13$, $r=3$. The $28$ tail
chains are arranged in two groups of $14$. Dotted portions within a chain stand for successive
rational lines.}\label{fig:13cube}
\end{figure}

All the inserted lines have square $-2$. Equation \eqref{eq:selfint} gives $(I_i^\pm)^2=T_\ell^2=-1$,
$H_i^2=-3$ and $Z_1^2=-30$. The curves of square $-1$ here have positive genus, so none
can be contracted to a regular point. The resolution inserts
\[
4\cdot25+2\cdot71+28\cdot41=1\thinsep390
\]
rational curves. Consequently the regular fibre has $35+1\thinsep390=1\thinsep425$ components and
$34+1\thinsep390=1\thinsep424$ nodes. Its dual graph is a tree.

\subsection{Case 2. \texorpdfstring{\boldmath$p=12k+5$}{p=12k+5}}\label{ss:case2}
The point $1728$ is ordinary, whereas $0$ is supersingular.
There are $k$ rows of weight one and one row of weight three, denoted by $F$. Thus
$h=k+1$. On each first inner cover there is ramification of index $2$ over $1728$. At $0$
the ramification is total. Formula \eqref{eq:gamma1} gives
\[
2\gamma_1-2=-2(6k+2)+(k+1)(6k+1)+(3k+1),\qquad\gamma_1=3k^2-k.
\]
At $0$ the multiplicity $d$ in Table~\ref{tab:outer} is $(4k+2)p^{r-2}$. The equations over the outer and
first inner intersections are, respectively,
\[
uv=\pi^{3(p-1)p^{r-2}},\qquad uv=\pi^{6p^{r-2}}\quad\text{at each of two points.}
\]

\begin{figure}[ht]
\centering
\begin{tikzpicture}[x=1cm,y=1cm,cv]
  \cubcols{0.95}{-1.95}
  \cubrow{0}{kL}{(6k+2,24k+12)}
  \cubrow{-1.6}{F}{(2k,8k+4)}
\end{tikzpicture}
\caption{The cubic level for $p=12k+5$. The notation $kL$ means $k$ distinct rows of the
indicated kind. The pair on the right gives the genus of either $H$ and the number of tails on
$Z_1$.}\label{fig:c5}
\end{figure}
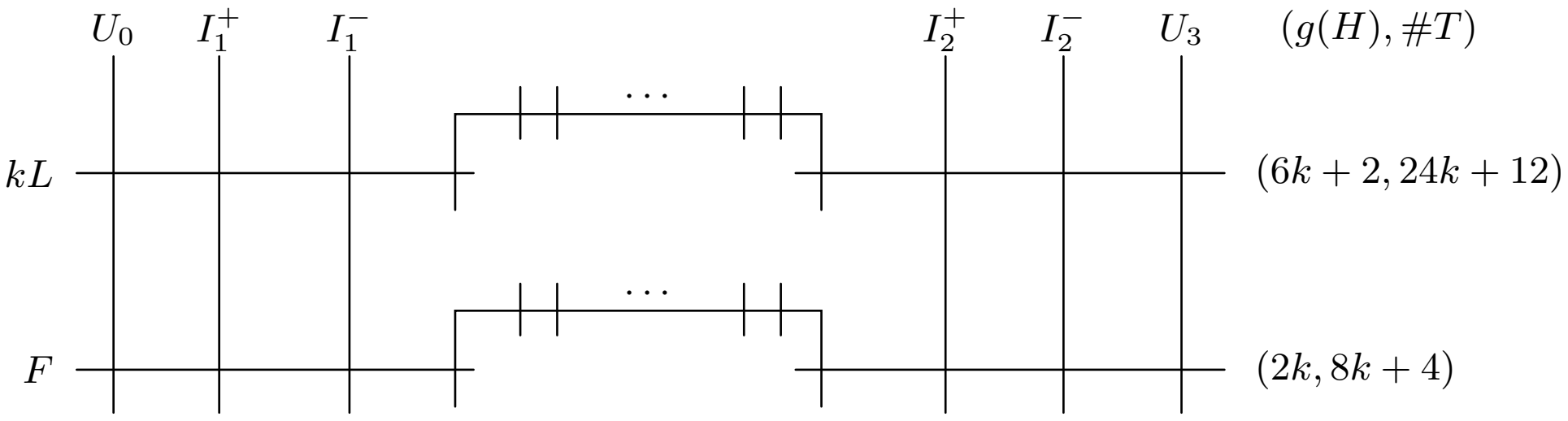

In the row $F$, the two curves $H_i$ have genus $2k$. At level $p^4$ the new middle curve
has the same genus, and $4k+2$ curves $D$ meet it. Every $Z_i$ in this row meets $8k+4$
curves $T$.

\parhead{Example}Take $p=17$. For $r=3$ we have $\gamma_1=2$. The two rows have supersingular
genus sums
\[
G^{(3)}_1=2\cdot8+36\cdot8=304,\qquad G^{(3)}_3=2\cdot2+12\cdot8=100.
\]
The four ordinary components and five independent cycles now give $g_3=304+100+
8+5=417$. Each outer column has valence two. On the stable model each is replaced
by a node of thickness $(1+3)\cdot17\cdot16=1088$.

For general $r$ there are $(2r-1)k$ independent cycles. The path lengths in the
exceptional row are three times those in a weight-one row of Table~\ref{tab:lengths}.

\subsection{Case 3. \texorpdfstring{\boldmath$p=12k+7$}{p=12k+7}}\label{ss:case3}
Now $0$ is ordinary and $1728$ is supersingular. In addition
to the $k$ rows of weight one there is a row $E$ of weight two. On each of the two first
inner covers the ramification index over $0$ is three. At $1728$ it is $6k+3$. We obtain
\[
2\gamma_1-2=-2(6k+3)+(k+1)(6k+2)+2(2k+1),\qquad\gamma_1=3k^2.
\]
The last lines above $1728$ have multiplicity $(6k+4)p^{r-2}$ on $\Y$. The corresponding
completed equations at the intersections with $C_0^\pm$ and $C_1^\pm$ after normalization are
\[
uv=\pi^{2(p-1)p^{r-2}},\qquad uv=\pi^{4p^{r-2}}\quad\text{at each of two points.}
\]

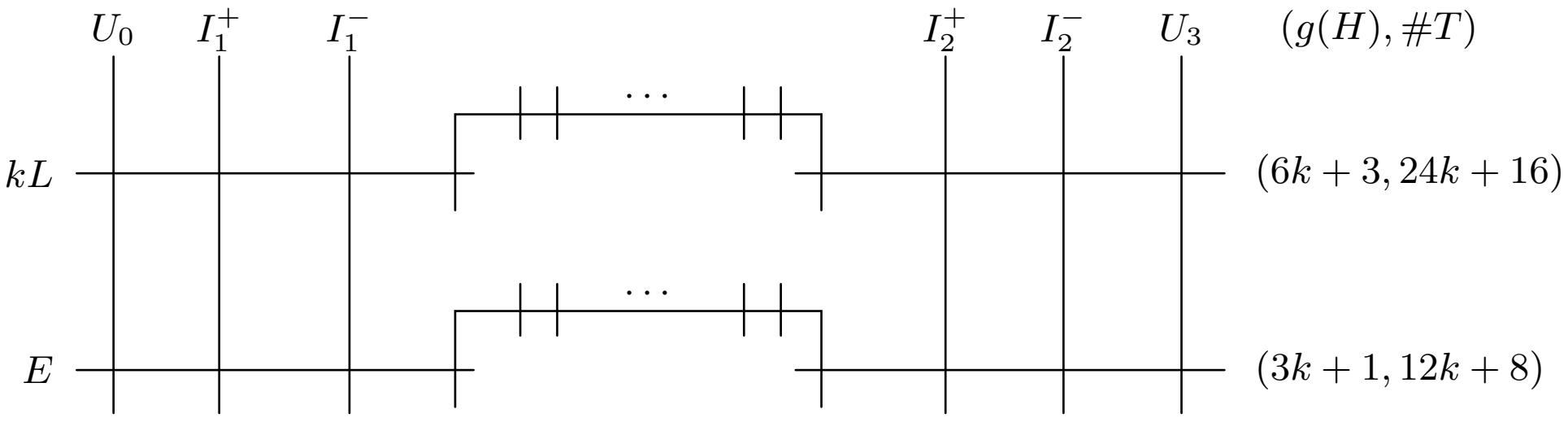
\begin{figure}[ht]
\centering
\begin{tikzpicture}[x=1cm,y=1cm,cv]
  \cubcols{0.95}{-1.95}
  \cubrow{0}{kL}{(6k+3,24k+16)}
  \cubrow{-1.6}{E}{(3k+1,12k+8)}
\end{tikzpicture}
\caption{The cubic level for $p=12k+7$. The weight-two row is drawn separately. Its two
curves $H_i$ have genus $3k+1$.}\label{fig:c7}
\end{figure}

In the row $E$ of the quartic model each of the two rational curves $Z_i$ carries $12k+8$
tails $T$. The component $H_2$ has genus $3k+1$ and carries $6k+4$ tails $D$. In particular
the genus contribution of this row is
\[
3(3k+1)+2(12k+8)(6k+3)+(6k+4)\,\frac{p(p-1)}{2}.
\]

\parhead{Example}For $p=19$ we have $h=2$. At level $p^3$ the two rows contribute
$2\cdot9+40\cdot9=378$ and $2\cdot4+20\cdot9=188$. Including the four ordinary components and
the cycles gives
\[
g_3=378+188+4\cdot3+5=583.
\]
The two outer columns again have valence two. Contracting each on the stable model
gives a node of thickness $(1+2)\cdot19\cdot18=1026$.

For arbitrary $r$ the first Betti number is $(2r-1)k$. The exceptional row doubles
each length in the weight-one tree.

\subsection{Case 4. \texorpdfstring{\boldmath$p=12k+11$}{p=12k+11}}\label{ss:case4}
Both $1728$ and $0$ are supersingular. Thus $h=k+2$.
There are no ordinary exceptional lines. Each of the two first inner covers has degree
$6k+5$ and is totally ramified at the $k+2$ supersingular points. In particular
\[
2\gamma_1-2=-2(6k+5)+(k+2)(6k+4),\qquad\gamma_1=3k^2+2k.
\]
The equations for $E$ and $F$ are precisely those in \S\S\ref{ss:case3} and \ref{ss:case2}, respectively, with the
present value of $p$. The following picture includes both rows.

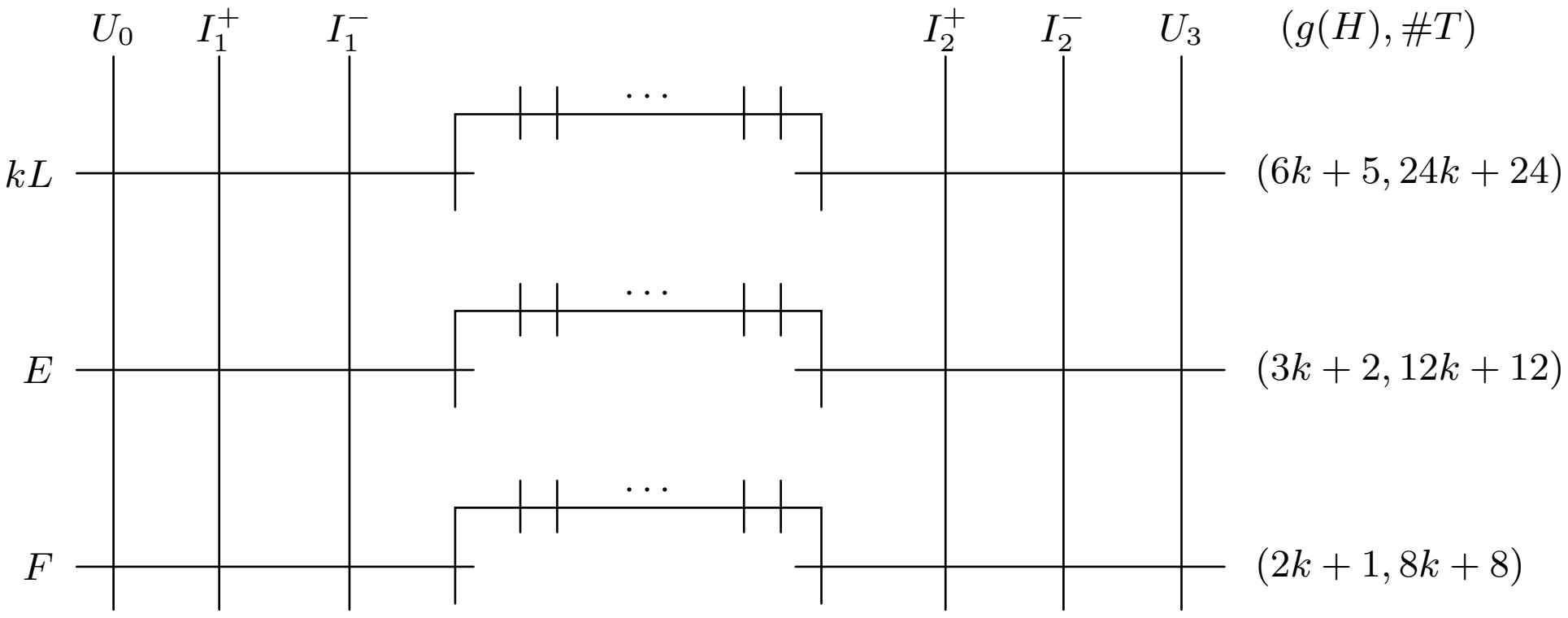
\begin{figure}[ht]
\centering
\begin{tikzpicture}[x=1cm,y=1cm,cv]
  \cubcols{0.95}{-3.55}
  \cubrow{0}{kL}{(6k+5,24k+24)}
  \cubrow{-1.6}{E}{(3k+2,12k+12)}
  \cubrow{-3.2}{F}{(2k+1,8k+8)}
\end{tikzpicture}
\caption{The cubic level for $p=12k+11$. Each individual row meets all six columns, and
distinct rows have no common component apart from the shared columns.}\label{fig:c11}
\end{figure}

For $r=4$, the additional tails $D$ occur in groups of $12k+12$, $6k+6$ and $4k+4$
on the middle $H_2$ in a row of type $L,E,F$, respectively. There are $(2r-1)(k+1)$
independent cycles for every $r$.

\parhead{Example}For $p=23$ the three supersingular rows have weights $1,2,3$. At level $p^3$
their respective contributions to the sum of the genera are
\[
\begin{array}{ll}
L & 2\cdot11+48\cdot11=550,\\
E & 2\cdot5+24\cdot11=274,\\
F & 2\cdot3+16\cdot11=182.
\end{array}
\]
All six ordinary columns remain on the stable fibre. The outer two have genus zero
and the other four have genus five. The result is $g_3=550+274+182+20+10=1036$,
agreeing with \eqref{eq:genus}.

\parhead{A comparison at higher level}For $r=5$ the ordinary genera, in order, are
$0,\allowbreak\gamma_1,\allowbreak\gamma_1,\allowbreak\gamma_2,\allowbreak\gamma_2,\allowbreak\gamma_2,\allowbreak\gamma_2,\allowbreak\gamma_1,\allowbreak\gamma_1,\allowbreak0$. The following is the part of the metric graph obtained
from two supersingular values $j,j'$ before the other rows are added.

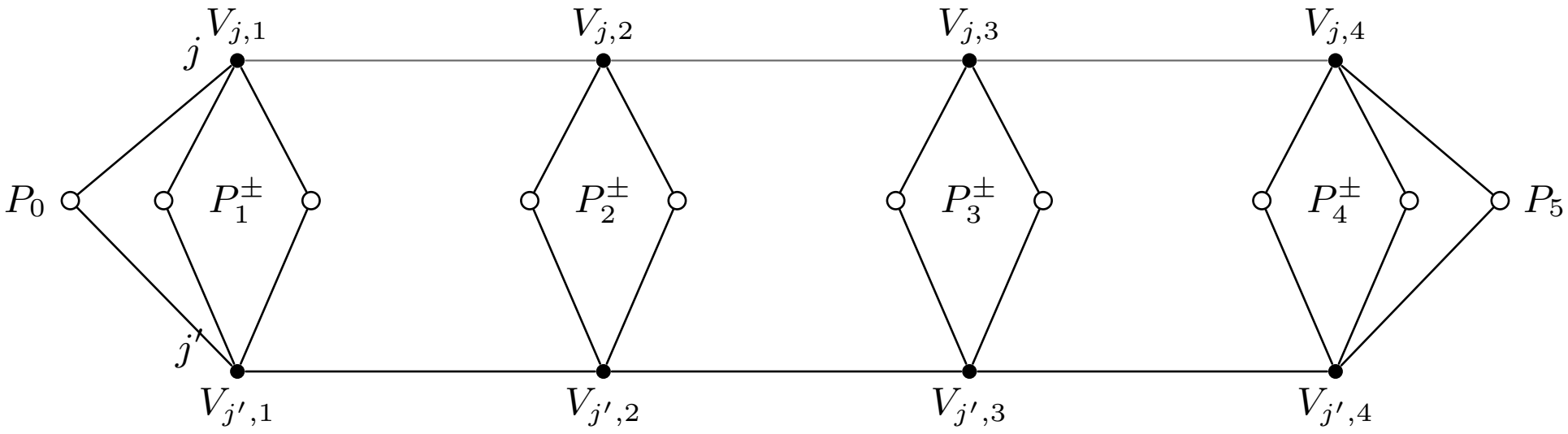
\begin{figure}[ht]
\centering
\begin{tikzpicture}[x=1cm,y=1cm,cv]
  \node[ov] (P0) at (0,0) {}; \node[tlab,left] at (-0.05,0) {$P_0$};
  \node[ov] (P5) at (11.64,0) {}; \node[tlab,right] at (11.69,0) {$P_5$};
  \foreach \x [count=\i] in {1.36,4.34,7.32,10.3}{%
    \node[fv] (a\i) at (\x,1.14) {}; \node[fv] (b\i) at (\x,-1.39) {};
    \node[ov] (p\i) at (\x-0.6,0) {}; \node[ov] (m\i) at (\x+0.6,0) {};
    \draw (a\i) -- (p\i) -- (b\i); \draw (a\i) -- (m\i) -- (b\i);
    \node[tlab] at (\x,0) {$P_{\i}^\pm$};
    \node[tlab] at (\x,1.42) {$V_{j,\i}$}; \node[tlab] at (\x,-1.68) {$V_{j',\i}$};}
  \draw[line width=0.4pt,black!60] (a1) -- (a2) -- (a3) -- (a4);
  \draw (b1) -- (b2) -- (b3) -- (b4);
  \draw (P0) -- (a1); \draw (P0) -- (b1); \draw (a4) -- (P5); \draw (b4) -- (P5);
  \node[tlab] at (1.0,1.2) {$j$}; \node[tlab] at (0.98,-1.2) {$j'$};
\end{tikzpicture}
\caption{Two rows of the pruned graph for $r=5$. Each pair of open circles has labels $P_i^+$
and $P_i^-$. Further rows meet the same ten open circles. The two rows shown already give nine
independent cycles.}\label{fig:r5two}
\end{figure}

For $p=37$ there are three weight-one rows. Here $B_5=1\thinsep823\thinsep508$, $O_5=101\thinsep306$ and
$A_5=1\thinsep774\thinsep224$. In particular $b_1=9(3-1)=18$. The following check separates the
arithmetic genus from the sums of the genera of the components.

\begin{table}[ht]
\caption{Genus check by \eqref{eq:genus}--\eqref{eq:Gss}. The last three columns add to $g_r$.}\label{tab:genuscheck}
\small
\begin{tabular*}{\textwidth}{@{\extracolsep{\fill}}llrrrr@{}}
\toprule
$p$ & $r$ & $g_r$ & $b_1$ & Ordinary genera & $\Gss$\\
\midrule
13 & 3 & 184 & 0 & 4 & 180\\
13 & 4 & 2\thinsep472 & 0 & 1\thinsep026 & 1\thinsep446\\
13 & 5 & 33\thinsep152 & 0 & 2\thinsep048 & 31\thinsep104\\
17 & 5 & 124\thinsep993 & 9 & 6\thinsep288 & 118\thinsep696\\
19 & 5 & 216\thinsep841 & 9 & 9\thinsep960 & 206\thinsep872\\
23 & 5 & 559\thinsep154 & 18 & 21\thinsep820 & 537\thinsep316\\
37 & 5 & 5\thinsep933\thinsep474 & 18 & 150\thinsep704 & 5\thinsep782\thinsep752\\
\bottomrule
\end{tabular*}
\end{table}

When $p\equiv1\pmod{12}$ the supersingular regions are isomorphic after extending
scalars \cite[Prop.~4.2]{MC}. At $p=37$, $r=5$ each therefore accounts for $5\thinsep782\thinsep752/3=
1\thinsep927\thinsep584$ in the sum of the genera. This identity does not determine how that sum is
distributed among the individual components.

\parhead{Counting double points}Let $J_r$ denote the number of geometric double points of
$\X_\kappa$. For $h\ge2$, every edge in the glued graph of Theorem~\ref{thm:hel} belongs to a cycle. The
following estimate therefore holds for every $r\ge3$ in the range $p\ge13$.

\begin{corollary}\label{cor:Jr}
If $h\ge2$, then
\[
J_r\ \ge\ \big(k+2(1-\epsilon_2)+3(1-\epsilon_3)\big)\big(2B_r+2(r-1)O_r+(r-2)A_r\big).
\]
The number of irreducible components of the minimal regular geometric fibre is $J_r+
1-(2r-1)(h-1)$.
\end{corollary}

\begin{proof}
In the regular model every edge has length one. Pruning only removes length
and suppressing vertices preserves total length. Summing Table~\ref{tab:lengths} over $S$ gives the
inequality. The second assertion is Euler's formula for a connected graph together with
\eqref{eq:b1}.
\end{proof}

For instance $J_5\ge29\thinsep340\thinsep408$ when $p=37$. At the two lower levels we can also
count the edges in the attached trees. For $p=12k+1$ put $\delta=0$ if $k=1$ and $\delta=1$
otherwise. Summing Table~\ref{tab:thick} gives
\begin{align*}
J_3/k&=2\delta B_3+4O_3+A_3+2(p+1)(p^2-1)/4,\\
J_4/k&=2\delta B_4+6O_4+2A_4\\
&\qquad+(p+1)p(p^2-1)+(p+1)B_4.
\end{align*}

\begin{table}[ht]
\caption{Numbers of components and nodes at a single prime above $p$.}\label{tab:nodes}
\small
\begin{tabular*}{\textwidth}{@{\extracolsep{\fill}}llrrrr@{}}
\toprule
$p$ & $r$ & Stable vertices & Stable nodes & Regular vertices & $J_r$\\
\midrule
13 & 3 & 35 & 34 & 1\thinsep425 & 1\thinsep424\\
13 & 4 & 81 & 80 & 64\thinsep741 & 64\thinsep740\\
37 & 3 & 243 & 252 & 90\thinsep735 & 90\thinsep744\\
37 & 4 & 593 & 606 & 12\thinsep021\thinsep287 & 12\thinsep021\thinsep300\\
\bottomrule
\end{tabular*}
\end{table}

\parhead{Scope of the description}For $r\ge5$ we have obtained the field, a construction
of the model, the indicated normalized charts, the pruned graph and the genus sum.
Determining the complete fibre requires the additional trees, their individual residue
curves and the widths of their nodes. These data are not recovered by pruning \cite[\S1.1]{Hel}.
In particular one cannot apply the subdivision rule of Figure~\ref{fig:resolution} to each path in
Table~\ref{tab:lengths} as if it represented a single node.

\section{Arakelov self-intersection of the canonical sheaf}\label{sec:arakelov}

Let $N=p^r$ and $g=g_r$. We retain the field $K$ and the minimal regular semistable
model $f:\X\longrightarrow\Spec\OO_K$ of Theorem~\ref{thm:ss}. We shall calculate the contribution of
the fibres over $p$ to the self-intersection of the relative dualizing sheaf $\omega=\omega_{\X/\OO_K}$.
We follow the argument of Banerjee and Chaudhuri \cite[\S3]{BC}, using the intersection
matrix of the fibre to construct the two vertical divisors. This allows us to give their
coefficients even on chains containing many rational curves.

Write $d_K=[K:\Q]=2se$ and endow $\omega$ with its Arakelov metric. We put
\begin{equation}\label{eq:wst}
\wst(X_0(N))=\frac{1}{d_K}\langle\omega,\omega\rangle_{\Ar}.
\end{equation}
We work with $p\ge5$ and $r\ge3$ in the general identity. In the calculation with the rows
of \S\ref{sec:ss} we take $p\ge13$. All asymptotic statements below are for fixed $r$ and $p\to\infty$
through primes.

\subsection{Arakelov intersection pairing}\label{ss:pairing}For an embedding $\sigma:K\hookrightarrow\C$ put $X_\sigma=
X\times_{K,\sigma}\C$, where here $X$ denotes the generic fibre of $f$. Let $\eta_1,\dots,\eta_g$ be an orthonormal
basis of $H^0(X_\sigma,\Omega^1)$ for the scalar product
\[
(\eta,\nu)=\frac{\mathrm i}{2}\int_{X_\sigma}\eta\wedge\bar\nu.
\]
The canonical measure of total mass one is
\[
\mu_{\mathrm{can}}=\frac{\mathrm i}{2g}\sum_{i=1}^{g}\eta_i\wedge\bar\eta_i.
\]

\begin{definition}\label{def:green}
We denote by $\gcan(z,w)$ the Green function with
\[
\partial_z\bar\partial_z\gcan(z,w)=\mathrm i\pi\big(\mu_{\mathrm{can}}(z)-\delta_w(z)\big),\qquad
\int_{X_\sigma}\gcan(z,w)\,\mu_{\mathrm{can}}(z)=0.
\]
\end{definition}

\noindent Thus $\gcan(z,w)-\log|t(z)|$ is bounded near $w$ for a parameter $t$ vanishing at $w$. In the
convention of \cite{MvP}, $\Gcan=-2\gcan$.

All the complex curves here are copies of the same modular curve, since $X_0(N)$ and
both cusps $0,\infty$ are defined over $\Q$.

For two effective divisors $D,E$ without a common component write $D_\sigma=\sum_Pa_PP$
and $E_\sigma=\sum_Qb_QQ$. With the normalization of Definition~\ref{def:green}, we have \cite{Ara,Lang}
\begin{equation}\label{eq:pairing}
\begin{aligned}
\langle D,E\rangle_{\Ar}={}&\sum_{x\in D\cap E}\length_{\OO_{\X,x}}\Big(\frac{\OO_{\X,x}}{(f_D,f_E)}\Big)\log\#\kappa(x)\\
&-\sum_{\sigma:K\hookrightarrow\C}\ \sum_{P,Q}a_Pb_Q\,\gcan(P,Q).
\end{aligned}
\end{equation}
Here $f_D,f_E$ are local equations at $x$. We extend the pairing by bilinearity and use the
metrized line bundles to take self-intersections. Write $D^2_{\Ar}=\langle D,D\rangle_{\Ar}$. For a canonical
divisor $\Kc$ representing $\omega$ and a section $\Hc$ the adjunction formula is $\langle\Kc,\Hc\rangle_{\Ar}=-\Hc^2_{\Ar}$
\cite[Ch.~IV, Cor.~5.6]{Lang}.

\parhead{The vertical pairing}Consider the geometric fibre at $\fp_i$ and label its components
$C_v$. Let $g_v$ be the genus of the normalization of $C_v$ and let $d_v$ be the number of
branches of nodes on it. A self-node counts twice. The restriction of the dualizing
sheaf has degree
\begin{equation}\label{eq:kv}
k_v=2g_v-2+d_v,\qquad\sum_vk_v=2g-2.
\end{equation}
Indeed, its pullback to the normalization is the canonical sheaf twisted by the preimages
of the nodes. Equivalently, apply vertical adjunction and \eqref{eq:selfint}. If there are $l_v$ self-nodes,
$p_a(C_v)=g_v+l_v$ and $C_v^2=-(d_v-2l_v)$, giving the same result.

Let $L$ be the positive Laplacian of the dual graph of this regular fibre. On a vector
$z=(z_v)_v$ it is given by
\[
(Lz)_v=\sum_{vw}(z_v-z_w),
\]
where parallel edges are counted separately. The intersection matrix is $-L$. For vertical
divisors with geometric coefficient vectors $z,y$ at $\fp_i$ the local pairing is therefore
\begin{equation}\label{eq:localpair}
-z^{\tsp}Ly\log(p^2)=-\log(p^2)\sum_{\{v,w\}}(z_v-z_w)(y_v-y_w).
\end{equation}
These computations can be made over an unramified splitting extension. Summing
over geometric points gives the residue degrees in \eqref{eq:pairing}. The use of $\log(p^2)$ follows
from \eqref{eq:split}.

\subsection{Stable arithmetic self-intersection number of \texorpdfstring{\boldmath$X_0(p^r)$}{X0(p\^{}r)}}\label{ss:stableint}For $m\in\{0,\infty\}$ let
$\Hc_m$ be the closure of the corresponding cusp in $\X$. A section of a regular semistable
curve meets a single component transversally at a smooth point. Indeed, if it passed
through a node with equation $uv=\pi$, both parameters would have positive integral
valuation, contradicting $v_\pi(uv)=1$. Write $c_m$ for the vertex corresponding to that
component and $\delta_{c_m}$ for its coordinate vector.

\parhead{Specialization of the cusps}At a prime away from $p$ the two cusps are distinct on
the smooth modular model. At $p$ the two Tate degenerations give the outer components
$C_{r,0}$ and $C_{0,r}$, in some order \cite[Ch.~13]{KM}. We label the corresponding columns $U_0,U_r$,
starting with the cusp $0$. They are unchanged near the two sections under the blow-ups
of \S\ref{sec:ss} and under normalization, since each has multiplicity one.

\begin{figure}[ht]
\centering
\begin{tikzpicture}[x=1cm,y=1cm,cv]
  \draw (1.21,0.5) -- (1.21,-2.2); \node[tlab] at (1.21,0.7) {$U_0$};
  \draw[densely dashed] (0,0) -- (1.52,0); \node[fv] at (1.21,0) {}; \node[tlab] at (0.3,0.3) {$\Hc_0$};
  \foreach \yy in {-0.61,-1.82}{
    \draw (0.91,\yy) -- (2.02,\yy); \draw[dotch] (2.12,\yy) -- (3.23,\yy);
    \draw (3.38,\yy) -- (4.67,\yy); \draw (4.39,\yy+0.26) -- (4.39,\yy-0.26);}
  \node[tlab] at (2.67,-0.33) {$w_jB_r$};
  \node[tlab] at (1.21,-1.15) {$\vdots$};
  \node[tlab] at (6.19,-0.61) {row $j$}; \node[tlab] at (6.19,-1.15) {$\vdots$}; \node[tlab] at (6.19,-1.82) {row $j'$};
  \draw (11.24,0.5) -- (11.24,-2.2); \node[tlab] at (11.24,0.7) {$U_r$};
  \draw[densely dashed] (10.93,0) -- (12.45,0); \node[fv] at (11.24,0) {}; \node[tlab] at (12.15,0.3) {$\Hc_\infty$};
  \foreach \yy in {-0.61,-1.82}{
    \draw (7.78,\yy) -- (9.05,\yy); \draw (8.08,\yy+0.26) -- (8.08,\yy-0.26);
    \draw[dotch] (9.2,\yy) -- (10.3,\yy); \draw (10.45,\yy) -- (11.52,\yy);}
  \node[tlab] at (9.75,-0.33) {$w_jB_r$};
  \node[tlab] at (11.24,-1.15) {$\vdots$};
\end{tikzpicture}
\caption{The two sections and the ends of the regular fibre for $h\ge2$. The dotted chains
have the lengths of Table~\ref{tab:outer}. The interior of each row is omitted.}\label{fig:sections}
\end{figure}
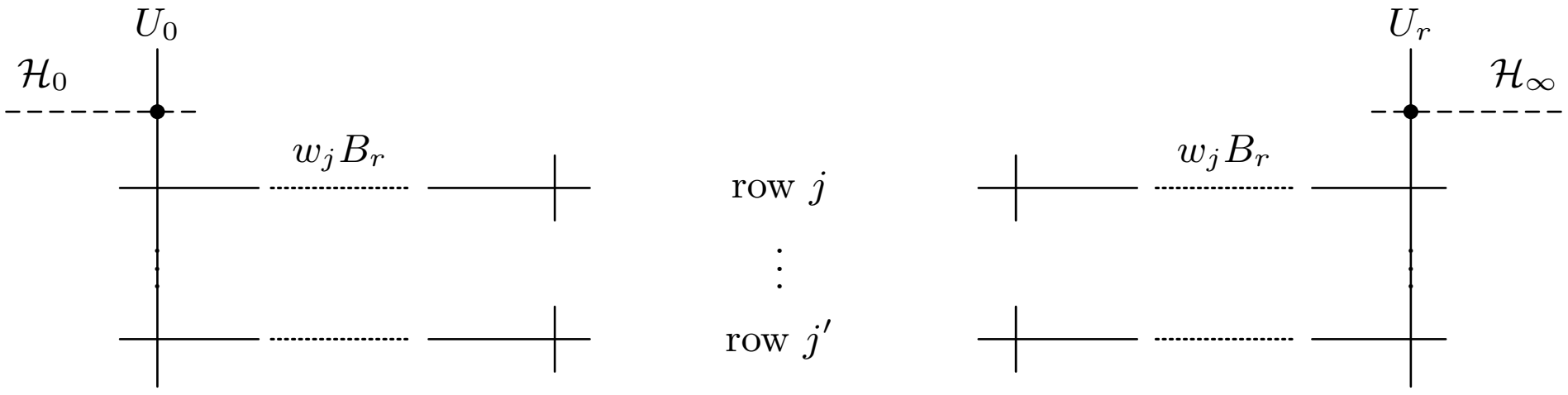

For $p\ge13$, the components above $B_j^\pm$ have positive genus by Proposition~\ref{prop:last}.
Hence neither end of a row can be lost by contracting exceptional lines. If $h\ge2$, each
outer column and its paths to these ends survive on the minimal regular model. The
case $h=2$ includes a rational column of square $-2$. If $h=1$, the outer line of square
$-1$ and its chain contract successively, taking the section to the adjacent end of the
row. The two ends are distinct for $r\ge3$. Thus, putting
\[
\Ic=\frac{\langle\Hc_0,\Hc_\infty\rangle_{\mathrm{fin}}}{d_K}
\]
with the subscript indicating the finite part of the pairing, we have $\Ic=0$ for $p\ge13$.
In all cases
\begin{equation}\label{eq:HH}
d_K^{-1}\langle\Hc_0,\Hc_\infty\rangle_{\Ar}=\Ic-\gcan(0,\infty).
\end{equation}

\parhead{The vertical divisors}Put $n=2g-2$, $\bk=(k_v)_v$ and $\bb_m=\bk-n\delta_{c_m}$. We
determine rational numbers $x_{m,v}$ by
\begin{equation}\label{eq:Lx}
Lx_m=\bb_m,\qquad\sum_vx_{m,v}=0.
\end{equation}
The graph is connected. Its Laplacian has kernel the constant vectors, and the sum of
the coordinates of $\bb_m$ is zero by \eqref{eq:kv}. Thus the system has a unique solution. Adding
a constant to the coefficients merely adds a multiple of the whole fibre. It is often
simpler to set one coefficient equal to zero instead.

For each prime $\fp_i$ above $p$ define
\[
V_m(\fp_i)=\sum_vx_{m,v}C_v,\qquad V_m=\sum_{i=1}^{s}V_m(\fp_i),\qquad m=0,\infty.
\]
The equations and the condition on the sum are invariant under the residue field Galois
group. Hence these geometric divisors descend to vertical $\Q$-divisors on $\X$. The pairs
of marked fibres are conjugate, and the coefficients need only be calculated at one
prime.

\begin{proposition}\label{prop:orth}
The divisors $D_m=\Kc-(2g-2)\Hc_m+V_m$ are orthogonal to every
vertical divisor for the Arakelov intersection pairing.
\end{proposition}

\begin{proof}
Above a prime away from $p$, the fibre is smooth and has intersection degrees
$2g-2$ and $1$ with $\Kc$ and $\Hc_m$, respectively. At $\fp_i$ the required intersection with a
geometric component, after removal of the factor $\log(p^2)$, is
\[
k_v-n\delta_{c_m}(v)-(Lx_m)_v=0.
\]
Adding these equalities on each orbit gives the assertion over $\OO_K$.
\end{proof}

\parhead{Coefficients on a chain}Consider a path $C=D_0,D_1,\dots,D_\ell=C'$ whose interior
curves are rational of valence two and meet neither section. For $1\le j<\ell$, the equation
at $D_j$ reads $2x_j-x_{j-1}-x_{j+1}=0$. Hence
\begin{equation}\label{eq:chain}
x_j=\frac{\ell-j}{\ell}\,x_0+\frac{j}{\ell}\,x_\ell.
\end{equation}
This is the linear dependence on the chain index in the explicit divisors of \cite[pp.~606--610]{BC}.
In particular it suffices to specify the coefficients at the two ends of each
chain.

\parhead{Calculation of the self-intersection}Let $\hh_m$ denote the N\'eron--Tate height,
for the canonical principal polarization of the Jacobian, of the degree-zero class
$[K_X-n(m)]$. The heights are absolute. In particular there is no factor $d_K$ in their
definition as heights over $\Qb$.

\begin{proposition}\label{prop:selfint}
Put $A_m=(V_m)^2_{\Ar}$ and $C=\langle V_0,V_\infty\rangle_{\Ar}$. Then
\begin{equation}\label{eq:selfint3}
\begin{aligned}
\wst(X_0(N))={}&-\frac{4g(g-1)}{d_K}\langle\Hc_0,\Hc_\infty\rangle_{\Ar}\\
&+\frac{gC-\frac12(A_0+A_\infty)}{d_K(g-1)}-\hh_0-\hh_\infty.
\end{aligned}
\end{equation}
Moreover $\hh_0=\hh_\infty$, and these heights are zero if $p\equiv11\pmod{12}$.
\end{proposition}

\begin{proof}
Write $Q=\langle\omega,\omega\rangle_{\Ar}$, $z=\langle\Hc_0,\Hc_\infty\rangle_{\Ar}$ and $y_m=(\Hc_m)^2_{\Ar}$. The theorem of
Faltings--Hriljac \cite[Th.~4(c)]{Fal} and Proposition~\ref{prop:orth} give
\[
-2d_K\hh_m=(D_m)^2_{\Ar}=Q+n(n+2)y_m-A_m.
\]
Indeed the mixed term with $V_m$ is $-2A_m$ by orthogonality, and $\langle\Kc,\Hc_m\rangle_{\Ar}=-y_m$.
On the generic fibre, $D_0-D_\infty$ represents $n[(\infty)-(0)]$, a torsion class by Manin--Drinfeld
\cite{Man,Dri}. Translation by this class preserves the height. Applying the same
intersection theorem to the difference gives
\[
0=n^2(y_0+y_\infty-2z)-A_0-A_\infty+2C.
\]
Add the two equalities for $(D_m)^2_{\Ar}$, substitute this value of $y_0+y_\infty$, and use $n+2=2g$.
This proves \eqref{eq:selfint3}. The last assertion follows from \cite[\S4.4, (18)]{DoM} since there are no
elliptic points in this case.
\end{proof}

\parhead{Height convention}In \cite[Prop.~4.4]{DoM} the symbol $h_m$ equals $-2\hh_m$. Consequently
$(h_0+h_\infty)/2$ there equals $-\hh_0-\hh_\infty$. With nonnegative N\'eron--Tate heights
this differs from the last displayed height term on p.~612 of \cite{BC}. The two expansions
above fix both the sign and the factor in our formula.

\parhead{The intersection matrix of the fibre}Replace each chain of \eqref{eq:chain} by one edge
of length $\ell$. The resulting graph retains every vertex of positive genus, every branching
vertex and both marked vertices. We continue to write $L$ for its Laplacian, now with
edge weights $1/\ell$. In particular the contribution at $v$ of an edge $vw$ is $(x_v-x_w)/\ell$. For
degree-zero vectors $b,b'$ let
\begin{equation}\label{eq:bracket}
[b,b']_L=b^{\tsp}x'=\sum_{vw}\frac{(x_v-x_w)(x'_v-x'_w)}{\ell_{vw}},\qquad Lx=b,\quad Lx'=b'.
\end{equation}
Here and below every unoriented edge occurs once. The value is independent of both
additive constants. Equivalently, delete one row and column of $L$ and the same entries
of $b,b'$, and use $b^{\tsp}_{\mathrm{red}}L^{-1}_{\mathrm{red}}b'_{\mathrm{red}}$. By \eqref{eq:chain} this calculation is identical to that on the regular
fibre.

Put
\[
\bxi=\delta_{c_0}-\delta_{c_\infty},\qquad\bb=\bk-(g-1)(\delta_{c_0}+\delta_{c_\infty}),\qquad\Rc_r=[\bxi,\bxi]_L,\quad\Ec_r=[\bb,\bb]_L.
\]
The number $\Rc_r$ is the effective resistance between the marked vertices \cite{BF}. The
second number depends on the canonical degrees of all the components.

\begin{theorem}\label{thm:selfint}
For $p\ge5$ and $r\ge3$ the stable self-intersection satisfies
\begin{equation}\label{eq:main}
\begin{aligned}
\wst(X_0(p^r))&=4g(g-1)\big(\gcan(0,\infty)-\Ic\big)\\
&\qquad+\Cc_r\log p-2\hh_0,\qquad\Cc_r=\frac{(g^2-1)\Rc_r-\Ec_r}{e}.
\end{aligned}
\end{equation}
For $p\ge13$ the finite intersection $\Ic$ vanishes.
\end{theorem}

\begin{proof}
By \eqref{eq:localpair} and conjugacy, for $m,m'\in\{0,\infty\}$,
\[
\frac{\langle V_m,V_{m'}\rangle_{\Ar}}{d_K}=-\frac{s\log(p^2)}{2se}[\bb_m,\bb_{m'}]_L=-\frac{\log p}{e}[\bb_m,\bb_{m'}]_L.
\]
Substitute $\bb_0=\bb-(g-1)\bxi$ and $\bb_\infty=\bb+(g-1)\bxi$ in \eqref{eq:selfint3}. The mixed pairings
cancel and \eqref{eq:HH} gives the result.
\end{proof}

\parhead{The calculation between the cusps}Assume henceforth $p\ge13$. Let $A=A_r$,
$B=B_r$, $O=O_r$ be as in Table~\ref{tab:lengths} and put
\[
W=\sum_{j\in S}\frac{1}{w_j}=\frac{p-1}{12},\qquad\delta=\begin{cases}1& h\ge2,\\[2pt]0& h=1.\end{cases}
\]
The equality for $W$ follows at once from Table~\ref{tab:cases}. For a vector $x$ write $I(v,w)=
(x_v-x_w)/\ell_{vw}$ for the current from $v$ to $w$. The sum of the outgoing currents at $v$
equals $(Lx)_v$. The contribution of the edge to \eqref{eq:bracket} for $x=x'$ is $\ell_{vw}I(v,w)^2$.

\begin{proposition}\label{prop:resist}
If $h\ge2$, the effective resistance is
\begin{equation}\label{eq:resist}
\Rc_r=\frac{2B+(r-2)A}{W},\qquad\frac{\Rc_r}{e}=\frac{12\{r(p-1)+2\}}{(p^2-1)p^{r-1}}.
\end{equation}
For $p=13$ and $r=3,4$ one has $\Rc_r=(r-2)A$.
\end{proposition}

\begin{proof}
For the source $\bxi$, a tree with no marked point attached at a single vertex has
zero current, by summing the equations from its leaves inwards. We may therefore use
Theorem~\ref{thm:hel}, keeping the two marked points when $h=2$. Send $1/(w_jW)$ along the
path from $U_0$ to $U_r$ in row $j$. Give every $P_i^\pm$ the common value at the vertices $V_{j,i}$ in
its column. This is possible since each outer drop is $B/W$ and each successive interior
drop is $A/W$, independently of $j$. The paths to $P_i^\pm$ carry zero current. The currents
sum to one at the source. Thus the difference of the two endpoint values is the desired
resistance. For $p=13$ in Figures~\ref{fig:row3}--\ref{fig:row4} the unique path between the marked ends omits
both outer edges.
\end{proof}

\begin{table}[ht]
\caption{The current for $\bxi$ in each row when the outer columns remain. A dash means that
the row is absent.}\label{tab:current}
\small
\begin{tabular*}{\textwidth}{@{\extracolsep{\fill}}ccccc@{}}
\toprule
$p$ & $W$ & each $L_j$ & $E$ over $1728$ & $F$ over $0$\\
\midrule
$12k+1$ & $k$ & $1/k$ & --- & ---\\
$12k+5$ & $k+1/3$ & $3/(3k+1)$ & --- & $1/(3k+1)$\\
$12k+7$ & $k+1/2$ & $2/(2k+1)$ & $1/(2k+1)$ & ---\\
$12k+11$ & $k+5/6$ & $6/(6k+5)$ & $3/(6k+5)$ & $2/(6k+5)$\\
\bottomrule
\end{tabular*}
\end{table}

\parhead{The contribution of a tree}If an edge of length $\ell$ disconnects the graph, let
$Y$ be the part on one side. Let $g_Y$ be the sum of its vertex genera plus its first Betti
number, and $s_Y$ the number of marked sections on that side, counted with multiplicity.
The sum of the $k_v$ over $Y$ equals $2g_Y-1$. Indeed the valences sum to twice the number
of internal edges plus one. Adding the equations $Lx=\bb$ over $Y$ shows that the current
leaving $Y$ and its contribution to $\Ec_r$ are
\begin{equation}\label{eq:tree}
2g_Y-1-(g-1)s_Y,\qquad\ell\big(2g_Y-1-(g-1)s_Y\big)^2.
\end{equation}
In particular a tail of genus $u$ disjoint from the cusps contributes $\ell(2u-1)^2$ to $\Ec_r$, even
though it contributes nothing to $\Rc_r$.

\begin{figure}[ht]
\centering
\begin{tikzpicture}[x=1cm,y=1cm,cv]
  \draw (0,0) -- (4.4,0);
  \draw (1.1,-0.3) -- (1.1,0.3); \draw (3.15,-0.3) -- (3.15,0.3);
  \draw (2.15,-0.3) -- (2.15,1.75); \draw (1.85,1.6) -- (2.45,1.6); \node[tlab] at (2.75,1.6) {$T$};
  \node[tlab] at (1.9,0.9) {$\ell$};
  \node[tlab] at (2.2,-0.65) {special fibre};
  \draw[-{Stealth[length=4pt]}] (5.15,0.6) -- (6.5,0.6);
  \draw (6.95,0) -- (11.35,0);
  \node[ov] at (8.2,0) {}; \node[ov] at (10.25,0) {}; \node[fv] at (9.25,0) {};
  \draw (9.25,0) -- (9.25,1.5); \node[ov] at (9.25,1.55) {};
  \draw[-{Stealth[length=4pt]}] (9.25,1.15) -- (9.25,0.25);
  \node[tlab] at (9.45,1.9) {$g(T)=u$};
  \node[tlab] at (9.9,0.85) {$2u-1$};
  \node[tlab] at (9.25,-0.65) {current for $\bb$};
\end{tikzpicture}
\caption{A single tail attached through a node of thickness $\ell$. The left picture abbreviates
the intervening chain. The arrow on the right records the sum of the canonical degrees on the
tail side.}\label{fig:tail}
\end{figure}
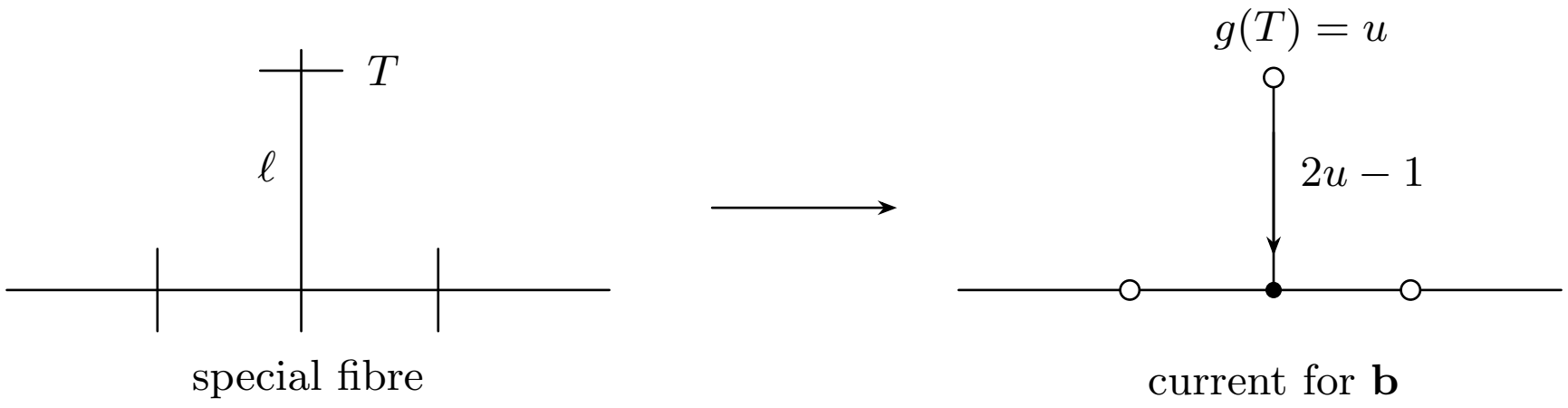

For example, replacing one unmarked tail of genus $u+v$ by two separate tails of
genera $u,v>0$, each with the same attachment length $\ell$, preserves the sum of the
genera and the pruned graph. The old contribution minus the new one equals
\[
\ell\big((2u+2v-1)^2-(2u-1)^2-(2v-1)^2\big)=\ell(8uv-1).
\]
The total current entering the rest of the graph is unchanged, since the valence at the
attachment increases by one. This explains why Corollary~\ref{cor:Gss} alone cannot determine
\eqref{eq:main}.

\parhead{The vertical divisors at levels three and four}We give the coefficients in
Figures~\ref{fig:row3} and \ref{fig:row4}. To shorten the expressions, put
\[
a=g+1-h,\qquad b_i=2\gamma_i+h-2,\qquad t=p-2,\quad d=p(p-1)-1,\quad S_0=p^2-1.
\]
Thus $t,d$ are the canonical degrees of the two types of tails $T,D$. By \eqref{eq:igusa},
\[
\frac{b_1}{W}=\frac{p-11}{2},\qquad\frac{b_2}{W}=\frac{p^3-12p+1}{2}.
\]
At level four we shall also use
\[
u=\frac{(p^2-p+1)(p+1)}{2}+\frac{b_2}{W}=p^3-6p+1.
\]
The labels $H_i,Z_i$ are local to a supersingular row, whereas $U_0,U_r,I_i^\pm$ are shared by all
rows.

\begin{table}[ht]
\caption{Outgoing currents for $Lx=\bb$ along the indicated oriented paths of a row of weight
$w=w_j$. Omit the outer paths if $h=1$.}\label{tab:currents}
\small
\begin{tabular*}{\textwidth}{@{\extracolsep{\fill}}lcr@{}}
\toprule
Oriented path & $r=3$ & $r=4$\\
\midrule
$H_1\to U_0$,\ $H_{r-1}\to U_r$ & $a/(wW)$ & $a/(wW)$\\
$I_i^\pm\to H_i$, $i=1,r-1$ & $b_1/(wW)$ & $b_1/(wW)$\\
$I_2^\pm\to H_2$ at level four & --- & $b_2/(wW)$\\
$T\to Z_i$ & $t$ & $t$\\
$D\to H_2$ & --- & $d$\\
$Z_1\to H_1$,\ $Z_1\to H_2$ at level three & $S_0/w$ & ---\\
$H_2\to Z_1$,\ $H_2\to Z_2$ & --- & $u/w$\\
$Z_1\to H_1$,\ $Z_2\to H_3$ & --- & $(u+2S_0)/w$\\
\bottomrule
\end{tabular*}
\end{table}

To recover the coefficient of any component in $V_m$, first choose $x$ with the drops
prescribed by Table~\ref{tab:currents}, and $y$ with the drops for $\bxi$ as in Proposition~\ref{prop:resist}. A current $I$
along an oriented path of length $\ell$ means that the value at the initial vertex exceeds
that at the final vertex by $\ell I$. Then
\begin{equation}\label{eq:x0xinf}
x_{0,v}=x_v-(g-1)y_v,\qquad x_{\infty,v}=x_v+(g-1)y_v.
\end{equation}
On the omitted curves use \eqref{eq:chain}. These formulae determine both divisors up to whole
fibres in all four cases of \S\ref{sec:ss}.

\parhead{Verification of Table~\ref{tab:currents}}At an outer column the required sum is $h-2-(g-1)=
-a$. At an ordinary column $I_i^\pm$ it is $b_{\min(i,r-i)}$. Both sums follow from $\sum_j1/w_j=W$.
Each tail gives the entry of \eqref{eq:tree}. We verify the remaining equations on one row.

\begin{figure}[ht]
\centering
\begin{tikzpicture}[x=1cm,y=1cm,cv,>={Stealth[length=4pt]}]
  \draw[<->] (0,0) -- (12.0,0);
  \foreach \x/\nm in {1.19/H_1,5.98/Z_1,10.8/H_2}{\node[fv] at (\x,0) {}; \node[tlab] at (\x,-0.28) {$\nm$};}
  \draw[->] (5.98,0) -- (1.3,0); \draw[->] (5.98,0) -- (10.69,0);
  \node[tlab] at (3.6,0.25) {$S_0/w$}; \node[tlab] at (8.4,0.25) {$S_0/w$};
  \draw[->] (1.19,1.25) -- (1.19,0.1); \node[tlab] at (1.19,1.45) {$I_i^\pm$};
  \draw[->] (10.8,1.25) -- (10.8,0.1); \node[tlab] at (10.8,1.45) {$I_i^\pm$};
  \draw[->] (5.25,1.15) -- (5.92,0.08); \draw[->] (6.71,1.15) -- (6.04,0.08);
  \node[tlab] at (5.98,1.4) {$2n_jT$};
  \begin{scope}[yshift=-2.5cm]
  \draw[<->] (0,0) -- (12.1,0);
  \foreach \x/\nm in {0.76/H_1,3.38/Z_1,5.98/H_2,8.6/Z_2,11.2/H_3}{\node[fv] at (\x,0) {}; \node[tlab] at (\x,-0.28) {$\nm$};}
  \draw[->] (3.38,0) -- (0.87,0); \draw[->] (5.98,0) -- (3.49,0); \draw[->] (5.98,0) -- (8.49,0); \draw[->] (8.6,0) -- (11.09,0);
  \node[font=\scriptsize] at (2.07,0.3) {$\frac{u+2S_0}{w}$}; \node[tlab] at (4.68,0.25) {$u/w$};
  \node[tlab] at (7.29,0.25) {$u/w$}; \node[font=\scriptsize] at (9.9,0.3) {$\frac{u+2S_0}{w}$};
  \foreach \x/\nm in {3.38/2n_jT,5.98/n_jD,8.6/2n_jT}{\draw[->] (\x,1.15) -- (\x,0.1); \node[tlab] at (\x,1.38) {$\nm$};}
  \end{scope}
\end{tikzpicture}
\caption{Directions of the currents in a cubic row (above) and a quartic row (below). The
ordinary branches at level four are omitted. Each family of tails is indicated by its cardinality.}\label{fig:currents}
\end{figure}
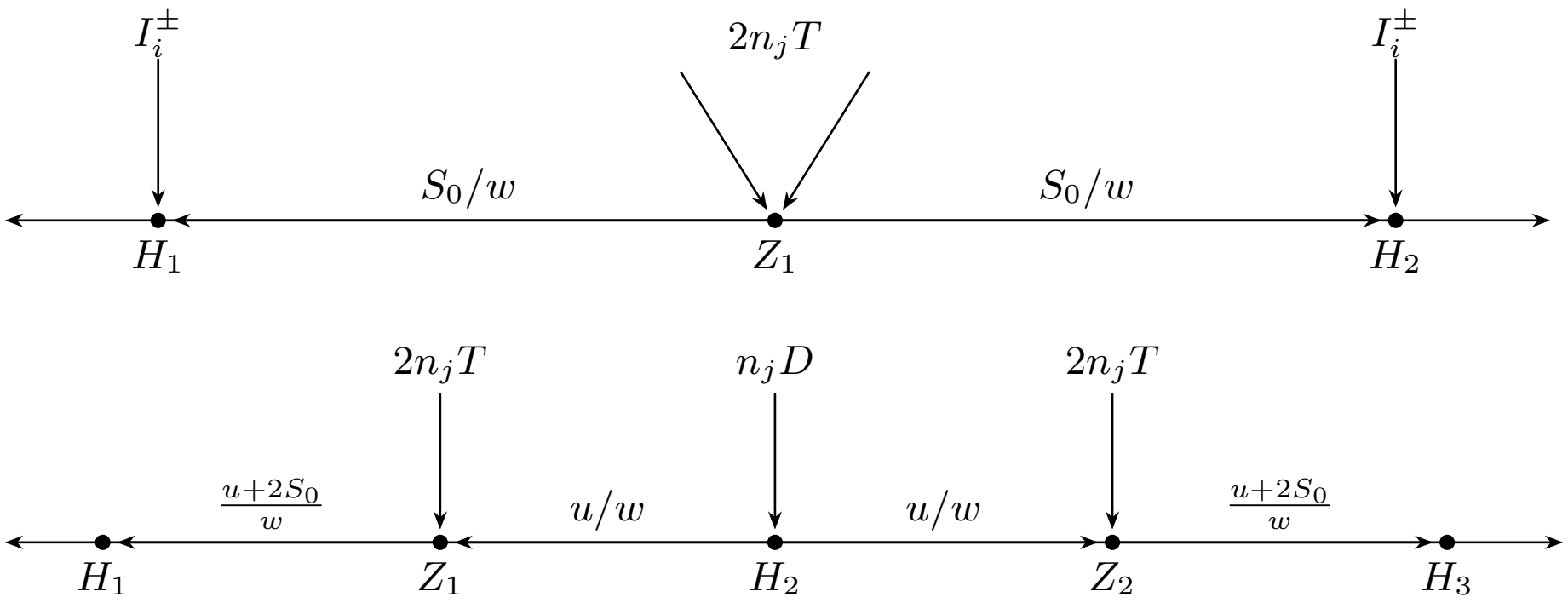

Write $n_j=(p+1)/w$. At level three, $k_{Z_1}=2n_j$. Adding the $2n_j$ incoming tail
currents gives $2n_j(1+t)=2S_0/w$ to be divided equally between the two sides. At
level four $k_{H_2}=2n_j$. The sum to be sent from $H_2$ to its two neighbours is
\[
2n_j+n_jd+\frac{2b_2}{wW}=\frac{2u}{w}.
\]
At either $Z_i$ the tail family and the canonical degree add another $2S_0/w$. At either end
$H$ the canonical degree is $n_j$ if the outer column remains. For the balance there, use
\[
\frac{a}{W}=p+1+\frac{2b_1}{W}+\begin{cases}S_0& r=3,\\[2pt]u+2S_0& r=4,\end{cases}
\]
which follows from \eqref{eq:genus}, \eqref{eq:igusa}, Table~\ref{tab:cases} and the definition of $u$, in each of the four
residue classes. When $h=1$, deleting the outer edge subtracts
one from $k_H$ and moving the section to $H$ subtracts $g-1$ more. This is exactly the
loss of $a=g$ in outgoing current. Finally, the products $\ell I$ on the paths between shared
columns are independent of $w$. Hence the entries come from a single potential on the
graph. On each attached tree it extends uniquely.

\parhead{Evaluation of the vertical intersections}Let $M_T$ be the sum of the thick\-nesses
of all nodes joining a $T$ to a $Z_i$ in the stable fibre. Define $M_D$ similarly for the
attachments of the $D$'s to $H_2$, taking $M_D=0$ at level three. These sums are for a
single geometric fibre.

\begin{proposition}\label{prop:E34}
For $r=3,4$ put $P_r=(2\delta Ba^2+4Ob_1^2)/W$. Then
\begin{align}
\Ec_3&=P_3+AWS_0^2+t^2M_T,\label{eq:E3}\\
\Ec_4&=P_4+\frac{2Ob_2^2}{W}+AW\big(u^2+(u+2S_0)^2\big)+t^2M_T+d^2M_D.\label{eq:E4}
\end{align}
In either case $\Rc_r=(2\delta B+(r-2)A)/W$.
\end{proposition}

\begin{proof}
Each of the two outer paths contributes $wB(a/(wW))^2$ when present. Each of
the four paths from a first inner column gives $wO(b_1/(wW))^2$. Summing over $j$ gives
$P_r$. At level three, for the two paths between $Z_1$ and the $H_i$ we get
\[
\sum_j2\cdot\frac{w_jA}{2}\left(\frac{S_0}{w_j}\right)^2=AWS_0^2.
\]
At level four the two paths from $H_2$ give $AWu^2$ and the two from the $Z_i$ to the ends
give $AW(u+2S_0)^2$. Adding the paths from $I_2^\pm$ and the tail terms proves \eqref{eq:E4}.
\end{proof}

The Fricke involution exchanges the marked points and fixes $\bk$. It extends to
the minimal regular model by uniqueness. Thus $[\bb,\bxi]_L=0$, since one vector is
invariant and the other changes sign. The separate intersections in Proposition~\ref{prop:selfint} are
consequently
\begin{equation}\label{eq:VV}
\begin{aligned}
\frac{(V_0)^2_{\Ar}}{d_K}=\frac{(V_\infty)^2_{\Ar}}{d_K}&=-\frac{\log p}{e}\big(\Ec_r+(g-1)^2\Rc_r\big),\\
\frac{\langle V_0,V_\infty\rangle_{\Ar}}{d_K}&=\frac{\log p}{e}\big((g-1)^2\Rc_r-\Ec_r\big).
\end{aligned}
\end{equation}
Only the components in the geometric fibre enter these expressions. Counting the $s$
primes once more would multiply them by an erroneous factor of $s$.

\parhead{An explicit pair of vertical divisors}Consider $X_0(13^3)$ over $K$.
Here $g=184$, $g-1=183$, $e=28\thinsep392$ and $W=1$. The sections meet $H_1$ and $H_2$,
respectively, in Figure~\ref{fig:13cube}. For both systems we set the coefficient of $Z_1$ equal to zero.
Along the two edges of length $72$ the current for $\bb$ is $168$ directed away from $Z_1$. Along
the path between $H_1$ and $H_2$ the current for $\bxi$ is one.

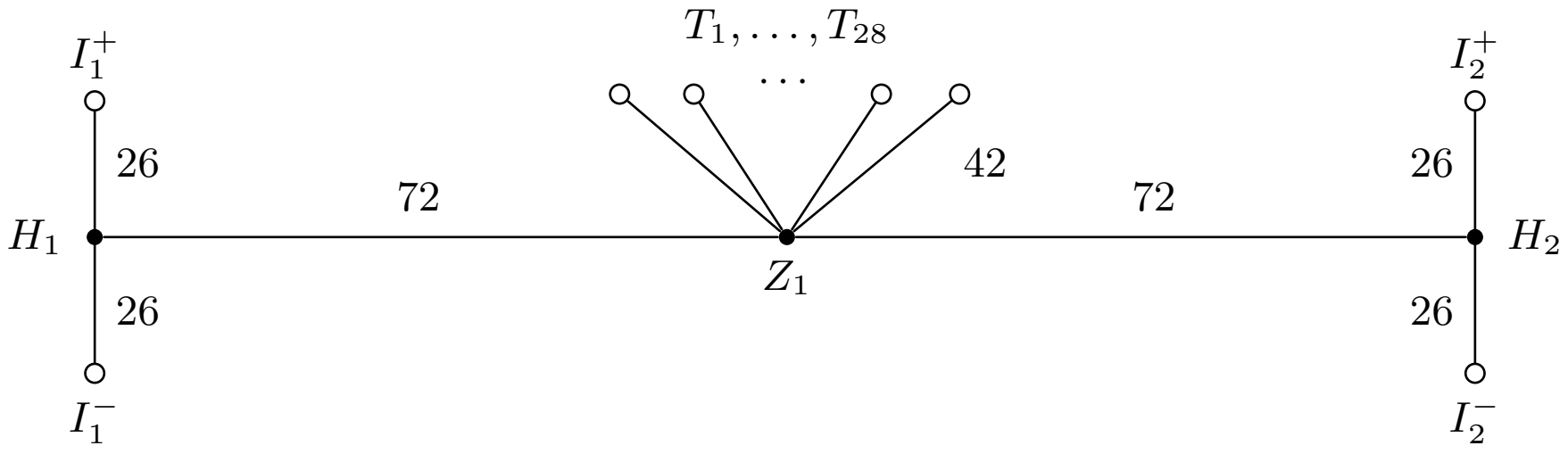
\begin{figure}[ht]
\centering
\begin{tikzpicture}[x=1cm,y=1cm,cv]
  \node[fv] (H1) at (0,0) {}; \node[fv] (Z1) at (5.13,0) {}; \node[fv] (H2) at (10.23,0) {};
  \draw (H1) -- (Z1) -- (H2);
  \foreach \x/\s/\o in {0/1/0.32,10.23/2/-0.32}{%
    \node[ov] (a) at (\x,1.01) {}; \node[ov] (b) at (\x,-1.01) {};
    \draw (a) -- (\x,0) -- (b);
    \node[tlab] at (\x+\o,0.55) {$26$}; \node[tlab] at (\x+\o,-0.55) {$26$};
    \node[tlab] at (\x,1.35) {$I_{\s}^+$}; \node[tlab] at (\x,-1.35) {$I_{\s}^-$};}
  \node[tlab,left] at (-0.1,0) {$H_1$}; \node[tlab,right] at (10.33,0) {$H_2$};
  \node[tlab] at (5.13,-0.3) {$Z_1$};
  \node[tlab] at (2.4,0.3) {$72$}; \node[tlab] at (7.85,0.3) {$72$};
  \foreach \x in {3.89,4.44,5.83,6.41} {\node[ov] (t) at (\x,1.06) {}; \draw (t) -- (Z1);}
  \node[tlab] at (5.13,1.15) {$\cdots$};
  \node[tlab] at (5.13,1.55) {$T_1,\dots,T_{28}$};
  \node[tlab] at (6.6,0.55) {$42$};
\end{tikzpicture}
\caption{The graph of Figure~\ref{fig:13cube} after replacing the rational chains by edges. Numbers are
thicknesses. Both marked vertices have genus six.}\label{fig:13graph}
\end{figure}

\begin{table}[ht]
\caption{Coefficients at one prime above $13$, with $x_{Z_1}=y_{Z_1}=0$.}\label{tab:coeff}
\small
\begin{tabular*}{\textwidth}{@{\extracolsep{\fill}}lrrrrr@{}}
\toprule
Component & $k_v$ & $x_v$ & $y_v$ & $V_0$ & $V_\infty$\\
\midrule
$I_1^\pm$ & 1 & $-12\thinsep070$ & 72 & $-25\thinsep246$ & $1\thinsep106$\\
$H_1$ & 13 & $-12\thinsep096$ & 72 & $-25\thinsep272$ & $1\thinsep080$\\
$Z_1$ & 28 & 0 & 0 & 0 & 0\\
$H_2$ & 13 & $-12\thinsep096$ & $-72$ & $1\thinsep080$ & $-25\thinsep272$\\
$I_2^\pm$ & 1 & $-12\thinsep070$ & $-72$ & $1\thinsep106$ & $-25\thinsep246$\\
$T_\ell$ & 11 & 462 & 0 & 462 & 462\\
\bottomrule
\end{tabular*}
\end{table}

For example, the coefficients in $V_0$ of $A^+_{1,a}$, $B_{1,a}$ and $S_{\ell,a}$ of Figure~\ref{fig:13cube} are, in this
order,
\[
-25\thinsep246-a,\qquad-25\thinsep272+351a,\qquad11a.
\]
The respective ranges are $1\le a\le25$, $1\le a\le71$ and $1\le a\le41$. At $H_1$ the left hand
side of \eqref{eq:Lx} is $-1-1-351=-353=13-366$, as required.

\parhead{The geometric contribution}At $p=13$, $r=3$, Table~\ref{tab:coeff} gives
\begin{align*}
\Rc_3&=2\cdot72=144,\\
\Ec_3&=4\cdot26+2\cdot72\cdot168^2+28\cdot42\cdot11^2\\
&=4\thinsep206\thinsep656,\\
\Cc_3&=\frac{(184^2-1)144-4\thinsep206\thinsep656}{28\thinsep392}=\frac{83\thinsep558}{3\thinsep549}.
\end{align*}
It follows, with $\gcan$ and $\hh_0$ taken at this level, that
\begin{equation}\label{eq:13cube}
\wst(X_0(13^3))=134\thinsep688\,\gcan(0,\infty)+\frac{83\thinsep558}{3\thinsep549}\log13-2\hh_0.
\end{equation}
The rational coefficient measures just the vertical correction. The Green value and the
height in this equality have not been evaluated numerically.

\begin{table}[ht]
\caption{The two graph pairings and the coefficient of $\log p$. Both pairings are for one
geometric fibre. The last column includes the division by $e$.}\label{tab:pairings}
\small
\begin{tabular*}{\textwidth}{@{\extracolsep{\fill}}llrrr@{}}
\toprule
$p$ & $r$ & $\Rc_r$ & $\Ec_r$ & $\Cc_r$\\
\midrule
13 & 3 & 144 & $4\thinsep206\thinsep656$ & $83\thinsep558/3\thinsep549$\\
13 & 4 & $3\thinsep744$ & $21\thinsep095\thinsep809\thinsep956$ & $11\thinsep429\thinsep241/30\thinsep758$\\
37 & 3 & $1\thinsep320$ & $23\thinsep760\thinsep354\thinsep192$ & $25\thinsep989\thinsep407/78\thinsep033$\\
37 & 4 & $64\thinsep824$ & $1\thinsep630\thinsep773\thinsep480\thinsep762\thinsep684$ & $16\thinsep863\thinsep543\thinsep559/1\thinsep924\thinsep814$\\
\bottomrule
\end{tabular*}
\end{table}

\parhead{Thicknesses at the tail attachments}Put $\lambda_r=p^{r-3}(p^2-1)/4$ for $r=3,4$. If
$p=12k+1$, Table~\ref{tab:thick} gives the exact sums
\begin{equation}\label{eq:MTMD}
M_T=2(r-2)(p+1)k\lambda_r,\qquad M_D=(r-3)(p+1)kB.
\end{equation}
For the other three classes we keep $M_T,M_D$ in the exact formula. The $k$ rows of weight
one still give \eqref{eq:MTMD}. The remaining rows number at most two, each with $O(p)$ tails
of either kind. The bounds $n_{Z,T}\le3\lambda_r$ and $n_{H_2,D}\le3B$ suffice below, by \cite[\S5.4,
Tables 4--5]{Ts}. For the cubic level see also \cite[Rem.~8.8]{MC} on the isomorphic wide opens
in the exceptional rows. Thus the errors in using \eqref{eq:MTMD} are $O(p\lambda_r)$ and $O((r-3)pB)$,
respectively.

\parhead{Expansion of the geometric term}Suppose first that $p=12k+1$, $k>1$.
Substitute $W=k=(p-1)/12$ and \eqref{eq:MTMD} in Proposition~\ref{prop:E34}. Using \eqref{eq:genus} and \eqref{eq:main}
we find
\begin{equation}\label{eq:C3}
\Cc_3=\frac{7p^5-33p^4-155p^3+71p^2+660p-278}{24p^2(p+1)}.
\end{equation}
At the next level the same calculation gives
\begin{equation}\label{eq:C4}
\begin{aligned}
12p^3(p+1)\Cc_4={}&2p^7+6p^6-39p^5-103p^4\\
&+29p^3+279p^2+332p-278.
\end{aligned}
\end{equation}
The cancellation of the terms of highest degree takes place before the division by $e$.
The common part of the numerator is
\[
\frac{2B}{W}\big(g^2-1-a^2\big)+\frac{(r-2)A}{W}(g^2-1)-\frac{4Ob_1^2}{W}.
\]
For $r=3$ subtract $AWS_0^2+t^2M_T$. For $r=4$ subtract the last four terms of \eqref{eq:E4},
after $P_4$. Substitution of $a/W=p^2+2p-11$ and $a/W=p^3+2p^2-4p-11$, respectively,
gives \eqref{eq:C3} and \eqref{eq:C4}.

\begin{corollary}\label{cor:C34}
As $p$ tends to infinity in any of the four classes modulo $12$,
\[
\Cc_3=\frac{7}{24}p^2+O(p),\qquad\Cc_4=\frac16p^3+O(p^2).
\]
\end{corollary}

\begin{proof}
Regarding $p$ as an indeterminate, replacing the class $1$ formula for $g$ by any of
the others changes it by $O(1)$. The quantities $W,a,b_1,b_2$ are unchanged as polynomials
in $p$, by Table~\ref{tab:cases} and \eqref{eq:igusa}. Since $g\Rc_r/e=O(1)$, this change in $g$ affects $\Cc_r$ by $O(1)$.
In \eqref{eq:MTMD} the replacement of $(p-1)/12$ by $\lfloor p/12\rfloor$ is absorbed by the same errors as
the exceptional rows. Their effect on $\Cc_r$ is bounded by a constant times
\[
\frac{t^2p\lambda_r+(r-3)d^2pB}{e}=\begin{cases}O(p)& r=3,\\[2pt]O(p^2)& r=4.\end{cases}
\]
Division in \eqref{eq:C3}--\eqref{eq:C4} proves the claim.
\end{proof}

\parhead{The four congruence classes}There is a convenient way of retaining the
exceptional rows in the exact answer. For $p\ge17$ and $r=3,4$ let $\Cc_r^*(p)$ denote the
rational function in \eqref{eq:C3} or \eqref{eq:C4}, and put
\[
\rho=h-W,\qquad g^*=g-\rho,\qquad L_T=2(r-2)(p+1)\lambda_r,\qquad L_D=(r-3)(p+1)B.
\]
Thus $g^*$ is \eqref{eq:genus} with $\epsilon_2=\epsilon_3=1$, evaluated at the given $p$. For $w=2,3$ present in
the fibre write $M_{T,w}$ and $M_{D,w}$ for the corresponding single-row sums. Set
\[
\Delta_w=t^2\big(M_{T,w}-L_T/w\big)+d^2\big(M_{D,w}-L_D/w\big).
\]
The calculation then takes the following form.

\begin{table}[ht]
\caption{Dependence of $e(\Cc_r-\Cc_r^*(p))$ on the residue class. Here $U(x)=x(2g-x)\Rc_r$.}\label{tab:classes}
\small
\begin{tabular*}{\textwidth}{@{\extracolsep{\fill}}cccc@{}}
\toprule
$p$ & $\rho$ & $\sum_jw_j$ & $e(\Cc_r-\Cc_r^*(p))$\\
\midrule
$12k+1$ & $0$ & $k$ & $0$\\
$12k+5$ & $2/3$ & $k+3$ & $U(2/3)-\Delta_3$\\
$12k+7$ & $1/2$ & $k+2$ & $U(1/2)-\Delta_2$\\
$12k+11$ & $7/6$ & $k+5$ & $U(7/6)-\Delta_2-\Delta_3$\\
\bottomrule
\end{tabular*}
\end{table}

Indeed $a=g^*+1-W$. In \eqref{eq:E3} and \eqref{eq:E4} the only terms changed from the
formal class $1$ calculation are therefore the tail sums. The change in $(g^2-1)\Rc_r$ is
exactly $U(\rho)$.

\parhead{Example}For $p=23$, $r=3$ the three rows of Figure~\ref{fig:c11} have $48,24,16$ tails,
respectively. Here
\[
\Rc_3=816,\quad e=279\thinsep312,\quad\Ec_3=837\thinsep560\thinsep592+441M_T,\qquad M_T=6\thinsep336+M_{T,2}+M_{T,3}.
\]
The first row contributes $48\cdot132=6\thinsep336$ to $M_T$. Keeping the other two sums explicit,
we get
\[
\wst(X_0(23^3))=4\cdot1036\cdot1035\,\gcan(0,\infty)+\left(\frac{796\thinsep836}{5\thinsep819}-\frac{147M_T}{93\thinsep104}\right)\log23.
\]
In this example both elliptic point counts vanish and the height term is zero by
Proposition~\ref{prop:selfint}.

\parhead{The remaining terms for arbitrary \texorpdfstring{$r$}{r}}Take $p\ge17$, so $h\ge2$. The two outer
paths and the four paths to $I_1^\pm,I_{r-1}^\pm$ in each row were determined directly in Table~\ref{tab:outer}.
The ordinary exceptional configurations disappear as explained after Proposition~\ref{prop:inner}.
In particular these six columns have no further incident paths, and their adjacent
supersingular components have positive genus. Put
\[
P_r=\frac{2Ba^2+4Ob_1^2}{W},\qquad a=g+1-h,\qquad b_1=2\gamma_1+h-2,\qquad\Fc_r=\Ec_r-P_r.
\]
This extends the earlier notation to all $r\ge3$.

\begin{proposition}\label{prop:Fr}
For every $r\ge3$, $\Fc_r\ge0$. More precisely, for each of the six columns
$v$ let $I_{vj}$ be the current for $\bb$ going from $v$ into row $j$, and let $l_v=B$ on the outer
columns and $O$ on the other four. Write $\beta_v=-a$ or $b_1$, respectively. Then
\begin{equation}\label{eq:Fr}
\Fc_r=\sum_{v,j}w_jl_v\left(I_{vj}-\frac{\beta_v}{w_jW}\right)^2+\sum_{f\text{ remaining}}\ell_fI_f^2.
\end{equation}
The last sum is over all edges outside the six families just described.
\end{proposition}

\begin{proof}
At $v$ the currents satisfy $\sum_jI_{vj}=\beta_v$. Expanding the square and using
$\sum_j1/w_j=W$ gives
\[
\sum_jw_jl_vI_{vj}^2=\frac{l_v\beta_v^2}{W}+\sum_jw_jl_v\left(I_{vj}-\frac{\beta_v}{w_jW}\right)^2.
\]
Sum over $v$ and apply \eqref{eq:bracket}. No assumption about the unknown interior of a row has
been used.
\end{proof}

Consequently the part of the geometric coefficient left to calculate is a single
nonnegative quantity,
\begin{equation}\label{eq:Cr}
\Cc_r=\frac{(g^2-1)\{2B+(r-2)A\}-2Ba^2-4Ob_1^2}{eW}-\frac{\Fc_r}{e}.
\end{equation}
For $r=3,4$ the first sum in \eqref{eq:Fr} vanishes by Table~\ref{tab:currents}. The second sum then equals
exactly the terms after $P_r$ in \eqref{eq:E3} or \eqref{eq:E4}.

\parhead{The first higher example}Let $p=37$ and $r=5$. The three rows have weight
one. By Figure~\ref{fig:r5two} and Table~\ref{tab:genuscheck} we have
\[
g=5\thinsep933\thinsep474,\quad e=3\thinsep509\thinsep913\thinsep727\thinsep512,\quad W=h=3,\quad a=5\thinsep933\thinsep472,\quad b_1=39.
\]
The three paths between the cusps have equal length. Each contains two outer segments
of length $B$ and three segments of length $A$. Thus
\[
\Rc_5=\frac{2(1\thinsep823\thinsep508)+3(1\thinsep774\thinsep224)}{3}=2\thinsep989\thinsep896.
\]

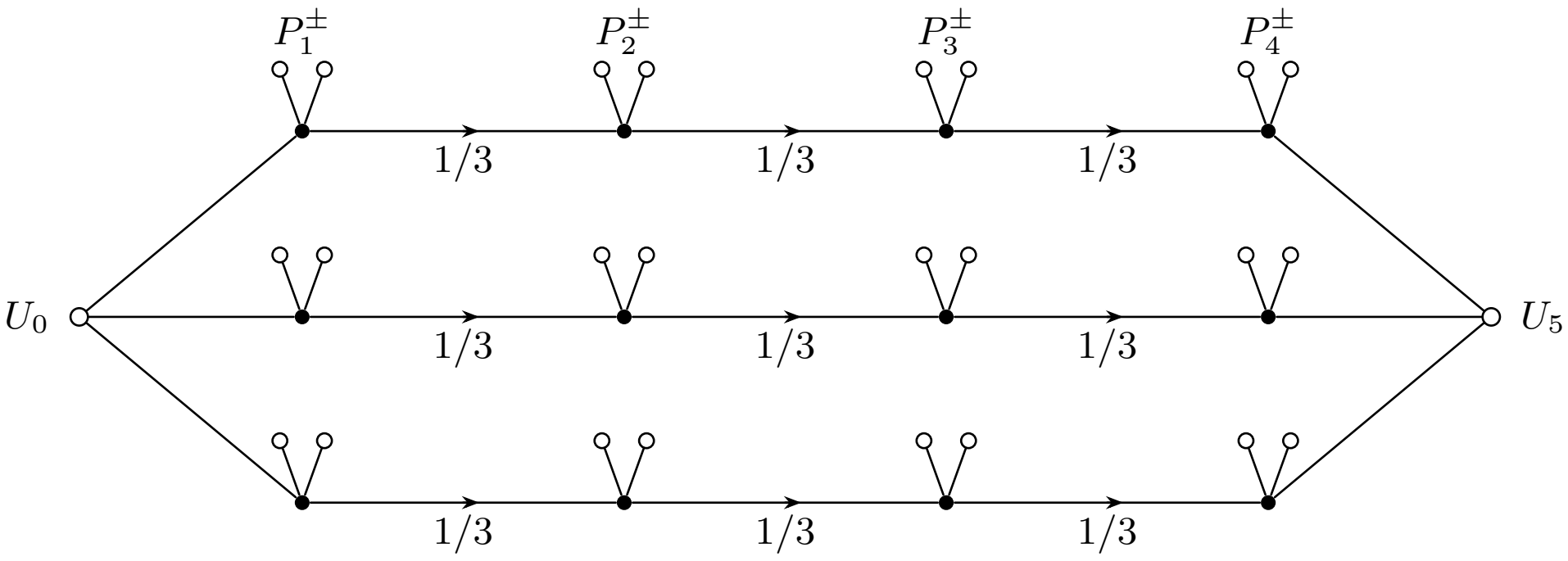
\begin{figure}[ht]
\centering
\begin{tikzpicture}[x=1cm,y=1cm,cv,>={Stealth[length=4pt]}]
  \node[ov] (U0) at (0,0) {}; \node[tlab,left] at (-0.1,0) {$U_0$};
  \node[ov] (U5) at (11.4,0) {}; \node[tlab,right] at (11.5,0) {$U_5$};
  \foreach \yy in {1.5,0,-1.5}{%
    \foreach \x [count=\i] in {1.8,4.4,7.0,9.6}{%
      \node[fv] (v\i) at (\x,\yy) {};
      \node[ov,minimum size=3.4pt] (pp) at (\x-0.18,\yy+0.5) {}; \node[ov,minimum size=3.4pt] (pm) at (\x+0.18,\yy+0.5) {};
      \draw (pp) -- (v\i) -- (pm);}
    \draw (U0) -- (v1); \draw (v4) -- (U5);
    \foreach \a/\b in {1/2,2/3,3/4}{\draw (v\a) -- (v\b); \draw[->] ($(v\a)!0.5!(v\b)$) -- ($(v\a)!0.55!(v\b)$);
      \node[tlab] at ($(v\a)!0.5!(v\b)+(0,-0.25)$) {$1/3$};}}
  \foreach \x [count=\i] in {1.8,4.4,7.0,9.6} \node[tlab] at (\x,2.3) {$P_{\i}^\pm$};
\end{tikzpicture}
\caption{Unit current between the cusps of $X_0(37^5)$. Open circles with the same column
and sign are identified in the three rows. Their short branches carry zero current for $\bxi$. This is
a calculation on the pruned graph.}\label{fig:unitcurrent}
\end{figure}

The two sections enter symmetrically in $\bb$. Substituting the six known column
contributions gives
\[
P_5=42\thinsep799\thinsep057\thinsep812\thinsep031\thinsep063\thinsep416.
\]
Keeping the remaining term in \eqref{eq:Cr} we obtain
\[
\Cc_5=\frac{1\thinsep901\thinsep131\thinsep018\thinsep416\thinsep164}{106\thinsep827\thinsep177}-\frac{\Fc_5}{3\thinsep509\thinsep913\thinsep727\thinsep512}.
\]
For instance, if a path in a row contains a vertex supporting a tree of genus $u$, one
must insert that vertex, add $2u-1$ to the inflow at the attachment, and include the
terms of \eqref{eq:tree} for the edges in the tree. Knowing only the combined genus $1\thinsep927\thinsep584$
in each row does not supply these data.

\parhead{The asymptotic formula}For $N=p^r$ the estimate for the canonical Green
function of Majumder and von Pippich \cite[Th.~1.2]{MvP} gives
\begin{equation}\label{eq:green}
4g(g-1)\gcan(0,\infty)=2g(1-g)\Gcan(0,\infty)=2g\log N+o(g\log N).
\end{equation}
The height estimate of \cite[\S6]{MU}, in the form of \cite[\S4.4, (18)]{DoM}, gives $\hh_0=O((r+
1)^2\log N)$, since the number of divisors of $p^r$ is $r+1$. Only the generic divisor class is
involved here. The self-intersection of the model over $\Z$ is a different invariant from
\eqref{eq:wst}.

\begin{theorem}\label{thm:asym}
For $r=3$ and $r=4$ one has
\begin{equation}\label{eq:asym34}
\wst(X_0(p^r))=2g_r\log(p^r)+o(g_r\log(p^r)).
\end{equation}
More generally, for every fixed $r\ge3$ one has
\begin{equation}\label{eq:asymr}
\frac{\wst(X_0(p^r))}{g_r\log(p^r)}=3-\frac{2}{r}-\frac{\Fc_r}{reg_r}+o(1).
\end{equation}
In particular the upper limit is at most $3-2/r$. For each such $r$, \eqref{eq:asym34} holds if and
only if $\Fc_r/(eg_r)\longrightarrow r-2$.
\end{theorem}

\begin{proof}
For $r=3,4$, Corollary~\ref{cor:C34} gives $\Cc_r\log p=O(p^{r-1}\log p)=o(g\log N)$. Insert
this and \eqref{eq:green} into Theorem~\ref{thm:selfint}. For general fixed $r$ we have $g\sim p^r/12$, $a\sim g$ and
$W\sim p/12$. Consequently
\[
\frac{(g^2-1)\Rc_r}{eg}\longrightarrow r,\qquad\frac{2Ba^2}{eWg}\longrightarrow2,\qquad\frac{4Ob_1^2}{eWg}\longrightarrow0.
\]
Equations \eqref{eq:main} and \eqref{eq:Cr}, with $\log N=r\log p$, now give \eqref{eq:asymr}. The upper bound
follows from Proposition~\ref{prop:Fr}.
\end{proof}

The expansions of Corollary~\ref{cor:C34} concern only the geometric term. The error in
\eqref{eq:green} may be larger than that term, so these expansions do not give a second term of
\eqref{eq:asym34}.

\subsection{Stable Faltings height}Let $h_{\mathrm{Fal}}(J_0(N))$ be the stable Faltings height of the
Jacobian and $\delta_{\mathrm{Fal}}(X_0(N))$ the delta invariant of the complex curve. We use the
normalization of \cite[(3.1)]{BC}. The arithmetic Noether formula \cite[Th.~2.5]{MB} reads
\begin{equation}\label{eq:noether}
\begin{aligned}
12h_{\mathrm{Fal}}(J_0(N))={}&\wst(X_0(N))+\frac{J_r}{e}\log p\\
&+\delta_{\mathrm{Fal}}(X_0(N))-4g\log(2\pi).
\end{aligned}
\end{equation}
Indeed each of the $s$ primes has residue field of order $p^2$ and the same number $J_r$ of
geometric nodes, counted on the regular fibre. Their total contribution divided by $d_K$
is $sJ_r\log(p^2)/(2se)$. Equivalently, on the stable model a node of thickness $\ell$ contributes
$\ell$ to $J_r$.

For $r=3,4$ the calculation of \S\ref{sec:ss} takes the form
\begin{equation}\label{eq:Jr}
J_r=\Big(\sum_jw_j\Big)\big(2\delta B+2(r-1)O+(r-2)A\big)+M_T+M_D.
\end{equation}
This extends the count following Corollary~\ref{cor:Jr} to the four classes, with the same
convention on tail thicknesses as in Proposition~\ref{prop:E34}. The factor here is $\sum_jw_j$. In the
resistance formula one instead sums the reciprocal weights.

\begin{table}[ht]
\caption{Finite term in the Noether formula, in units of $\log p$. Compare Table~\ref{tab:nodes}.}\label{tab:noether}
\small
\begin{tabular*}{\textwidth}{@{\extracolsep{\fill}}llrrr@{}}
\toprule
$p$ & $r$ & $e$ & $J_r$ & $J_r/e$\\
\midrule
13 & 3 & $28\thinsep392$ & $1\thinsep424$ & $178/3\thinsep549$\\
13 & 4 & $4\thinsep798\thinsep248$ & $64\thinsep740$ & $415/30\thinsep758$\\
37 & 3 & $1\thinsep872\thinsep792$ & $90\thinsep744$ & $199/4\thinsep107$\\
37 & 4 & $2\thinsep563\thinsep852\thinsep248$ & $12\thinsep021\thinsep300$ & $475/101\thinsep306$\\
\bottomrule
\end{tabular*}
\end{table}

For instance, at $p=13$, $r=3$ the coefficient of $\log13$ in the sum of the two finite
corrections in \eqref{eq:noether} is
\[
\frac{83\thinsep558}{3\thinsep549}+\frac{178}{3\thinsep549}=\frac{27\thinsep912}{1\thinsep183}.
\]
The first summand comes from the vertical divisors and the second from the double
points. The analytic term and the height in \eqref{eq:13cube} must also be retained.

\begin{corollary}\label{cor:faltings}
For $r=3,4$ the stable Faltings height satisfies
\[
h_{\mathrm{Fal}}(J_0(p^r))=\frac16\,g_r\log(p^r)+o(g_r\log(p^r)).
\]
For any fixed $r\ge3$ one has
\begin{equation}\label{eq:faltingsr}
\frac{12h_{\mathrm{Fal}}(J_0(p^r))}{g_r\log(p^r)}=3-\frac2r-\frac{\Fc_r-J_r}{reg_r}+o(1).
\end{equation}
The upper limit of the left hand side is at most $3-2/r$.
\end{corollary}

\begin{proof}
By Jorgenson and Kramer \cite[Th.~5.6]{JK}, $\delta_{\mathrm{Fal}}(X_0(N))=O(g)$. In \eqref{eq:Jr} the
sum of the weights is $p/12+O(1)$. Using \eqref{eq:MTMD} and the bounds following it, we obtain
\[
\frac{J_3}{e}=\frac1{24}+O(p^{-1}),\qquad\frac{J_4}{e}=\frac{1}{6p}+O(p^{-2}),
\]
with $e$ taken at the respective level. In the first formula the leading contribution is
from the $T$'s. In the second, the $T$'s and the $D$'s each contribute $1/(12p)+O(p^{-2})$.
The first assertion now follows from \eqref{eq:asym34} and \eqref{eq:noether}. The general identity follows by
substituting \eqref{eq:asymr} in \eqref{eq:noether}.

For the upper bound let $\Jcore$ be the total length of the graph of Theorem~\ref{thm:hel} for
$h\ge2$. Then
\[
\Jcore=\sum_jw_j\big(2B+2(r-1)O+(r-2)A\big)=O(p^r)\quad\text{for fixed }r.
\]
Every edge outside this graph belongs to an attached tree disjoint from both sections.
For each such edge the integer $2g_Y-1$ in \eqref{eq:tree} is odd, so its square is at least
one. These edges all occur in the last sum of \eqref{eq:Fr}. Hence $J_r-\Jcore\le\Fc_r$ and
$\Jcore/(eg)\to0$. This proves the bound.
\end{proof}

\parhead{Scope of the calculation}The identity \eqref{eq:main} uses the entire semistable fibre
of Theorem~\ref{thm:ss}. For $r\ge5$, \eqref{eq:Fr} specifies which currents and lengths must still be
determined to evaluate its geometric part. The estimates here leave open the limit of
$\Fc_r/(eg_r)$ and the leading coefficient of the stable Faltings height at these levels.

\section{An effective Bogomolov conjecture}\label{sec:bog}

Let $X=X_0(p^r)$, $g=g_r$, and let $D=(\infty)$ be the divisor of degree one given by the
cusp at infinity. We consider the embedding
\[
\phi_D:X\longrightarrow J_0(p^r),\qquad x\longmapsto[x-D].
\]
We wish to determine a bound below which only finitely many points of $X(\Qb)$ occur,
and another below which there are infinitely many. Following \cite[\S4]{BC}, we pass from the
stable arithmetic self-intersection in \eqref{eq:main} to the admissible self-intersection of Zhang
\cite{Zha}. The difference is determined by the special fibres of the model in Theorem~\ref{thm:ss}.

We write $\hTh$ for the absolute N\'eron--Tate height of the principal theta polarization,
as in \S\ref{sec:arakelov}. We also use $\hZ=2\hTh$, Zhang's height divided by $[K:\Q]$. In this latter
convention Theorem~\ref{thm:bog34} gives the analogue of \cite[Th.~1.1]{BC} for $r=3,4$. For higher
powers Corollary~\ref{cor:higher} relates the same asymptotic question to $\Fc_r$ of Proposition~\ref{prop:Fr}.
Theorem~\ref{thm:explicit} gives a positive bound for every $p\ge5$, $r\ge3$, independent of the
evaluation of $\Fc_r$.

\subsection{Dual graphs}For each $\fp_i\mid p$ let $\Gamma_{\fp_i}$ be the metrized dual graph of the geometric
special fibre of $\X$. The graphs are isometric by Theorem~\ref{thm:ss}. Write $\Gamma_r$ for any one of
them. A vertex $v$ has weight $g_v$, the geometric genus of the corresponding component.
A node of the regular fibre gives an edge of length one. We suppress rational vertices
of valence two by adding lengths. In particular a node of the stable fibre of thickness
$n_P$ gives a segment of length $n_P$, by Figure~\ref{fig:resolution}. We have
\begin{equation}\label{eq:lengthgraph}
\ell(\Gamma_r)=\sum_Pn_P=J_r,\qquad g=b_1(\Gamma_r)+\sum_vg_v.
\end{equation}
As in \eqref{eq:kv}, the canonical divisor of the graph is
\[
K_{\Gamma_r}=\sum_vk_v[v],\qquad k_v=2g_v-2+d_v,\qquad\deg K_{\Gamma_r}=2g-2.
\]
Here $d_v$ is the valence. Thus the coefficients $k_v$ used below are precisely the canonical degrees
used to determine $V_0$ and $V_\infty$ in \S\ref{ss:stableint}. A positive-genus leaf has positive canonical
degree even if it disappears upon pruning.

\parhead{The rows of the dual graph}For the pictures take $p\ge13$. We use lower-case
letters for the components of \S\ref{sec:ss}. Thus $u_0,u_r$ correspond to the two outer columns
and $i_a^\pm$ to $I_a^\pm$. In row $j$ write $h_{j,a}$ and $z_{j,a}$ for $H_a$ and $Z_a$. To simplify the labels the
subscript $j$ will often be omitted. Put
\[
n_j=\frac{p+1}{w_j},\qquad W_+=\sum_{j\in S}w_j,\qquad\Lrow=2\delta B_r+2(r-1)O_r+(r-2)A_r,
\]
where $\delta=0$ if $h=1$ and $\delta=1$ otherwise. For $r=3,4$, the part of the $j$th row left
after removing the tail edges has length $w_j\Lrow$. Hence \eqref{eq:Jr} gives
\begin{equation}\label{eq:ellrow}
\ell(\Gamma_r)=W_+\Lrow+M_T+M_D.
\end{equation}
The two sums of thicknesses are as in Proposition~\ref{prop:E34}.

\begin{table}[ht]
\caption{Reading a row of the dual graph. There is one vertex for each tail in a family. The
last two lines give the lengths for $w_j=1$.}\label{tab:readrow}
\small
\begin{tabular*}{\textwidth}{@{\extracolsep{\fill}}llr@{}}
\toprule
Endpoints & Length & Number in row $j$\\
\midrule
$u_0,h_1$ and $h_{r-1},u_r$ & $w_jB_r$ & $2\delta$\\
$i_a^\pm,h_a$ & $w_jO_r$ & $2(r-1)$\\
$h_a,z_a$ and $z_a,h_{a+1}$ & $w_jA_r/2$ & $2(r-2)$\\
$z_a,t$ & $\lambda_r=p^{r-3}(p^2-1)/4$ & $2(r-2)n_j$\\
$h_2,d$ at $r=4$ & $B_4$ & $n_j$\\
\bottomrule
\end{tabular*}
\end{table}

For $r=3$ the path in a row runs through $u_0,h_1,z_1,h_2,u_3$. Each $h_a$ is joined to
both $i_a^+$ and $i_a^-$. The $2n_j$ leaves at $z_1$ have genus $(p-1)/2$. In the next four figures
the letter at the centre of a row specifies its supersingular value. A small fan marked
by a number denotes that many separate pendant edges. Only black dots are vertices.

For a supersingular row of weight one we draw the main path with a thin solid line
and the paths to $i_a^\pm$ with dotted lines. The row $E$ over $1728$ has a wavy line and short
dashes. The row $F$ over $0$ has a heavy line and long dashes. Each row labelled $kL$ is
repeated $k$ times, keeping only $u_0,u_3$ and the four $i_a^\pm$ in common. All other vertices
are distinct.

\tikzset{
  rowL/.style={line width=0.45pt},
  rowLi/.style={line width=0.45pt,densely dotted},
  rowE/.style={line width=0.45pt,decorate,decoration={snake,amplitude=0.9pt,segment length=4pt}},
  rowEi/.style={line width=0.45pt,dashed,dash pattern=on 1.6pt off 1.6pt},
  rowF/.style={line width=1.1pt},
  rowFi/.style={line width=0.45pt,dash pattern=on 4pt off 2.5pt},
}
\newcommand{\dgrow}[8]{%
  \node[fv] (h1) at (#2,#1) {}; \node[fv] (z1) at (6.04,#1) {}; \node[fv] (h2) at (#3,#1) {};
  \draw[#4] (0,0) -- (h1); \draw[#4] (h1) -- (z1) -- (h2); \draw[#4] (h2) -- (#8,0);
  \draw[#5] (2.98,2.4) -- (h1) -- (2.98,-2.42);
  \draw[#5] (9.14,2.4) -- (h2) -- (9.14,-2.42);
  \foreach \dx in {-0.35,0,0.35} {\node[fv,minimum size=2.4pt] (l) at (6.04+\dx,#1+0.38) {}; \draw (z1) -- (l);}
  \node[font=\scriptsize,right] at (6.4,#1+0.38) {$#7$};
  \node[tlab] at (6.04,#1-0.3) {$#6$};}
\newcommand{\dgframe}{%
  \node[fv] at (0,0) {}; \node[tlab,left] at (-0.1,0) {$u_0$};
  \node[fv] at (12.12,0) {}; \node[tlab,right] at (12.22,0) {$u_3$};
  \foreach \x/\a in {2.98/1,9.14/2}{%
    \node[fv] at (\x,2.4) {}; \node[tlab] at (\x,2.7) {$i_{\a}^+$};
    \node[fv] at (\x,-2.42) {}; \node[tlab] at (\x,-2.75) {$i_{\a}^-$};}}

\begin{figure}[ht]
\centering
\begin{tikzpicture}[x=1cm,y=1cm]
  \dgframe
  \dgrow{1.52}{3.84}{10.0}{rowL}{rowLi}{L_k}{24k+4}{12.12}
  \dgrow{0}{2.9}{9.06}{rowL}{rowLi}{L_2}{24k+4}{12.12}
  \dgrow{-1.49}{2.1}{8.2}{rowL}{rowLi}{L_1}{24k+4}{12.12}
  \node[tlab] at (7.85,0.78) {$\vdots$};
\end{tikzpicture}
\caption{The cubic dual graph for $p=12k+1$ with $k\ge3$. The three interior dots of a
main path represent $h_1,z_1,h_2$. At $p=13$ use the single row in Figure~\ref{fig:13graph}.}\label{fig:dg1}
\end{figure}
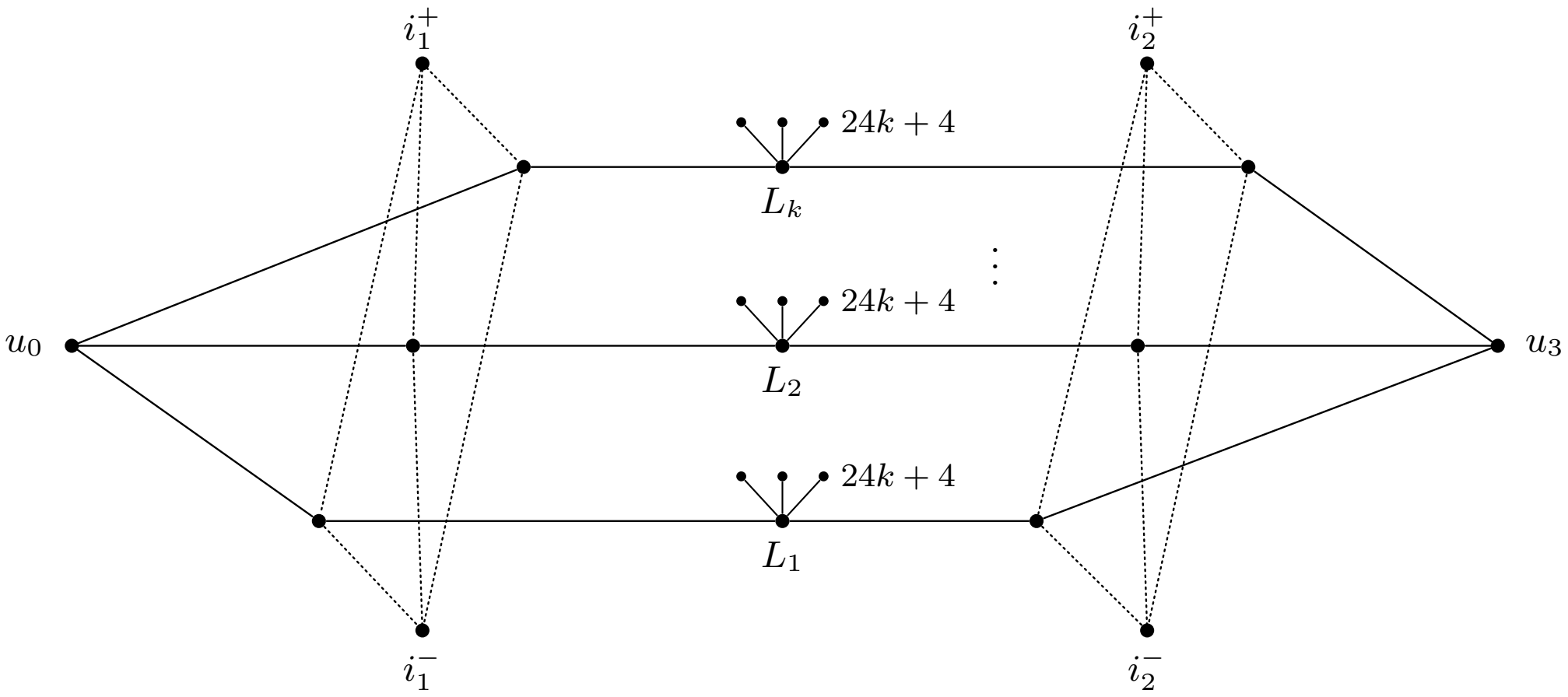

\noindent$p=12k+1$. Each $h_a$ has genus $6k$, and each $i_a^\pm$ has genus $3k^2-3k+1$. All tails have
thickness $\lambda_3$. Hence
\[
\ell(\Gamma_3)=k\Lrow+k(24k+4)\lambda_3.
\]

\begin{figure}[ht]
\centering
\begin{tikzpicture}[x=1cm,y=1cm]
  \dgframe
  \dgrow{0.98}{3.74}{9.9}{rowL}{rowLi}{kL}{24k+12}{12.12}
  \dgrow{-0.98}{2.22}{8.36}{rowF}{rowFi}{F}{8k+4}{12.12}
\end{tikzpicture}
\caption{The cubic dual graph for $p=12k+5$. The heavy path and the four long-dashed
edges belong to the row over $0$.}\label{fig:dg5}
\end{figure}
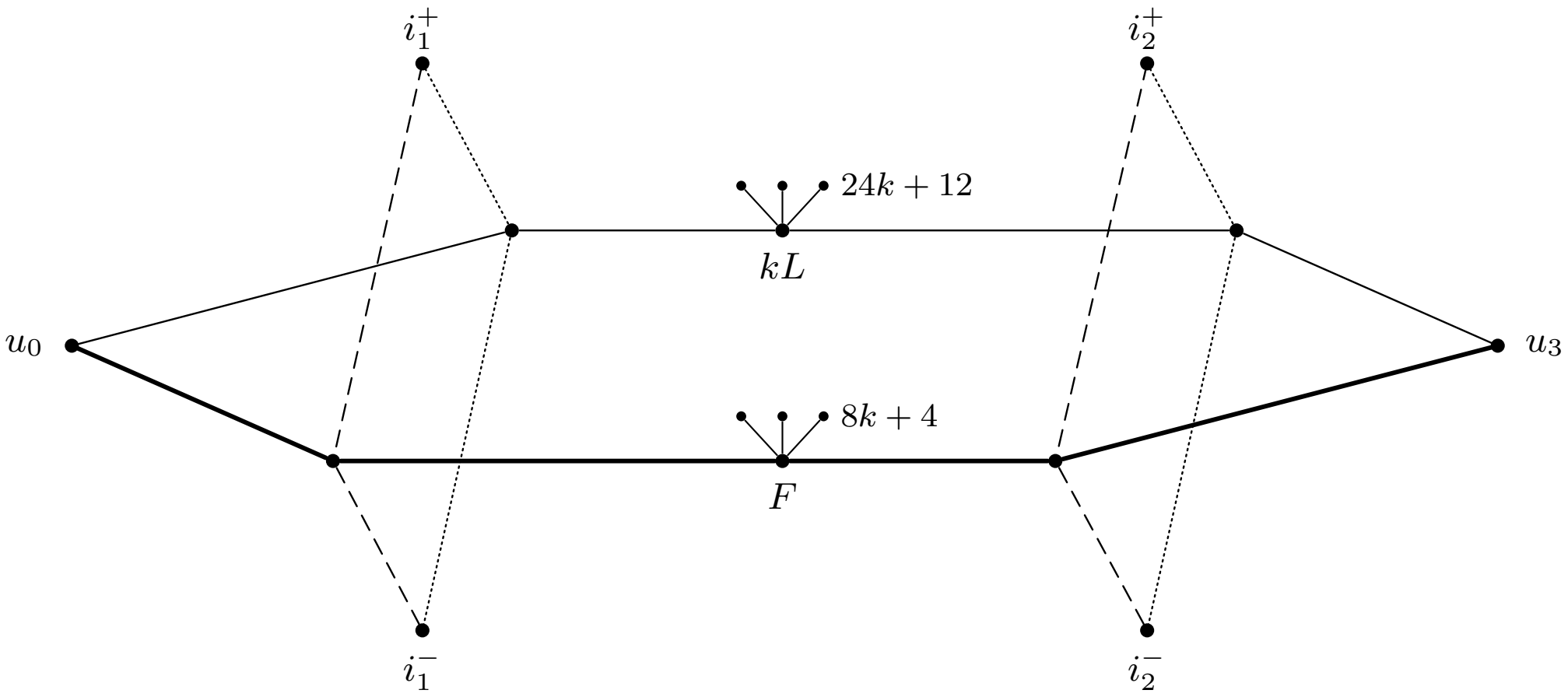

\noindent$p=12k+5$. The genera of $h_a$ on $L,F$ are $6k+2,2k$, respectively, and $g(i_a^\pm)=3k^2-k$.
The lengths on the main path and on the four inner branches in $F$ are three times
those in $L$. Writing $M_{T,w}$ as in Table~\ref{tab:classes}, we obtain
\[
\ell(\Gamma_3)=(k+3)\Lrow+k(24k+12)\lambda_3+M_{T,3}.
\]

\begin{figure}[ht]
\centering
\begin{tikzpicture}[x=1cm,y=1cm]
  \dgframe
  \dgrow{0.96}{3.74}{9.95}{rowE}{rowEi}{E}{12k+8}{12.12}
  \dgrow{-0.98}{2.22}{8.36}{rowL}{rowLi}{kL}{24k+16}{12.12}
\end{tikzpicture}
\caption{The cubic dual graph for $p=12k+7$. The wavy path and the four short-dashed
edges belong to the row over $1728$.}\label{fig:dg7}
\end{figure}
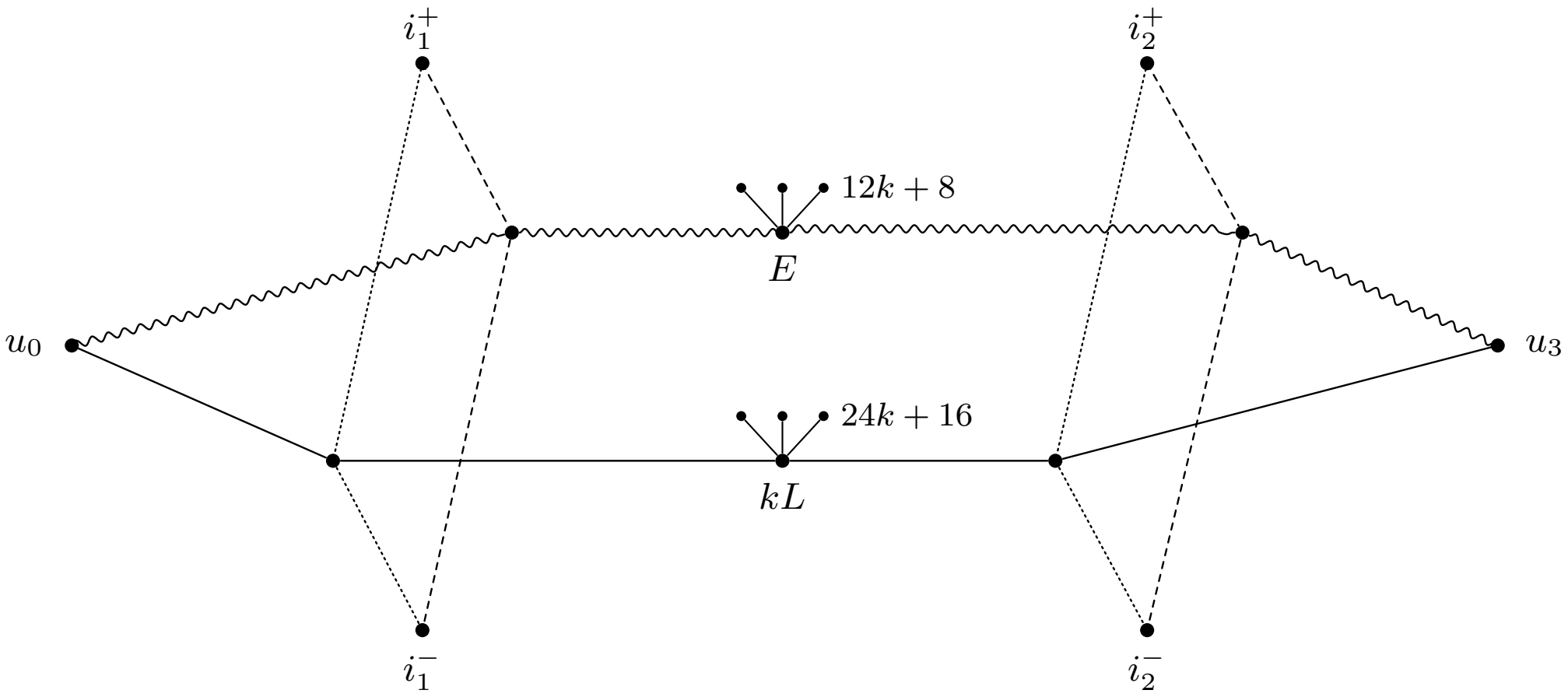

\noindent$p=12k+7$. The genera of $h_a$ on $L,E$ are $6k+3,3k+1$, respectively, and $g(i_a^\pm)=3k^2$.
The row over $1728$ has weight two. We find
\[
\ell(\Gamma_3)=(k+2)\Lrow+k(24k+16)\lambda_3+M_{T,2}.
\]

\begin{figure}[ht]
\centering
\begin{tikzpicture}[x=1cm,y=1cm]
  \dgframe
  \dgrow{1.49}{3.84}{10.03}{rowE}{rowEi}{E}{12k+12}{12.12}
  \dgrow{0}{2.9}{9.06}{rowL}{rowLi}{kL}{24k+24}{12.12}
  \dgrow{-1.52}{2.07}{8.18}{rowF}{rowFi}{F}{8k+8}{12.12}
\end{tikzpicture}
\caption{The cubic dual graph for $p=12k+11$. The two exceptional paths have distinct
sets of tails.}\label{fig:dg11}
\end{figure}
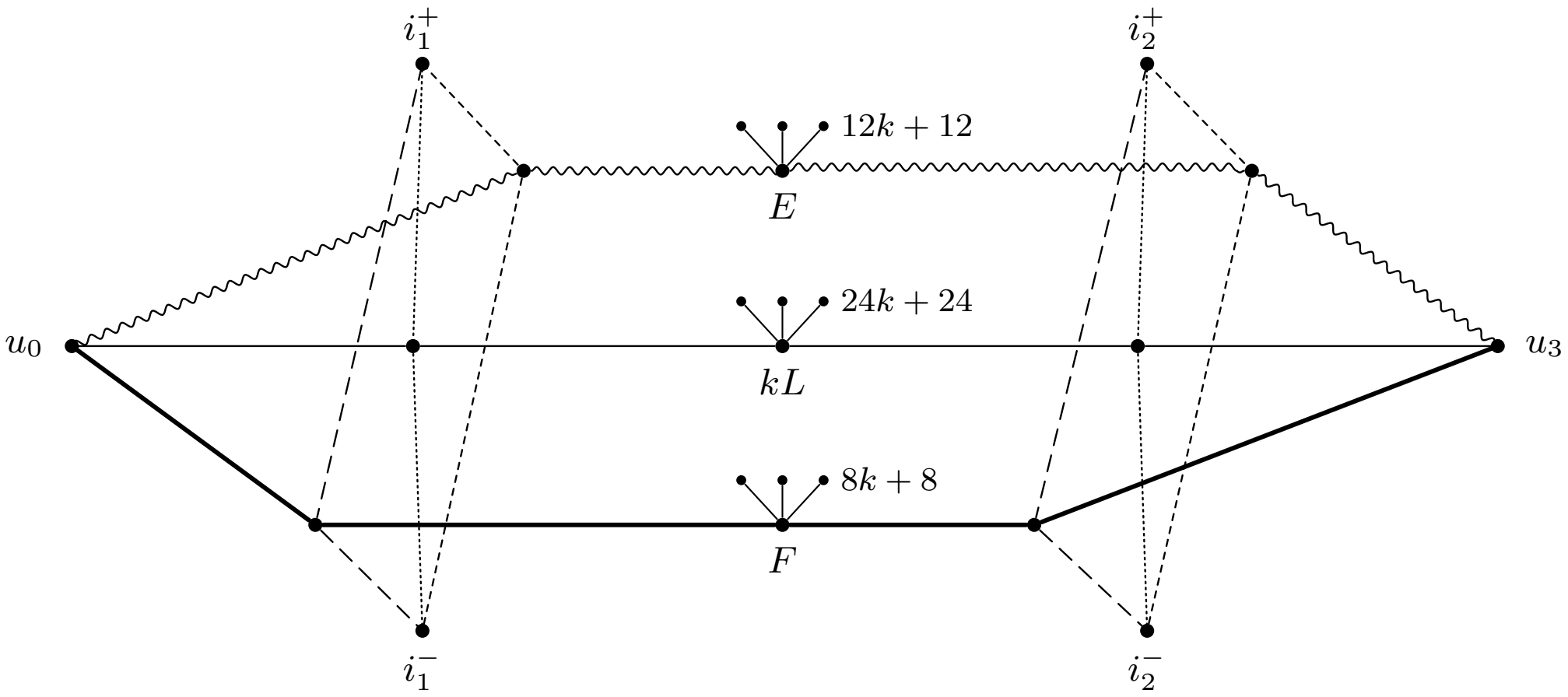

\noindent$p=12k+11$. The genera of $h_a$ on $L,E,F$ are $6k+5,3k+2,2k+1$, respectively, and
$g(i_a^\pm)=3k^2+2k$. Both exceptional values are supersingular. Thus
\[
\ell(\Gamma_3)=(k+5)\Lrow+k(24k+24)\lambda_3+M_{T,2}+M_{T,3}.
\]
In each case $g(u_0)=g(u_3)=g(z_1)=0$ whenever these vertices are present, and the
genus at each $t$ is $(p-1)/2$.

\parhead{The graph at level four}In this case there is a third pair of inner ordinary
vertices. The middle vertex $h_2$ in each row meets $z_1,z_2,i_2^+,i_2^-$ and $n_j$ vertices $d$ of
genus $p(p-1)/2$. The leaves at $z_1$ and $z_2$ are of the same kind as those at the cubic
level.

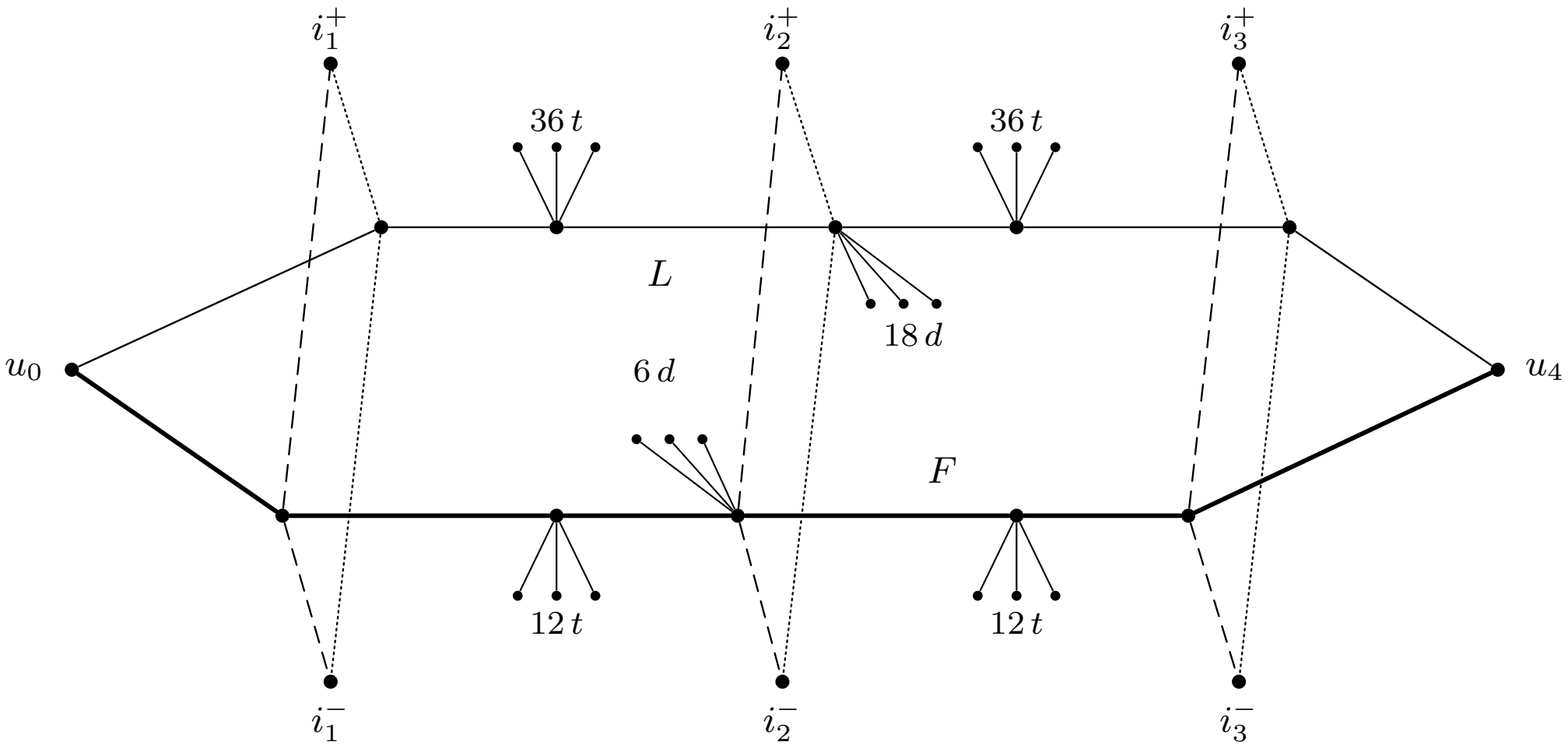
\begin{figure}[ht]
\centering
\begin{tikzpicture}[x=1cm,y=1cm]
  \node[fv] (u0) at (0,0) {}; \node[tlab,left] at (-0.1,0) {$u_0$};
  \node[fv] (u4) at (12.12,0) {}; \node[tlab,right] at (12.22,0) {$u_4$};
  \foreach \x/\a in {2.2/1,6.04/2,9.92/3}{%
    \node[fv] at (\x,2.6) {}; \node[tlab] at (\x,2.9) {$i_{\a}^+$};
    \node[fv] at (\x,-2.65) {}; \node[tlab] at (\x,-2.98) {$i_{\a}^-$};}
  \foreach \nm/\x in {a1/2.63,b1/4.12,a2/6.49,b2/8.03,a3/10.35} \node[fv] (L\nm) at (\x,1.21) {};
  \draw[rowL] (u0) -- (La1) -- (Lb1) -- (La2) -- (Lb2) -- (La3) -- (u4);
  \foreach \i/\x in {1/2.2,2/6.04,3/9.92} {\draw[rowLi] (\x,2.6) -- (La\i) -- (\x,-2.65);}
  \foreach \nm/\x in {a1/1.79,b1/4.12,a2/5.66,b2/8.03,a3/9.49} \node[fv] (F\nm) at (\x,-1.24) {};
  \draw[rowF] (u0) -- (Fa1) -- (Fb1) -- (Fa2) -- (Fb2) -- (Fa3) -- (u4);
  \foreach \i/\x in {1/2.2,2/6.04,3/9.92} {\draw[rowFi] (\x,2.6) -- (Fa\i) -- (\x,-2.65);}
  \foreach \c in {Lb1,Lb2} {\foreach \dx in {-0.33,0,0.33} {\node[fv,minimum size=2.4pt] (l) at ($(\c)+(\dx,0.68)$) {}; \draw (\c) -- (l);}}
  \node[font=\scriptsize] at (4.12,2.12) {$36\,t$}; \node[font=\scriptsize] at (8.03,2.12) {$36\,t$};
  \foreach \dx in {0.3,0.58,0.86} {\node[fv,minimum size=2.4pt] (l) at ($(La2)+(\dx,-0.65)$) {}; \draw (La2) -- (l);}
  \node[font=\scriptsize] at (7.15,0.3) {$18\,d$};
  \foreach \c in {Fb1,Fb2} {\foreach \dx in {-0.33,0,0.33} {\node[fv,minimum size=2.4pt] (l) at ($(\c)+(\dx,-0.68)$) {}; \draw (\c) -- (l);}}
  \node[font=\scriptsize] at (4.12,-2.15) {$12\,t$}; \node[font=\scriptsize] at (8.03,-2.15) {$12\,t$};
  \foreach \dx in {-0.3,-0.58,-0.86} {\node[fv,minimum size=2.4pt] (l) at ($(Fa2)+(\dx,0.65)$) {}; \draw (Fa2) -- (l);}
  \node[font=\scriptsize] at (4.95,0.0) {$6\,d$};
  \node[tlab] at (5.0,0.82) {$L$}; \node[tlab] at (7.4,-0.85) {$F$};
\end{tikzpicture}
\caption{The dual graph of $X_0(17^4)$ with the two valence-two outer vertices retained. The
upper row has weight one and the lower row has weight three. Each fan records the number
and type of its leaves.}\label{fig:dg17}
\end{figure}

For $p=17$ we have $h=2$, $W_+=4$, and the two rows have $n_j=18,6$, respectively.
In either row the inner genera are $\gamma_1,\gamma_2,\gamma_1$ for each sign. The three $h_a$ have genus $8$
above and $2$ below. Reading off the lengths gives
\[
\ell(\Gamma_4)=4(2B_4+6O_4+2A_4)+72\lambda_4+18B_4+M_{T,3}+M_{D,3}.
\]
For any of the four cases the sums on the right of \eqref{eq:ellrow} are obtained by adding $4(p+1)\lambda_4$
and $(p+1)B_4$ per weight-one row, and the actual tail sums for the rows $E,F$ present.
Here $\lambda_4$ and $B_4$ are thicknesses over $K$, whose ramification index is $p$ times the index
used in \cite[Table~5]{Ts}.

\parhead{Higher powers}For $h\ge2$ let $\Gamma_r^\circ$ denote the union of the paths on cycles. We
retain the points of attachment on those paths, with the lengths induced from $\Gamma_r$.
Theorem~\ref{thm:hel} gives
\begin{equation}\label{eq:Jcore}
\Jcore=\ell(\Gamma_r^\circ)=W_+\big(2B_r+2(r-1)O_r+(r-2)A_r\big).
\end{equation}
In fact, in the graph of that theorem an edge in one row separates two nonempty sets
of ordinary endpoints of that row. A second row joins the two sets, so the edge is on a
cycle. The remaining parts of $\Gamma_r$ are trees, each attached in one point. The two cusps
lie on $\Gamma_r^\circ$ as in Figure~\ref{fig:sections}.

\begin{figure}[ht]
\centering
\begin{tikzpicture}[x=1cm,y=1cm]
  \draw[cv] (0,0) -- (4.29,0); \node[fv] at (0,0) {}; \node[fv] at (4.29,0) {};
  \node[fv] (gv) at (2.15,0) {}; \node[tlab] at (2.15,-0.28) {$g_v$};
  \node[fv] (a0) at (2.15,1.19) {}; \node[fv] (a1) at (1.06,2.1) {}; \node[fv] (a2) at (3.28,2.1) {};
  \draw[cv] (gv) -- (a0) -- (a1); \draw[cv] (a0) -- (a2);
  \node[tlab] at (2.5,1.19) {$u_0$}; \node[tlab] at (1.06,2.38) {$u_1$}; \node[tlab] at (3.28,2.38) {$u_2$};
  \node[tlab] at (1.92,0.6) {$f$};
  \draw[-{Stealth[length=4pt]}] (4.85,0.83) -- (6.74,0.83);
  \draw[cv] (7.3,0) -- (11.62,0); \node[fv] at (7.3,0) {}; \node[fv] at (11.62,0) {}; \node[fv] at (9.44,0) {};
  \node[tlab] at (9.44,-0.3) {$g_v+u_0+u_1+u_2$};
  \node[tlab] at (9.44,1.27) {$u_f=u_0+u_1+u_2$};
\end{tikzpicture}
\caption{Contraction of a tree for the purpose of computing resistances. Labels are genera.
The genus of the detached part is transferred to the point of attachment. Its edge lengths are
recorded separately.}\label{fig:contract}
\end{figure}
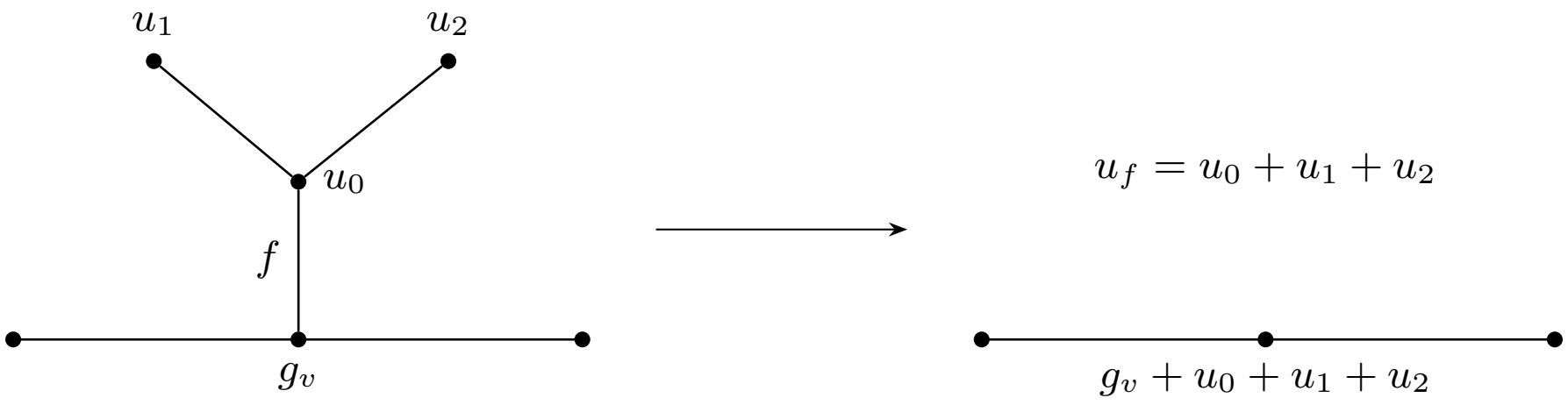

For an edge $f$ outside $\Gamma_r^\circ$, let $\ell_f$ be its length and $u_f$ the sum of the genera on
the side away from $\Gamma_r^\circ$. We give the attachment point the additional genus of the
contracted tree. Its new canonical coefficient is the sum of the old coefficients at that
point and on the contracted tree. Indeed the point loses one edge and gains $2u_f$ in
twice its genus, while the sum on the detached side is $2u_f-1$ by \eqref{eq:tree}.

Denote the graph with these new weights by $\Gamma_r^\circ$ also. Distances between points on
this graph do not increase when trees are discarded, and effective resistances between
them are unchanged. The following calculation keeps track of the part of the admissible
intersection which would be lost if we used the pruned graph alone.

\subsection{Admissible pairing}Let $\Gamma$ be one of the preceding graphs. Give a segment of
length $\ell$ resistance $\ell$, and denote by $R(x,y)$ the effective resistance between its points
$x,y$. Subdivision at $x,y$ and \eqref{eq:bracket} give
\[
R(x,y)=[\delta_x-\delta_y,\delta_x-\delta_y]_L.
\]
In particular $R(c_0,c_\infty)=\Rc_r$. For a fixed vertex $o$ put
\[
\tau(\Gamma)=\frac14\int_\Gamma\left(\frac{\partial}{\partial x}R(x,o)\right)^2dx,\qquad\theta(\Gamma)=\sum_{v,w}k_vk_wR(v,w).
\]
The integral is independent of $o$ \cite[\S3]{Cin}. The sum is over \emph{ordered} pairs. For the
polarized graph of genus $g$ the epsilon invariant of Zhang is \cite[Prop.~4.1]{Cin}
\begin{equation}\label{eq:eps}
\varepsilon(\Gamma)=\frac{4(g-1)}{g}\,\tau(\Gamma)+\frac{\theta(\Gamma)}{2g}.
\end{equation}

\begin{proposition}\label{prop:tau}
For $r=3,4$ one has
\[
\frac{4(g-1)}{eg^2}\,\tau(\Gamma_r)=\begin{cases}O(p^{-3})& r=3,\\[2pt]O(p^{-5})& r=4.\end{cases}
\]
For an arbitrary finite graph model of $\Gamma$ containing $o$,
\begin{equation}\label{eq:tauformula}
\tau(\Gamma)=\sum_{f=vw}\frac{\big(R(v,o)-R(w,o)\big)^2+\frac13\big(\ell_f-R(v,w)\big)^2}{4\ell_f}.
\end{equation}
\end{proposition}

\begin{proof}
The triangle inequality for resistance and the path bound give $|R(x,o)-
R(y,o)|\le R(x,y)\le d(x,y)$. Hence $\tau(\Gamma_r)\le J_r/4$. Now use the estimates for $J_r/e$ in
Corollary~\ref{cor:faltings} and $g\sim p^r/12$. For the second assertion, place $x$ at distance $s$ from $v$
on an edge of length $\ell$. Series and parallel reduction, or the voltage formula of \cite{BF},
gives
\[
R(x,o)=\Big(1-\frac s\ell\Big)R(v,o)+\frac s\ell R(w,o)+\frac{s(\ell-s)}{\ell^2}\big(\ell-R(v,w)\big).
\]
Differentiate and integrate the square for $0\le s\le\ell$. The mixed term integrates to
zero, giving \eqref{eq:tauformula}.
\end{proof}

\begin{proposition}\label{prop:theta}
As $p\to\infty$ for $r=3$ or $4$ one has
\begin{equation}\label{eq:thetaasym}
\frac{\theta(\Gamma_r)}{2ge}=\frac p6+O(1),\qquad\frac{\varepsilon(\Gamma_r)}{e}=\frac p6+O(1).
\end{equation}
\end{proposition}

\begin{proof}
All $k_v$ are nonnegative on the stable graph and sum to $2g-2$. A path via the
ordinary columns and Table~\ref{tab:readrow} show that the diameter is $O(p^{r-1})$. The bounds on
exceptional tail lengths following \eqref{eq:MTMD} suffice here.

Suppose $r=3$. The leaves $t$ in the $k$ rows of weight one have total canonical
degree $2k(p+1)(p-2)=2g+O(p^2)$. Each such row accounts for $O(p^2)$. Ordered
pairs of these leaves on different rows have total weight $4g^2+O(p^5)$. Let $z,z'$ be the
corresponding central vertices. At each of them unit current has two exits of length
$A_3/2$, since the other incident edges are pendant. The energy there is at least $A_3/4$.
Conversely one can send half a unit along each of the two paths through $i_1^+$ and $i_2^+$,
respectively. Thus
\[
A_3/2\le R(z,z')\le A_3/2+O_3.
\]
The upper bound is the energy of this particular unit flow. The actual current minimizes
the energy, as follows by subtracting it from any unit flow and summing by parts.
Adding the two pendant edges gives $R(t,t')=2\lambda_3+A_3/2+O(p)=p^2+O(p)$. The
remaining pairs have total weight $O(p^5)$, so $\theta(\Gamma_3)=4g^2p^2+O(p^7)$.

For $r=4$ let $m=k(p+1)(p(p-1)-1)=g+O(p^3)$ be the total degree of the leaves
$d$ in the weight-one rows. Together with $i_2^\pm$ their weight is $M=m+2b_2=2g+O(p^3)$.
After moving each such $d$ to its $h_2$, all these vertices are at distance $O(p^2)$ from one
another via the middle ordinary columns. For distinct endpoints add $B_4$ for each $d$ in
the pair. This gives
\[
\theta(\Gamma_4)=2B_4mM+O(p^{10}).
\]
Indeed the omitted pairs have weight $O(p^7)$ and distance $O(p^3)$. The diagonal correction
is at most $2B_4k(p+1)(p(p-1)-1)^2=O(p^9)$. Division by $2ge$ proves the first estimate
at both levels. The tau term divided by $e$ is $O(1)$ by Proposition~\ref{prop:tau}.
\end{proof}

Let $\omega_a$ be the relative dualizing sheaf with Zhang's admissible metric. We put
$\wa(X)=(\omega_a,\omega_a)_a/d_K$, using the same field normalization as in \eqref{eq:wst}.

\begin{lemma}\label{lem:adm}
For every $p\ge5$ and $r\ge3$ one has
\begin{equation}\label{eq:adm}
\wa(X)=\wst(X)-\frac{\varepsilon(\Gamma_r)}{e}\log p.
\end{equation}
For $r=3,4$, as $p$ tends to infinity,
\begin{align}
\wst(X)-\wa(X)&=\Big(\frac p6+O(1)\Big)\log p,\label{eq:admdiff}\\
\wa(X)&=2g\log(p^r)+o(g\log(p^r)).\label{eq:admasym}
\end{align}
\end{lemma}

\begin{proof}
The comparison formula of Zhang \cite[Th.~5.5]{Zha} gives
\[
\wst(X)-\wa(X)=\frac{1}{d_K}\sum_{\fq}\varepsilon(\Gamma_{\fq})\log\#\kappa(\fq).
\]
The graph at each prime away from $p$ is a single vertex and contributes zero. The
remaining $s$ terms are equal. By \eqref{eq:split} their sum divided by $d_K$ is
\[
\frac{s\log(p^2)}{2se}\,\varepsilon(\Gamma_r)=\frac{\log p}{e}\,\varepsilon(\Gamma_r).
\]
This proves \eqref{eq:adm}. Proposition~\ref{prop:theta} gives \eqref{eq:admdiff}, which is $o(g\log(p^r))$. Now apply
Theorem~\ref{thm:asym}.
\end{proof}

\parhead{Comparison with the vertical divisors}Combining \eqref{eq:adm} with \eqref{eq:main} gives, at
every level,
\begin{equation}\label{eq:admmain}
\begin{aligned}
\wa(X)={}&4g(g-1)\big(\gcan(0,\infty)-\Ic\big)-2\hh_0\\
&+\frac{\log p}{e}\big((g^2-1)\Rc_r-\Ec_r-\varepsilon(\Gamma_r)\big).
\end{aligned}
\end{equation}
The finite cusp term $\Ic$ vanishes for $p\ge13$. Here the resistance $\Rc_r$ uses the two cusps,
whereas $\theta(\Gamma_r)$ uses all pairs of vertices with nonzero canonical degrees. Equation \eqref{eq:admdiff}
estimates the difference of the two self-intersections independently of the error in
\eqref{eq:green}.

\parhead{An example with a tree}Take $X=X_0(13^3)$ as in Figure~\ref{fig:13graph}. The graph is a tree,
so $R(x,y)$ is the distance from $x$ to $y$. It follows that
\[
\tau(\Gamma_3)=\frac{J_3}{4}=356.
\]
For an edge $f$ denote by $m_f$ the sum of the canonical degrees on one side of it. The
opposite side has degree $366-m_f$. Every path crossing the edge contributes its length
once, in each order of the endpoints. We obtain
\begin{equation}\label{eq:thetatree}
\theta(\Gamma_3)=2\sum_f\ell_fm_f(366-m_f).
\end{equation}

\begin{figure}[ht]
\centering
\begin{tikzpicture}[x=1cm,y=1cm,cv]
  \node[fv] (l1) at (0,1.14) {}; \node[fv] (l2) at (0,-1.16) {};
  \node[fv] (h1) at (1.59,0) {}; \node[fv] (z1) at (5.1,0) {}; \node[fv] (h2) at (8.64,0) {};
  \node[fv] (r1) at (10.28,1.14) {}; \node[fv] (r2) at (10.28,-1.16) {};
  \draw (l1) -- (h1) -- (l2); \draw (h1) -- (z1) -- (h2); \draw (r1) -- (h2) -- (r2);
  \foreach \x in {4.17,4.62,5.63,6.09} {\node[fv] (t) at (\x,1.14) {}; \draw (t) -- (z1);}
  \node[tlab] at (5.12,1.14) {$\cdots$};
  \node[font=\scriptsize] at (4.4,1.42) {$11\ 11$}; \node[font=\scriptsize] at (5.86,1.42) {$11\ 11$};
  \node[font=\scriptsize,left] at (-0.12,1.14) {$1$}; \node[font=\scriptsize,left] at (-0.12,-1.16) {$1$};
  \node[font=\scriptsize,right] at (10.4,1.14) {$1$}; \node[font=\scriptsize,right] at (10.4,-1.16) {$1$};
  \node[font=\scriptsize] at (1.59,-0.28) {$13$}; \node[font=\scriptsize] at (5.1,-0.3) {$28$}; \node[font=\scriptsize] at (8.64,-0.28) {$13$};
  \node[font=\scriptsize] at (3.35,-0.3) {$72$}; \node[font=\scriptsize] at (6.9,-0.3) {$72$};
  \draw[densely dashed] (2.55,1.54) -- (2.55,-1.44);
  \node[font=\scriptsize] at (0.95,1.7) {$m_f=15$}; \node[font=\scriptsize] at (8.85,1.7) {$366-m_f=351$};
\end{tikzpicture}
\caption{Cutting one of the two edges of length $72$. The numbers beside the dots are the
$k_v$ of Table~\ref{tab:coeff}. The left side has degree $13+1+1=15$.}\label{fig:cut}
\end{figure}
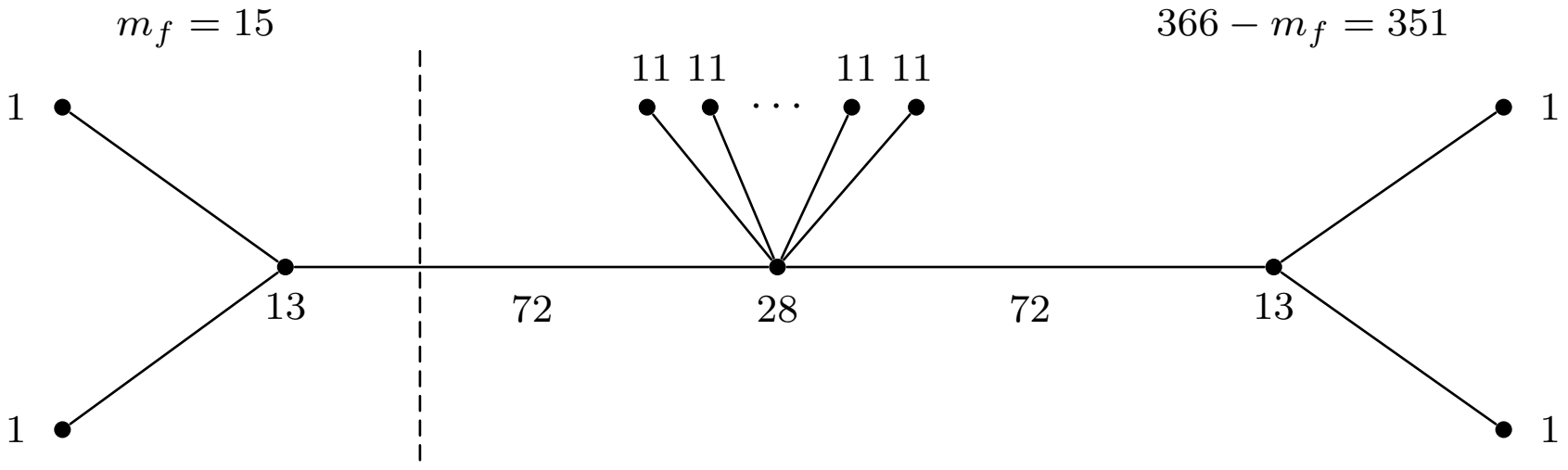

\begin{table}[ht]
\caption{The three contributions to \eqref{eq:thetatree}.}\label{tab:theta13}
\small
\begin{tabular*}{\textwidth}{@{\extracolsep{\fill}}lrrrr@{}}
\toprule
Endpoints & Number & $\ell_f$ & $m_f$ & $366-m_f$\\
\midrule
$i_a^\pm,h_a$ & 4 & 26 & 1 & 365\\
$h_a,z_1$ & 2 & 72 & 15 & 351\\
$z_1,t$ & 28 & 42 & 11 & 355\\
\bottomrule
\end{tabular*}
\end{table}

Consequently $\theta(\Gamma_3)=10\thinsep776\thinsep800$, and
\[
\varepsilon(\Gamma_3)=\frac{4\cdot183\cdot356}{184}+\frac{10\thinsep776\thinsep800}{368}=\frac{706\thinsep124}{23}.
\]
Subtracting $\varepsilon(\Gamma_3)\log13/28\thinsep392$ from \eqref{eq:13cube}, we obtain
\begin{equation}\label{eq:adm13}
\wa(X_0(13^3))=134\thinsep688\,\gcan(0,\infty)+\frac{1\thinsep222\thinsep379}{54\thinsep418}\log13-2\hh_0.
\end{equation}

\parhead{Bridges and the part of the graph on cycles}An edge is a bridge if removing
its interior disconnects the graph. Let $f$ be a bridge of length $\ell_f$ and let the arithmetic
genus on one side be $u_f$, including its cycles. The sum of the canonical degrees on
that side is $m_f=2u_f-1$. Contract the edge, adding the two endpoint genera at the
resulting vertex.

\begin{lemma}\label{lem:bridge}
The amounts by which $\tau,\theta$ and $\varepsilon$ decrease under this contraction are,
respectively,
\begin{equation}\label{eq:bridge}
\frac{\ell_f}{4},\qquad2\ell_fm_f(2g-2-m_f),\qquad\ell_f\left(\frac{4u_f(g-u_f)}{g}-1\right).
\end{equation}
\end{lemma}

\begin{proof}
Choose the base point $o$ at one endpoint. The derivative on the bridge has
absolute value one, and on each of the two pieces the derivative is unchanged by
contraction. Resistances between points on the same side are unchanged, while all
resistances across the bridge decrease by $\ell_f$. The new canonical coefficient is the sum
of those at the two endpoints. This proves the first two formulae. Substitution in \eqref{eq:eps}
gives the third.
\end{proof}

In particular, when $h\ge2$, the contraction of Figure~\ref{fig:contract} gives
\begin{equation}\label{eq:epscore}
\varepsilon(\Gamma_r)=\varepsilon(\Gamma_r^\circ)+\sum_{f\notin\Gamma_r^\circ}\ell_f\left(\frac{4u_f(g-u_f)}{g}-1\right).
\end{equation}
At $r=3,4$ the only bridges then are the tails in Table~\ref{tab:readrow}. Writing $c(u)=4u(g-u)/g-1$,
we get
\[
\varepsilon(\Gamma_r)=\varepsilon(\Gamma_r^\circ)+c\Big(\frac{p-1}{2}\Big)M_T+c\Big(\frac{p(p-1)}{2}\Big)M_D.
\]
The same contraction formula also works for a tree, ending in a single vertex of weight
$g$.

For an unmarked tree attached to the part on cycles, the contribution of $f$ to $\Ec_r$
in \eqref{eq:tree} is $\ell_f(2u_f-1)^2$. Thus its combined contribution to $\Ec_r+\varepsilon(\Gamma_r)$ is particularly
simple,
\begin{equation}\label{eq:combined}
\ell_f\left((2u_f-1)^2+\frac{4u_f(g-u_f)}{g}-1\right)=\frac{4(g-1)}{g}\,\ell_fu_f^2.
\end{equation}

\parhead{Calculation when the graph has cycles}To illustrate \eqref{eq:epscore}, take $p=37$ and
$r=3$. There are three rows of weight one, each with $76$ tails of genus $18$. After the
contraction of the tails the coefficient at each $z_1$ becomes
\[
76+76\cdot35=2\thinsep736.
\]
It is important to retain this number when computing the pairing. Setting it equal to
zero would change $\theta$.

\begin{figure}[ht]
\centering
\begin{tikzpicture}[x=1cm,y=1cm,cv]
  \node[fv] (u0) at (0,0) {}; \node[font=\scriptsize,left] at (-0.1,0) {$1$};
  \node[fv] (u3) at (11.74,0) {}; \node[font=\scriptsize,right] at (11.84,0) {$1$};
  \foreach \x in {2.6,9.17}{%
    \node[fv] at (\x,2.1) {}; \node[font=\scriptsize] at (\x,2.38) {$39$};
    \node[fv] at (\x,-2.02) {}; \node[font=\scriptsize] at (\x,-2.32) {$39$};}
  \foreach \yy/\ha/\hb in {1.24/3.26/9.83,0/2.6/9.17,-1.19/1.94/8.51}{%
    \node[fv] (a) at (\ha,\yy) {}; \node[fv] (z) at (5.86,\yy) {}; \node[fv] (b) at (\hb,\yy) {};
    \draw (u0) -- (a) -- (z) -- (b) -- (u3);
    \draw[densely dotted] (2.6,2.1) -- (a) -- (2.6,-2.02);
    \draw[densely dotted] (9.17,2.1) -- (b) -- (9.17,-2.02);
    \node[font=\scriptsize] at (5.86,\yy+0.25) {$2\thinsep736$};
    \node[font=\scriptsize] at (\ha+1.1,\yy+0.25) {$38$}; \node[font=\scriptsize] at (\hb-1.1,\yy+0.25) {$38$};}
\end{tikzpicture}
\caption{The canonical coefficients on $\Gamma_3^\circ$ at $p=37$. The sum $2+4\cdot39+6\cdot38+3\cdot2\thinsep736=8\thinsep594$
equals $2g-2$.}\label{fig:coeff37}
\end{figure}
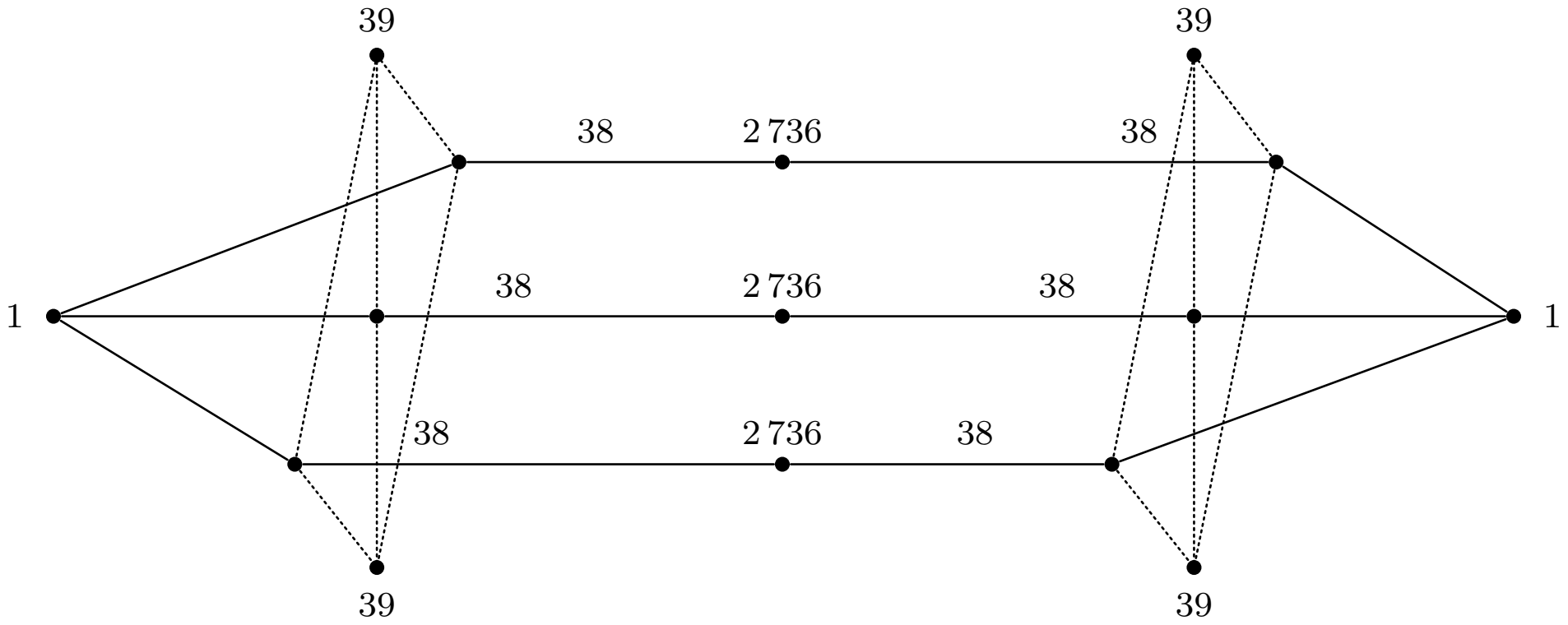

Ground one vertex, invert the reduced Laplacian of \eqref{eq:bracket}, and extend the inverse
by a zero row and column at that vertex. For the resulting matrix $Q$, $R(v,w)=
Q_{vv}+Q_{ww}-2Q_{vw}$. The edge lengths are $1\thinsep332$ on each outer path, $74$ on each inner
branch and $648$ between $h_a$ and $z_1$. Applying \eqref{eq:tauformula} on this graph gives $\tau=128\thinsep192/171$
and the ordered sum gives $\theta=33\thinsep739\thinsep597\thinsep376$. Restore the $228$ bridges of length $342$
by \eqref{eq:bridge}.

\begin{table}[ht]
\caption{Pairings on the full graph. The last column is rounded.}\label{tab:fullpair}
\small
\begin{tabular*}{\textwidth}{@{\extracolsep{\fill}}llrrr@{}}
\toprule
$p$ & $r$ & $\tau(\Gamma_r)$ & $\theta(\Gamma_r)$ & $\varepsilon(\Gamma_r)/e$\\
\midrule
13 & 3 & 356 & $10\thinsep776\thinsep800$ & $1.081327$\\
13 & 4 & $16\thinsep185$ & $57\thinsep185\thinsep634\thinsep792$ & $2.424091$\\
37 & 3 & $3\thinsep461\thinsep666/171$ & $80\thinsep457\thinsep358\thinsep256$ & $5.041038$\\
37 & 4 & $164\thinsep378\thinsep605/57$ & $5\thinsep211\thinsep213\thinsep447\thinsep110\thinsep568$ & $6.368297$\\
\bottomrule
\end{tabular*}
\end{table}

\parhead{The genera at the ends of the graph}To estimate \eqref{eq:epscore} for higher powers
we need a lower bound on $u_f$. It suffices to consider leaves, since every tree cut off
from $\Gamma_r^\circ$ contains a leaf of the full graph. We give the argument using the maps which
forget the last step of a cyclic isogeny.

\begin{lemma}\label{lem:leaf}
Suppose $p\ge23$ and $n\ge3$. Each vertex of valence one in the stable graph
of $X_0(p^n)$ has genus at least $(p-1)/2$.
\end{lemma}

\begin{proof}
Work over $\C_p$, the completion of an algebraic closure of $\Q_p$, and write $X_n$ for
the analytic curve of level $p^n$. Its minimal skeleton $\Sigma_n$ is the stable graph, with lengths
divided by the ramification index when $v_p(p)=1$. The weight at a type II point $x$ is
the genus of the smooth projective residual curve with function field $\widetilde{\Hc(x)}$ over $\kappa$. Here
$\Hc(x)$ is the completed residue field. Stability implies that a leaf has positive weight.
The complement of the skeleton is a disjoint union of open discs.

We recall two facts about a finite morphism $f:X_n\to X_m$, $n>m\ge1$. In this
range of primes $g(X_1)\ge2$. By \cite[Prop.~3.18, Prop.~4.12(1), Th.~4.23]{ABBR},
\[
f^{-1}(\Sigma_m)\subseteq\Sigma_n,\qquad\val_{\Sigma_n}(x)\ge\val_{\Sigma_m}(f(x))\quad\text{if }f(x)\in\Sigma_m.
\]
Indeed, after enlarging the skeleta compatibly, harmonicity lifts every direction of $\Sigma_m$
at $f(x)$. The lifted germs lie in the inverse image above. Also $g_x\ge g_{f(x)}$ at type II
points. The induced map of residual curves factors as a power of Frobenius followed
by a separable map. Apply Riemann--Hurwitz to the latter.

Let $\zeta$ be the Gauss point of the $j$-line and let $j_n$ forget the whole subgroup. On
$X_1$ the two components of the special fibre map by the identity and Frobenius to the
$j$-line \cite[\S\S1.4.2--1.4.5]{Ed}. Their degrees exhaust $p+1$. Thus $j_1^{-1}(\zeta)$ consists of the
two vertices, each of valence $h\ge3$. Applying the preceding facts to $X_n\to X_1$ shows
that every point above $\zeta$ belongs to $\Sigma_n$ and none is a leaf.

The inverse image of the complement of the supersingular residue discs is a union
of connected affinoids with good reduction \cite[\S3B, Prop.~3.6, Cor.~3.7]{MC}. Each maps
onto that complement by finiteness and flatness. Its unique Shilov boundary point
maps to $\zeta$, since the supremum norm of every function on the base is preserved by
pullback. All other points are in residual open discs, which contain no points of positive
genus. Thus a leaf lies over a supersingular residue disc.

For $n=3$ the assertion follows from the tails $T$ of Figures~\ref{fig:dg1}--\ref{fig:dg11}. Suppose $n>3$,
let $x$ be a leaf and put $y=f_n(x)$ for the degree $p$ map
\[
f_n:X_n\longrightarrow X_{n-1},\qquad(E,C)\longmapsto(E,pC).
\]
If $y\in\Sigma_{n-1}$, it is a leaf by the valence inequality and the induction hypothesis applies.
Otherwise let $U$ be the complementary open disc containing $y$. Its $j$-image avoids $\zeta$,
so by connectedness it stays in the same supersingular disc as $j_n(x)$.

The map $f_n$ is \'etale over $U$. Indeed its branch points can only be cusps or elliptic
points of the target. Cusps lie over infinity. An elliptic point requires an automorphism
preserving a line in $E[p]$. Thus $T^2+1$ or $T^2+T+1$ splits modulo $p$, which makes the
corresponding $j$-value ordinary by Table~\ref{tab:cases}.

Take a closed disc $V\subset U$ containing $y$. To describe the monodromy on $V$, first
remove all cusps and elliptic points of the target. Over the remaining curve we can
trivialize the torsion by passing to full level $p^n$. Its group acts on the $p$ choices above
the given subgroup through the stabilizer of the line modulo $p^{n-1}$. Scalar matrices act
trivially on these choices. In a basis where the lifts are generated by $(1,p^{n-1}t)$, the
action of $\left(\begin{smallmatrix}a&b\\c&d\end{smallmatrix}\right)$ with $p^{n-1}\mid c$ is
\[
t\longmapsto a^{-1}(c/p^{n-1}+dt)\pmod p.
\]
Consequently the monodromy lies in the affine group of $\F_p$. The quotient by translations
is cyclic of order dividing $p-1$. On $V$ it is trivial by Kummer theory. Indeed the
one-variable Tate algebra is principal by Weierstrass division, and each unit is a
constant times $1+z$ with $\|z\|<1$, hence a $(p-1)$st power.

The remaining monodromy is a subgroup of the translations of $\F_p$. Thus over $V$
the cover is split or cyclic of degree $p$. The same alternatives hold for $\Hc(x)/\Hc(y)$. The
residue field below is $\kappa(t)$ since $y$ belongs to a disc. The separable part of the residue
extension of a finite Galois extension of henselian fields has Galois group a quotient
of the decomposition group. The total residue degree is at most $p$. The trivial and
purely inseparable cases give genus zero, the latter by inclusion in $\kappa(t^{1/p})$. Hence the
extension of residual function fields is cyclic separable of degree $p$. For the reduced
pole orders $m_i$ of an Artin--Schreier equation, the genus formula \cite[Lem.~2.6]{PZ} is
\[
2g_x=(p-1)\left(\sum_i(m_i+1)-2\right).
\]
As $g_x>0$, the assertion follows.
\end{proof}

\begin{proposition}\label{prop:higher}
For each fixed $r\ge3$, as $p\to\infty$,
\begin{equation}\label{eq:epsJ}
\frac{\varepsilon(\Gamma_r)}{e}=O(g/p),\qquad\frac{J_r}{e}=O(g/p^2),
\end{equation}
with implied constants depending on $r$. In particular
\begin{equation}\label{eq:admr}
\frac{\wa(X)}{g\log(p^r)}=3-\frac2r-\frac{\Fc_r}{reg}+o(1).
\end{equation}
\end{proposition}

\begin{proof}
By \eqref{eq:asymr} and $\wst(X)\ge\wa(X)\ge0$ \cite[Th.~5.5]{Zha}, we have $\Fc_r=O(eg)$.
For $p\ge23$, Lemma~\ref{lem:leaf} gives $m_f=2u_f-1\ge p-2$ off $\Gamma_r^\circ$. By \eqref{eq:tree} and \eqref{eq:Fr},
$\sum_{f\notin\Gamma_r^\circ}\ell_fm_f^2\le\Fc_r$. As $4u_f(g-u_f)/g-1\le2m_f+1$, this gives
\[
J_r-\Jcore\le\frac{\Fc_r}{(p-2)^2},\qquad\varepsilon(\Gamma_r)-\varepsilon(\Gamma_r^\circ)\le\left(\frac{2}{p-2}+\frac{1}{(p-2)^2}\right)\Fc_r.
\]
By Table~\ref{tab:lengths}, $\Jcore=O(p^r)$ and the diameter of $\Gamma_r^\circ$ is $O(p^{r-1})$, joining any two
rows via $u_0$. The retracted coefficients $k_v$ are nonnegative and sum to $2g-2$. Thus
$\theta(\Gamma_r^\circ)\le(2g-2)^2\diam(\Gamma_r^\circ)$ and $\tau(\Gamma_r^\circ)\le\Jcore/4$. This gives $\varepsilon(\Gamma_r^\circ)/e=O(p)$ and
proves \eqref{eq:epsJ}. Now use \eqref{eq:adm} and \eqref{eq:asymr}.
\end{proof}

The two estimates have different roles. The first shows that replacing the stable
intersection by the admissible one preserves its leading term. The second shows that $J_r$
can be dropped from the numerator of the error term involving $\Fc_r-J_r$ in Corollary~\ref{cor:faltings}
at the cost of $o(1)$. Neither estimate determines the value of $\Fc_r/(eg)$.

\parhead{The height of the canonical class}We return to $D=(\infty)$. Choose a canonical
divisor $K_X$ on the generic fibre and put
\[
\delta_D=\left[D-\frac{K_X}{2g-2}\right]\in J_0(N)(\Qb)\otimes\Q,\qquad H_D(x)=\hZ(\phi_D(x)).
\]
For a degree-zero divisor $A$ defined over a finite extension $L$ of $K$, the convention of
\cite[\S5.4]{Zha} gives
\[
\hZ([A])=-\frac{(A,A)_{a,L}}{[L:\Q]}=2\hTh([A]).
\]
The last equality follows from the height pairing used in Proposition~\ref{prop:selfint}. The height
extends by quadraticity to rational divisor classes. In particular
\begin{equation}\label{eq:hdelta}
\hZ(\delta_D)=\frac{2\hh_\infty}{(2g-2)^2}=O\left(\frac{\log N}{g^2}\right),
\end{equation}
by the estimate preceding Theorem~\ref{thm:asym}. This term vanishes when $p\equiv11\pmod{12}$.

Write $m_D=\inf_{x\in X(\Qb)}H_D(x)$ and define the essential minimum
\[
\mu_{\mathrm{ess}}(D)=\sup_{F\subset X(\Qb)\text{ finite}}\ \inf_{x\in X(\Qb)\setminus F}H_D(x).
\]
Since $H_D(\infty)=0$ and the height is nonnegative, $m_D=0$. Zhang's successive minima
inequality \cite[Th.~5.6]{Zha}, divided by the field degree, gives
\begin{equation}\label{eq:zhang}
\mu_{\mathrm{ess}}(D)\ \ge\ \underbrace{\frac{\wa(X)}{4(g-1)}+\frac{g-1}{g}\,\hZ(\delta_D)}_{B_D}\ \ge\ \frac{\mu_{\mathrm{ess}}(D)+m_D}{2}.
\end{equation}
Inserting \eqref{eq:admmain} and using $\hh_0=\hh_\infty$ gives the following expression entirely in the
notation of \S\ref{sec:arakelov} and \eqref{eq:eps},
\begin{equation}\label{eq:BD}
B_D=g\big(\gcan(0,\infty)-\Ic\big)+\frac{\log p}{4(g-1)}\left(\Cc_r-\frac{\varepsilon(\Gamma_r)}{e}\right)-\frac{\hh_0}{2g}.
\end{equation}
In fact the two height terms combine to give $-\hh_0/(2(g-1))+\hh_0/(2g(g-1))=-\hh_0/(2g)$.
The same formula holds for $D=(0)$ by Manin--Drinfeld.

\begin{theorem}\label{thm:bog34}
Let $p\ge5$, $r\ge3$, $N=p^r$ and $D=(\infty)$ on $X=X_0(N)$. For every
$\eta>0$ the sets
\begin{align*}
F_2&=\{x\in X(\Qb):\ \hZ(\phi_D(x))\le B_D-\eta\},\\
F_1&=\{x\in X(\Qb):\ \hZ(\phi_D(x))\le2B_D+\eta\}
\end{align*}
are finite and infinite, respectively. If $r=3$ or $4$, then for every $\eta>0$ and all
sufficiently large primes $p$ one has
\begin{align}
\#\{x\in X(\Qb):\ \hZ(\phi_D(x))<(\tfrac12-\eta)\log N\}&<\infty,\label{eq:finite}\\
\#\{x\in X(\Qb):\ \hZ(\phi_D(x))\le(1+\eta)\log N\}&=\infty.\label{eq:infinite}
\end{align}
\end{theorem}

\begin{proof}
From \eqref{eq:zhang} we have $B_D\le\mu_{\mathrm{ess}}(D)\le2B_D$. For every $c<\mu_{\mathrm{ess}}(D)$ some finite
set $F$ has $\inf_{x\notin F}H_D(x)>c$. Conversely, if $c>\mu_{\mathrm{ess}}(D)$ and the set where $H_D(x)\le c$
were finite, deleting it would give $\mu_{\mathrm{ess}}(D)\ge c$. This proves the first assertion.

For $r=3,4$, Lemma~\ref{lem:adm} and \eqref{eq:hdelta} give
\[
\frac{B_D}{\log N}=\frac{g}{4(g-1)}\,\frac{\wa(X)}{g\log N}+O(g^{-2})=\frac12+o(1).
\]
Thus $(1/2-\eta)\log N<B_D$ and $2B_D<(1+\eta)\log N$ for all sufficiently large $p$. This
proves both assertions.
\end{proof}

\begin{table}[ht]
\caption{Coefficients of $\log N$ for $r=3,4$ and large $p$. The parameter $\eta>0$ may be chosen
arbitrarily in either row.}\label{tab:coeffs}
\small
\begin{tabular*}{\textwidth}{@{\extracolsep{\fill}}llr@{}}
\toprule
Height on $[x-(\infty)]$ & Finite below & Infinite up to\\
\midrule
$\hZ$ as in \eqref{eq:zhang} & $1/2-\eta$ & $1+\eta$\\
$\hTh$ as in \S\ref{sec:arakelov} & $1/4-\eta$ & $1/2+\eta$\\
\bottomrule
\end{tabular*}
\end{table}

The slack in the two inequalities is essential to the argument. It gives no conclusion
at the essential minimum itself.

\parhead{What is required at higher powers}By Proposition~\ref{prop:higher} we have for every fixed
$r\ge3$
\begin{equation}\label{eq:BDr}
\frac{B_D}{\log N}=\frac14\left(3-\frac2r-\frac{\Fc_r}{r\,e\,g}\right)+o(1).
\end{equation}
For instance at $r=5$ the right hand side is $13/20-\Fc_5/(20eg)+o(1)$. The value $1/2$
is obtained in the limit precisely if $\Fc_5/(eg)\to3$.

\begin{corollary}\label{cor:higher}
For fixed $r\ge3$ and $\eta>0$, the set
\[
\left\{x\in X(\Qb):\ \hZ(\phi_D(x))\le\left(\frac32-\frac1r+\eta\right)\log N\right\}
\]
is infinite for all sufficiently large $p$. If $\Fc_r/(eg)\to r-2$, both \eqref{eq:finite} and \eqref{eq:infinite} hold
for this $r$.
\end{corollary}

\begin{proof}
Use $\Fc_r\ge0$ in \eqref{eq:BDr} and apply Theorem~\ref{thm:bog34}. Under the additional hypothesis
the limit in \eqref{eq:BDr} is $1/2$.
\end{proof}

\parhead{An explicit lower bound at every level}We now give a bound for the finite
set which involves only $p,r$ and requires no hypothesis on $\Fc_r$. In particular it applies
to small primes. Write $H_g=\sum_{j=1}^{g}1/j$. For the polarized graph $\Gamma_r$, the invariant $\varphi$ of
Zhang is given by \cite[Prop.~4.1, Th.~4.3]{Cin}
\begin{equation}\label{eq:phi}
\varphi(\Gamma_r)=\frac{\varepsilon(\Gamma_r)}{2}+3\tau(\Gamma_r)-\frac{J_r}{4}.
\end{equation}
Choose a lower bound $\Phi_{p,r}$ for this invariant. One choice is
\begin{equation}\label{eq:Phi}
\Phi_{p,r}=\begin{cases}\dfrac{(g-1)^2}{2g(7g+5)}\,\Jcore,& p\ge17,\\[8pt] 0,& 5\le p\le13.\end{cases}
\end{equation}
Indeed $g\ge8$ and \cite[Th.~2.9]{Cin} applies to the length of the nonseparating edges, given
by \eqref{eq:Jcore}. Each known bridge can add $2u_f(g-u_f)\ell_f/g$ to this lower bound. When the
entire graph is given, we may simply use \eqref{eq:phi}.

\begin{theorem}\label{thm:explicit}
For $p\ge5$ and $r\ge3$, put
\begin{equation}\label{eq:Bpr}
\Bc_{p,r}=\frac{g(g+2)}{2g+1}-H_g+\frac{g-1}{2g+1}\,\frac{\Phi_{p,r}}{e}\log p,
\end{equation}
with $\Phi_{p,r}$ as in \eqref{eq:Phi} or any of the indicated improvements. Then $\Bc_{p,r}>0$ and
\begin{equation}\label{eq:finiteexplicit}
\#\left\{x\in X(\Qb):\ \hTh(\phi_D(x))\le\frac{\Bc_{p,r}}{8(g-1)}\right\}<\infty.
\end{equation}
At a smaller height we have the quantitative estimate
\begin{equation}\label{eq:count}
\#\left\{x\in X(\Qb):\ \hTh(\phi_D(x))\le\frac{\Bc_{p,r}}{32g}\right\}\le6.5\cdot10^{11}g^{17/3}.
\end{equation}
\end{theorem}

\begin{proof}
The inequality of Wilms \cite[Th.~1.2]{W1} for the admissible self-intersection gives,
after division by $d_K$,
\[
\wa(X)\ \ge\ \frac{g-1}{2g+1}\left(\varphi(X_{\C})+\frac{\varphi(\Gamma_r)}{e}\log p\right).
\]
The complex curves at all embeddings agree since $X$ descends to $\Q$. For the finite sum
we used \eqref{eq:split} as in Lemma~\ref{lem:adm}. For the archimedean term we use the lower bound in
the preprint \cite[Th.~1.1]{W2},
\[
\varphi(X_{\C})>\frac{g(g+2)-(2g+1)H_g}{g-1}.
\]
It follows that $\wa(X)>\Bc_{p,r}$. The first two terms of \eqref{eq:Bpr} have positive sum, since
$g\ge8$ by \eqref{eq:genus} and $H_g\le1+\log g<g/2$. By \eqref{eq:zhang}, $\Bc_{p,r}/(4(g-1))<\mu_{\mathrm{ess}}(D)$.
Dividing by two gives \eqref{eq:finiteexplicit}, including its endpoint.

For \eqref{eq:count} apply the theorem of Yu, Yuan and Zhou in \cite[Th.~5.3]{Y} with centre
the class of $D$. The square of the norm there is $d_K\hTh$ and their self-intersection is
$d_K\wa(X)$. Squaring their radius and cancelling $d_K$ gives the threshold $\wa(X)/(32g)$,
which is larger than the one in \eqref{eq:count}.
\end{proof}

\parhead{Numerical examples}For $X_0(13^3)$ the graph is a tree, so \eqref{eq:phi} and Figure~\ref{fig:cut} give
\[
\varphi(\Gamma_3)=\frac{\varepsilon(\Gamma_3)+J_3}{2}=\frac{369\thinsep438}{23},\qquad\frac{\varphi(\Gamma_3)}{e}=\frac{61\thinsep573}{108\thinsep836}.
\]
With this value the bound in \eqref{eq:Bpr} is
\[
\Bc_{13,3}=\frac{184\cdot186}{369}-H_{184}+\frac{183}{369}\,\frac{61\thinsep573}{108\thinsep836}\log13=87.67275\ldots.
\]
Thus there are only finitely many $x\in X_0(13^3)(\Qb)$ with $\hTh([x-(\infty)])\le0.05988$. This
conclusion does not require a numerical evaluation of the Green function in \eqref{eq:adm13}.

\begin{table}[ht]
\caption{Absolute theta heights. Columns four to six use the full graph in Table~\ref{tab:fullpair}. The
last two columns are rounded down to five decimal places.}\label{tab:theta}
\small
\begin{tabular*}{\textwidth}{@{\extracolsep{\fill}}llrrrr@{}}
\toprule
$p$ & $r$ & $g$ & $\varphi(\Gamma_r)/e$ & $\Bc_{p,r}/(8(g-1))$ & $\Bc_{p,r}/(32g)$\\
\midrule
13 & 3 & 184 & $0.565741$ & $0.05988$ & $0.01489$\\
13 & 4 & $2\thinsep472$ & $1.218791$ & $0.06221$ & $0.01554$\\
37 & 3 & $4\thinsep298$ & $2.540834$ & $0.06240$ & $0.01559$\\
37 & 4 & $159\thinsep698$ & $3.186351$ & $0.06249$ & $0.01562$\\
\bottomrule
\end{tabular*}
\end{table}

For either prime the entries are obtained by using \eqref{eq:phi} before rounding. The fifth
column gives a height up to which the set is finite. In the sixth column its cardinality
is at most $6.5\cdot10^{11}g^{17/3}$.

For a higher power return to $X_0(37^5)$ in Figure~\ref{fig:unitcurrent}. The three known rows give
\[
\Jcore=3\big(2\cdot1\thinsep823\thinsep508+8\cdot101\thinsep306+3\cdot1\thinsep774\thinsep224\big)=29\thinsep340\thinsep408.
\]
Using \eqref{eq:Phi} with $g=5\thinsep933\thinsep474$ gives $\Bc_{37,5}>2\thinsep966\thinsep721$. Thus the set of points with
$\hTh([x-(\infty)])\le0.06249$ is finite even without knowing the genera and lengths of the
individual trees removed by pruning.

\parhead{Comparison of the bounds}The elementary choice \eqref{eq:Phi} gives $\Bc_{p,r}/(8(g-1))\to
1/16$ for each fixed $r$, since $\Jcore/e=O(p^{2-r})$. If one uses only the positivity of $\varphi(X_{\C})$
in place of \cite{W2}, the last term alone in \eqref{eq:Bpr} still gives a positive bound for $p\ge17$.

At $r=3,4$ the estimate \eqref{eq:admasym} is stronger for large $p$. In particular the argument for
\eqref{eq:count} applies to $\hTh(\phi_D(x))\le(1/16-\eta)\log(p^r)$ for any fixed $\eta>0$ and all sufficiently
large $p$. At $r\ge5$ it is \eqref{eq:BDr} that specifies which remaining term of the vertical
intersection calculation enters the logarithmic estimate.

\end{document}